\documentclass[11pt]{amsart}

\usepackage[T1]{fontenc}                   
\usepackage[a4paper, margin=1in]{geometry} 
\usepackage{amssymb}                       
\allowdisplaybreaks
\usepackage[nocompress]{cite}              
\usepackage{hyperref}                      
\usepackage{enumerate}                      
\usepackage{tikz}                          
\usetikzlibrary{decorations.pathmorphing}

\newtheorem{theorem}{Theorem}[section]
\newtheorem{definition}[theorem]{Definition}
\newtheorem{lemma}[theorem]{Lemma}
\newtheorem{corollary}[theorem]{Corollary}
\newtheorem{proposition}[theorem]{Proposition}
\theoremstyle{remark}
\newtheorem{remark}[theorem]{Remark}
\newtheorem{example}[theorem]{Example}

\newcommand{\Kappa}{\mathcal{K}}
\newcommand{\BPeps}[3]{BP^{#1,#2,\varepsilon}(#3)}
\newcommand{\IntE}{\operatorname{Int}_{\varepsilon}}
\newcommand{\ExtE}{\operatorname{Ext}_{\varepsilon}}
\newcommand{\eprod}{\mathbin{\circledast}}
\newcommand{\mcA}{\mathcal{A}}

\definecolor{epsA}{gray}{0.00}
\definecolor{epsB}{gray}{0.28}
\definecolor{epsC}{gray}{0.52}
\definecolor{epsD}{gray}{0.72}
\definecolor{epsBad}{gray}{0.00}
\tikzset{
  epsA/.style={draw=black,solid},
  epsB/.style={draw=black,densely dashed},
  epsC/.style={draw=gray!60,densely dotted},
  epsD/.style={draw=gray!70,dash pattern=on 4pt off 2pt on 0.8pt off 2pt},
  epsBad/.style={draw=black,decorate,decoration={snake,amplitude=.35mm,segment length=2.4mm}},
  rail/.style={densely dashed,gray!65,line width=.65pt},
  spine/.style={line width=1.05pt},
  rib/.style={line width=1.05pt},
  dnode/.style={circle,draw=black,fill=white,inner sep=0pt,minimum size=4.4pt},
  pnode/.style={circle,fill=black,inner sep=0pt,minimum size=3.2pt},
  pedge/.style={black,line width=.75pt},
  bridge/.style={preaction={draw=white,line width=2.8pt}},
  arr/.style={->,>=stealth,line width=.75pt},
  cut/.style={epsBad,line width=1.2pt},
  localstrip/.style={black,dash dot,line width=.8pt,rounded corners=2pt},
  tinylabel/.style={font=\scriptsize,align=center}
}

\begin{document}
\raggedbottom

\title{Bi-Epsilon and Conditionally Bi-Epsilon Independence for Pairs of Faces}
\author{Weihua Liu}
\address{School of Mathematics, Zhejiang University, Hangzhou, Zhejiang 310058, China}
\email{lwh.math@zju.edu.cn}

\author{Xianshuo Zheng}
\address{School of Mathematics, Zhejiang University, Hangzhou, Zhejiang 310058, China}
\email{22535030@zju.edu.cn}

\begin{abstract}
In this paper, we construct bi-$\varepsilon$-independent and conditionally
bi-$\varepsilon$-independent pairs of faces by means of the left and right
representations on $\varepsilon$-products of vector spaces with specified
vectors. Using decorated left-right diagrams, we express the joint moments
in terms of cumulants indexed by bi-$\varepsilon$-noncrossing partitions.
A cumulant is said to be mixed if the indices assigned to its arguments
are not all the same. We show that bi-$\varepsilon$-independence is
equivalent to the vanishing of all mixed bi-$\varepsilon$ cumulants.
Furthermore, conditional bi-$\varepsilon$-independence is equivalent to
the simultaneous vanishing of all mixed bi-$\varepsilon$ cumulants and
all mixed conditional bi-$\varepsilon$ cumulants. We also characterize
both notions of independence by alternating moment conditions. Finally,
we show that the one-faced conditional $\varepsilon$-product and the
bi-$\varepsilon$ product preserve positivity of states. This need not
be the case for the conditional bi-$\varepsilon$ product.
\end{abstract}

\maketitle

\section{Introduction}

In noncommutative probability, an independence relation specifies how
to compute the mixed moments of a family of unital subalgebras from
the moments of the individual subalgebras. In the case of classical
independence, elements from different subalgebras commute. Thus we may
group the factors according to the subalgebras to which they belong,
and the mixed moment is the product of the resulting moments. In the
case of free independence, the order of the factors plays an essential
role. Indeed, by Voiculescu's definition~\cite{Voiculescu1986}, a product
of centered elements has zero expectation whenever consecutive factors
come from different subalgebras.

One way to combine classical and free independence is to allow certain
pairs of algebras to commute while the remaining pairs are freely
independent. This idea goes back to M\l otkowski's work on $\Lambda$-free
probability~\cite{Mlotkowski2004} and was further developed by Speicher
and Wysocza\'nski under the name
$\varepsilon$-independence~\cite{SpeicherWysoczanski2016}.

More precisely, let $(\mathcal A_i)_{i\in I}$ be a family of unital
subalgebras and let $\varepsilon=(\varepsilon_{ij})_{i,j\in I}$ be a
symmetric matrix with entries in $\{0,1\}$. For $i\ne j$, we require
$\mathcal A_i$ and $\mathcal A_j$ to commute if $\varepsilon_{ij}=1$.
Thus, in a product of centered elements, we may interchange adjacent
factors from distinct subalgebras whenever the corresponding entry of
$\varepsilon$ is $1$. We require the expectation of the product to
vanish if consecutive factors come from different subalgebras and
this remains true after any sequence of such interchanges. Setting
all off-diagonal entries of $\varepsilon$ equal to $0$ gives free
independence, and setting them all equal to $1$ gives classical
independence.

The off-diagonal entries of $\varepsilon$ determine a simple graph on
$I$ in which distinct vertices $i$ and $j$ are adjacent if and only if
$\varepsilon_{ij}=1$. Throughout this paper, we call the corresponding
graph product the \emph{$\varepsilon$-product} (see Caspers and
Fima~\cite{MR3626564} for the operator algebra setting).

The commutation relations prescribed by $\varepsilon$ also arise in
random matrix models~\cite{CharlesworthCollins2021} and quantum
groups~\cite{SpeicherWeber2019}. More recently, Liu and
Shen~\cite[Section~3]{LiuShen2026} obtained a model for asymptotic
$\varepsilon$-freeness. By suitably choosing the overlaps between the
underlying systems, they constructed Sachdev--Ye--Kitaev (SYK)
Hamiltonians that converge jointly in distribution to an
$\varepsilon$-independent family of semicircular random variables.

Gilliers and Jekel~\cite{GilliersJekel2026} introduced bigraph independence, in
which one considers two binary relations on the index set and a single
algebra for each index. Ordinary $\varepsilon$-independence is a special
case of bigraph independence~\cite[Proposition~2.10]{GilliersJekel2026}.

Another way to generalize free independence is to associate a pair of
algebras with each index. In his theory of bi-free probability,
Voiculescu~\cite{MR3262618} called these algebras the left and right
faces. To define bi-free independence, he considered the left and right
representations of the faces on the same reduced free product space.
When we restrict a bi-free family to its left faces or to its right
faces, we obtain a freely independent family.

Gu and Skoufranis~\cite{MR3666726} extended bi-free independence to
two-state noncommutative probability spaces by introducing conditionally
bi-free independence. Other independence relations for pairs of
algebras include bi-Boolean independence, introduced by Gu and
Skoufranis~\cite{MR4020025}, and free-Boolean independence, introduced
by Liu~\cite{Liu2019FreeBoolean}.

It is then natural to ask how one can combine the commutation relations
prescribed by $\varepsilon$ with the left and right actions in bi-free
probability. The possibility of using both actions in the study of
$\varepsilon$-independence was pointed out by Atkinson
in~\cite[Remark~1.14]{Atkinson2019}.

In this paper, we introduce \emph{bi-$\varepsilon$-independence} for a family
\[
\Gamma=\bigl((\mathcal A_{i,\ell},\mathcal A_{i,r})\bigr)_{i\in I}
\]
of pairs of faces. To this end, we give an algebraic version of the
left and right representations of Caspers and
Fima~\cite[Section~3.1]{MR3626564} on the $\varepsilon$-product of vector
spaces with specified vectors. We use these representations to define
the bi-$\varepsilon$ product of the distributions of the individual
pairs. Restricting to the left faces or to the right faces gives
$\varepsilon$-independence in distribution.

When all off-diagonal entries of $\varepsilon$ vanish, we recover
Voiculescu's bi-free independence, which admits an operator-valued
extension~\cite{CharlesworthNelsonSkoufranis2015Amalgamation}.
If $\varepsilon_{ij}=1$ for some $i\ne j$, however, the corresponding
left faces commute in our product representation. As in classical
independence, this forces any common base algebra to be commutative
and thus rules out a direct extension over a noncommutative algebra.

We also introduce \emph{conditional bi-$\varepsilon$-independence}
for pairs of faces in a two-state noncommutative probability space
$(\mathcal A,\varphi,\psi)$. We use the same left and right
representations as in the one-state case and equip the product space
with a second linear functional. A conditionally bi-$\varepsilon$-independent
family is bi-$\varepsilon$-independent with respect to $\psi$. In the
one-state case, the distributions of the individual pairs uniquely
determine the joint distribution of the family. In the two-state case,
the same holds for the corresponding pair-distributions.

To study the conditional product, we first consider the one-faced case.
The corresponding product functional also appears
in~\cite[p.~397]{MR3626564}. For our positivity results, we consider
normalized positive linear functionals on general unital $*$-algebras.
By extending the Gram matrix argument
for the c-free product in~\cite[Section~2]{BLS1996}, we show that the
one-faced conditional $\varepsilon$-product preserves positivity of
states (Proposition~\ref{ceps:positivity}). The bi-$\varepsilon$ product
also preserves positivity (Proposition~\ref{cbeps:reference-positivity}).
However, the conditional bi-$\varepsilon$ product need not preserve
positivity, as is already the case for the c-bi-free product
(see~\cite[Definition~2.1 and Example~2.7]{GuHasebeSkoufranis2020}).

We also characterize both independence relations directly in terms of
mixed moments. Charlesworth~\cite{MR3911633} obtained alternating
moment conditions for bi-free and conditionally bi-free independence
by grouping variables with the same index into maximal intervals in
the face order. In our setting, the commutation relations prescribed
by $\varepsilon$ allow us to group together variables that need not be
consecutive in this order. The same grouping applies in the one-state
and two-state cases.

Our joint moment formulas combine two combinatorial approaches.
Ebrahimi-Fard, Patras, and Speicher~\cite{EbrahimiFardPatrasSpeicher2018}
used decorated partitions to study $\varepsilon$-independence.
In bi-free probability, Mastnak and Nica~\cite{MR3319671} used a
double-ended queue to calculate joint moments. Charlesworth, Nelson,
and Skoufranis~\cite{CharlesworthNelsonSkoufranis2015Amalgamation,MR3415654}
developed a combinatorial theory of bi-free independence using
bi-noncrossing partitions and shaded LR-diagrams. We consider decorated
$\varepsilon$-noncrossing partitions in the face order, listing the
left nodes in increasing order and then the right nodes in decreasing
order. We use the corresponding LR-diagrams to calculate the joint
moments with respect to both states.

Finally, motivated by the cumulant characterization of free
independence~\cite{NicaSpeicher2006,Speicher1994}, we introduce
bi-$\varepsilon$ cumulants and their conditional counterparts.
In Theorems~\ref{thm:vanishing-mixed-bi-epsilon-cumulants}
and~\ref{cbeps:main-equivalence}, we characterize the two independence
relations by the vanishing of the corresponding mixed cumulants.
In the conditional case, both families of mixed cumulants must vanish.

The paper is organized as follows. In Section~\ref{sec:preliminaries},
we construct the $\varepsilon$-product spaces and the associated left
and right representations. In Section~\ref{sec:bi-epsilon-independence},
we define the two independence relations for pairs of faces. We study
the one-faced conditional $\varepsilon$-product in Section~\ref{ceps:section}.
Sections~\ref{sec:bi-epsilon-diagrams} and~\ref{sec:bi-epsilon-cumulants}
give the combinatorial preliminaries for the joint moment formulas.
In Sections~\ref{sec:ordinary-moments}
and~\ref{cbeps:equivalence-section}, we prove the one-state and
two-state characterizations, respectively. Finally, in
Section~\ref{sec:bi-epsilon-vaccine}, we establish the alternating
moment conditions.

\section{Preliminaries}
\label{sec:preliminaries}

We begin by recalling the notion of independence associated
with a symmetric zero-one matrix. We then construct the $\varepsilon$-product
of vector spaces with specified vectors and describe the left and right
representations on this space.

\subsection{Basic concepts and \texorpdfstring{$\varepsilon$}{epsilon}-independence}

Let $I$ be an index set and let $\varepsilon=(\varepsilon_{ij})_{i,j\in I}$
be a symmetric matrix with entries in $\{0,1\}$. Two indices $i,j\in I$
are said to be \emph{$\varepsilon$-compatible}, or simply
\emph{compatible}, if $\varepsilon_{ij}=1$, and \emph{incompatible} if
$\varepsilon_{ij}=0$. In particular, an index $i$ is compatible with
itself if and only if $\varepsilon_{ii}=1$.

For $n\geq1$, we write $[n]=\{1,\ldots,n\}$. Given a map
$i:[n]\to I$, we write $\mathbf i=(i_1,\ldots,i_n)$,
where $i_k=i(k)$. The sequence $\mathbf i$ is said to be
\emph{$\varepsilon$-reduced} if, whenever $k<l$ and $i_k=i_l$, there exists
an integer $p$ such that $k<p<l$, $i_p\ne i_k$, and
$\varepsilon_{i_p i_k}=0$. We denote by
$I_n^\varepsilon\subseteq I^{[n]}$ the set of all
$\varepsilon$-reduced sequences $\mathbf i$ and let
$I^\varepsilon:=\bigsqcup_{n\geq1}I_n^\varepsilon$.

\begin{definition}
Let \((\mathcal A,\psi)\) be a noncommutative probability space. A
family \((\mathcal A_i)_{i\in I}\) of unital subalgebras of
\(\mathcal A\) is said to be \(\varepsilon\)-independent if the
following two conditions hold.
\begin{enumerate}[(1)]
    \item We have $[\mathcal A_i,\mathcal A_j]=0$ whenever $i\ne j$ and
    $\varepsilon_{ij}=1$.
    \item For every $n\geq1$ and $(i_1,\ldots,i_n)\in I_n^\varepsilon$,
    we have $\psi(a_1\cdots a_n)=0$ whenever $a_k\in\mathcal A_{i_k}$
    and $\psi(a_k)=0$ for $1\leq k\leq n$.
\end{enumerate}
\end{definition}

We shall use the following notation. Given a set $E$, a map
$f:[n]\to E$, and a permutation $\sigma\in S_n$, we define the left
action of $S_n$ on maps and on sequences by
\[
(\sigma\cdot f)(k)=f(\sigma^{-1}(k)),
\qquad
\sigma\cdot\mathbf i=(i_{\sigma^{-1}(1)},\ldots,i_{\sigma^{-1}(n)}).
\]
Thus $\sigma$ sends the entry in position $k$ to position $\sigma(k)$.
Throughout the paper, we compose permutations from right to left.

Let $X=\{x_1<\cdots<x_m\}$ be a nonempty finite ordered set. For a
tuple $a$ indexed by a set containing $X$, we write
$a|_X=(a_{x_1},\ldots,a_{x_m})$. For a map $f$, we denote by $f|_X$
its restriction to $X$.

An adjacent transposition $\tau_k=(k,k+1)$ is called an
\emph{$\varepsilon$-commutation} for $\mathbf i$ if
$i_k\ne i_{k+1}$ and $\varepsilon_{i_k i_{k+1}}=1$.
A permutation $\sigma$ is called a \emph{commutation permutation} for
$\mathbf i$ if we can write $\sigma=\tau_{k_m}\cdots\tau_{k_1}$ in such
a way that each $\tau_{k_q}$ is an $\varepsilon$-commutation for
$(\tau_{k_{q-1}}\cdots\tau_{k_1})\cdot\mathbf i$.
Here we allow the empty factorization.

Notice that the above commutations preserve $\varepsilon$-reducedness.
Given $\mathbf i,\mathbf j\in I_n^\varepsilon$, we write
\(
\mathbf i\sim_\varepsilon \mathbf j
\)
if $\mathbf j=\sigma\cdot\mathbf i$ for some commutation permutation
$\sigma$ for $\mathbf i$. We call this relation \emph{commutation
equivalence} and omit the subscript when $\varepsilon$ is fixed.
Observe that reducedness, commutation equivalence, and
$\varepsilon$-independence depend only on the off-diagonal entries of
$\varepsilon$.

\begin{lemma}\label{lem:reduced-index}
Suppose that $\mathbf i,\mathbf j\in I_n^\varepsilon$ are
commutation-equivalent. Then there exists a unique commutation
permutation $\sigma$ for $\mathbf i$ such that
$\sigma\cdot\mathbf i=\mathbf j$ and $\sigma(k)>\sigma(l)$ whenever
$k>l$ and $i_k=i_l$.
\end{lemma}
For a proof of the preceding lemma, we refer the reader
to~\cite[Lemma~2.3(4)]{MR3626564}.

\subsection{The \texorpdfstring{$\varepsilon$}{epsilon}-product of vector spaces}
\label{sec:algebraic-product}
Let $(\mathcal X_i,\mathcal X_i^\circ,\xi_i)_{i\in I}$ be a family of
vector spaces with specified nonzero vectors $\xi_i$ such that
$\mathcal X_i=\mathbb C\xi_i\oplus\mathcal X_i^\circ$. For each of these
spaces, there is a unique linear functional
$\psi_i:\mathcal X_i\to\mathbb C$ such that $\psi_i(\xi_i)=1$ and
$\ker\psi_i=\mathcal X_i^\circ$. Given
$\mathbf i=(i_1,\ldots,i_n)\in I_n^\varepsilon$, $n\geq1$, we let
\[
\mathcal X_{\mathbf i}
=
\mathcal X_{i_1}^\circ\otimes\cdots\otimes\mathcal X_{i_n}^\circ.
\]
Suppose that $\mathbf i,\mathbf j\in I_n^\varepsilon$ are equivalent
and let $\sigma$ be the permutation associated with $\mathbf i,\mathbf j$
in Lemma~\ref{lem:reduced-index}. We define
\[
Q_{\mathbf i,\mathbf j}:\mathcal X_{\mathbf i}\longrightarrow \mathcal X_{\mathbf j},
\qquad
x_1\otimes\cdots\otimes x_n\longmapsto
x_{\sigma^{-1}(1)}\otimes\cdots\otimes x_{\sigma^{-1}(n)},
\]
and extend this map by linearity.

Let $R^\varepsilon\subseteq I^\varepsilon$ be a set of representatives
of the commutation equivalence classes. For each
$\mathbf i\in I_n^\varepsilon$, we denote its representative by
$\mathbf j\in R^\varepsilon$ and write
$Q_{\mathbf i}:=Q_{\mathbf i,\mathbf j}$.

The \(\varepsilon\)-product of the family
\(\{(\mathcal X_i,\mathcal X_i^\circ,\xi_i)\}_{i\in I}\) is defined to
be the vector space with specified vector
\[
(\mathcal X,\mathcal X^\circ,\xi)
=
\eprod_{i\in I}(\mathcal X_i,\mathcal X_i^\circ,\xi_i),
\quad\text{where}\quad
\mathcal X
=
\mathbb C\xi\oplus\mathcal X^\circ,
\qquad
\mathcal X^\circ
=
\bigoplus_{\mathbf i\in R^\varepsilon}\mathcal X_{\mathbf i}.
\]
Here we consider algebraic direct sums and tensor products. As above,
let $\psi_\xi:\mathcal X\to\mathbb C$ be the linear functional determined
by \(\psi_\xi(\xi)=1\) and \(\ker\psi_\xi=\mathcal X^\circ\).
We use the same notation for the vacuum expectation on the algebra
$\mathcal L(\mathcal X)$ of linear operators, given by
$\psi_\xi(T)=\psi_\xi(T\xi)$.

Given a sequence $\mathbf j$ and $i\in I$, we denote by $(i,\mathbf j)$
and $(\mathbf j,i)$ the sequences obtained by adjoining $i$ on the left
and on the right, respectively. Each of these sequences is regarded as a
single subscript of $Q$. For each \(i\in I\), let
\[
R^\varepsilon(\ell,i)
=\{\mathbf j\in R^\varepsilon:(i,\mathbf j)\in I^\varepsilon\},
\qquad
R^\varepsilon(r,i)
=\{\mathbf j\in R^\varepsilon:(\mathbf j,i)\in I^\varepsilon\},
\]
and define
\[
\mathcal X(\ell,i)
=
\mathbb C\xi\oplus\bigoplus_{\mathbf j\in R^\varepsilon(\ell,i)}\mathcal X_{\mathbf j},
\qquad
\mathcal X(r,i)
=
\mathbb C\xi\oplus\bigoplus_{\mathbf j\in R^\varepsilon(r,i)}\mathcal X_{\mathbf j}.
\]

There are natural linear isomorphisms
\[
V_i:\mathcal X_i\otimes\mathcal X(\ell,i)\longrightarrow\mathcal X,
\qquad
W_i:\mathcal X(r,i)\otimes\mathcal X_i\longrightarrow\mathcal X
\]
defined on the direct summands as follows. For
$x\in\mathcal X_i^\circ$ and $\zeta\in\mathcal X_{\mathbf j}$, where
$\mathbf j\in R^\varepsilon(\ell,i)$, we let
\[
V_i(\xi_i\otimes\xi)=\xi,\quad
V_i(x\otimes\xi)=x,\quad
V_i(\xi_i\otimes\zeta)=\zeta,\quad
V_i(x\otimes\zeta)=Q_{(i,\mathbf j)}(x\otimes\zeta).
\]
Similarly, for $\mathbf j\in R^\varepsilon(r,i)$, we let
\[
W_i(\xi\otimes\xi_i)=\xi,\quad
W_i(\xi\otimes x)=x,\quad
W_i(\zeta\otimes\xi_i)=\zeta,\quad
W_i(\zeta\otimes x)=Q_{(\mathbf j,i)}(\zeta\otimes x).
\]
Indeed, if adjoining $i$ at one end of $\mathbf j\in I^\varepsilon$
produces a sequence outside $I^\varepsilon$, then there is a unique
occurrence of $i$ in $\mathbf j$ that can be moved to that end. This gives the desired
decomposition into direct summands.

Consequently, for \(T\in\mathcal L(\mathcal X_i)\), the left and right
representations are given by
\[
\lambda_i(T)=V_i(T\otimes 1)V_i^{-1},
\qquad
\rho_i(T)=W_i(1\otimes T)W_i^{-1}.
\]
If $i\ne j$ and $\varepsilon_{ij}=1$, then we can separate the two
corresponding tensor factors simultaneously at the same end. It follows
that
\[
 [\lambda_i(T),\lambda_j(S)]
 =[\rho_i(T),\rho_j(S)]=0,
 \qquad T\in\mathcal L(\mathcal X_i),\ S\in\mathcal L(\mathcal X_j).
\]

In the case of Hilbert spaces $(\mathcal H_i,\xi_i)$ with specified
unit vectors, let $\mathcal X_i=\mathcal H_i$ and
$\mathcal X_i^\circ=\mathcal H_i\ominus\mathbb C\xi_i$. By taking
Hilbert space tensor products and direct sums in the above construction,
we obtain the $\varepsilon$-product of Hilbert spaces and the left and
right representations of~\cite[Section~3.1]{MR3626564}. In this case,
the maps $V_i,W_i$ extend to unitaries and the representations send
bounded operators to bounded operators. In particular, the choices
$\varepsilon_{ij}=1$ and $\varepsilon_{ij}=0$ for all $i\ne j$ give
the tensor product with respect to the specified unit vectors and the
reduced free product of Hilbert spaces, respectively.

We now describe the actions of the two representations explicitly.
Let $p_i(x)=\psi_i(x)\xi_i$ be the projection of $\mathcal X_i$ onto
$\mathbb C\xi_i$. Then, for \(T\in\mathcal L(\mathcal X_i)\), we have
\[
\lambda_i(T)\xi=\rho_i(T)\xi
=
\psi_i(T\xi_i)\xi+(1-p_i)(T\xi_i).
\]
For $\zeta\in\mathcal X_i^\circ$, we have
\[
\lambda_i(T)\zeta=\rho_i(T)\zeta
=(1-p_i)(T\zeta)+\psi_i(T\zeta)\xi.
\]
Moreover, if \(\mathbf j\in R^\varepsilon(\ell,i)\) and
\(\zeta\in\mathcal X_{\mathbf j}\), then
\[
\lambda_i(T)\zeta
=
Q_{(i,\mathbf j)}((1-p_i)(T\xi_i)\otimes\zeta)
+
\psi_i(T\xi_i)\zeta,
\]
whereas if $\mathbf j\in R^\varepsilon\setminus R^\varepsilon(\ell,i)$
has length at least two, then there is a unique
\(\mathbf j'\in R^\varepsilon(\ell,i)\) such that
\(\mathbf j\sim(i,\mathbf j')\). In the latter case, for every
\(\zeta\in\mathcal X_{\mathbf j}\), we have
\[
\lambda_i(T)\zeta
=
Q_{(i,\mathbf j')}((1-p_i)T\otimes 1)Q_{(i,\mathbf j')}^{-1}\zeta
+
(\psi_iT\otimes 1)Q_{(i,\mathbf j')}^{-1}\zeta.
\]

Similarly, if \(\mathbf j\in R^\varepsilon(r,i)\) and
\(\zeta\in\mathcal X_{\mathbf j}\), then
\[
\rho_i(T)\zeta
=
Q_{(\mathbf j,i)}(\zeta\otimes(1-p_i)(T\xi_i))
+
\psi_i(T\xi_i)\zeta,
\]
whereas if $\mathbf j\in R^\varepsilon\setminus R^\varepsilon(r,i)$
has length at least two, then there is a unique
\(\mathbf j'\in R^\varepsilon(r,i)\) such that
\(\mathbf j\sim(\mathbf j',i)\). In the latter case, for every
\(\zeta\in\mathcal X_{\mathbf j}\), we have
\[
\rho_i(T)\zeta
=
Q_{(\mathbf j',i)}(1\otimes(1-p_i)T)Q_{(\mathbf j',i)}^{-1}\zeta
+
(1\otimes\psi_iT)Q_{(\mathbf j',i)}^{-1}\zeta.
\]

Moreover, for $T\in\mathcal L(\mathcal X_i)$ and
$S\in\mathcal L(\mathcal X_j)$, we have
\begin{equation}\label{alg:left-right-commute}
 [\lambda_i(T),\rho_j(S)]=0
 \quad\text{if }i\ne j
 \quad\text{or if }i=j\text{ and }[T,S]=0.
\end{equation}
To see this, suppose first that $i\ne j$. Adding or removing $i$ at
the left end of a reduced sequence does not affect which occurrence of
$j$, if any, can be moved to the right end, and conversely. Thus the
two representations act on distinct tensor factors.

Suppose now that $i=j$ and consider the summand indexed by $\mathbf j$.
If every entry of $\mathbf j$ distinct from $i$ is compatible with $i$,
then $i$ occurs at most once by reducedness. Both representations act
on the same $\mathcal X_i$-factor, with initial vector $\xi_i$ if $i$
does not occur. The two compositions on this factor are given by $TS$
and $ST$, respectively. Otherwise, an entry $k\ne i$ with
$\varepsilon_{ik}=0$ separates the two factors, even if $i$ does not
occur in $\mathbf j$. This proves~\eqref{alg:left-right-commute}.

\begin{proposition}\label{prop:one-faced-epsilon-product}
On the $\varepsilon$-product of a family of
vector spaces with specified vectors, each of the two families
$\bigl(\lambda_i(\mathcal L(\mathcal X_i))\bigr)_{i\in I}$ and
$\bigl(\rho_i(\mathcal L(\mathcal X_i))\bigr)_{i\in I}$ is
$\varepsilon$-independent in $(\mathcal L(\mathcal X),\psi_\xi)$.
\end{proposition}
\begin{proof}
We have seen that in each family the algebras corresponding to distinct
compatible indices commute. It remains to verify the condition on mixed
moments. We first consider the left representations. Let
$\mathbf i=(i_1,\ldots,i_n)$ be $\varepsilon$-reduced and let
$T_k\in\mathcal L(\mathcal X_{i_k})$ be such that
$\psi_\xi(\lambda_{i_k}(T_k))=0$. Then
$\eta_k=T_k\xi_{i_k}\in\mathcal X_{i_k}^\circ$. By the formula for the
left action, we have
\[
\lambda_{i_1}(T_1)\cdots\lambda_{i_n}(T_n)\xi
=Q_{\mathbf i}(\eta_1\otimes\cdots\otimes\eta_n)\in\mathcal X^\circ,
\qquad
\psi_\xi\bigl(\lambda_{i_1}(T_1)\cdots\lambda_{i_n}(T_n)\bigr)=0.
\]
The proof for the right representations is similar.
\end{proof}

\subsection{Two-state \texorpdfstring{$\varepsilon$}{epsilon}-product spaces}
\label{sec:two-state-product}

Suppose now that each of the vector spaces with specified vectors in
Subsection~\ref{sec:algebraic-product} is equipped with a linear
functional $\varphi_i$ such that $\varphi_i(\xi_i)=1$.
On the $\varepsilon$-product of these spaces, we define $\varphi_\xi$
by $\varphi_\xi(\xi)=1$ and, for every
$\mathbf i=(i_1,\ldots,i_m)\in I_m^\varepsilon$ and
$x_k\in\mathcal X_{i_k}^\circ$, by
\begin{equation*}
 \varphi_\xi
 \bigl(Q_{\mathbf i}(x_1\otimes\cdots\otimes x_m)\bigr)
 =\prod_{k=1}^m\varphi_{i_k}(x_k).
\end{equation*}
Since the product of the scalars on the right-hand side is invariant
under the allowed commutations, the above formula defines a linear
functional on $\mathcal X$. We call the resulting two-state vector
space the \emph{conditional $\varepsilon$-product space}. As before,
we denote by $\varphi_\xi$ the linear functional on
$\mathcal L(\mathcal X)$ given by
\begin{equation*}
 \varphi_\xi(T)=\varphi_\xi(T\xi).
\end{equation*}
Thus we have a pair of linear functionals $(\varphi_\xi,\psi_\xi)$ on
the algebra of linear operators, where $\psi_\xi$ is the vacuum
expectation defined in Subsection~\ref{sec:algebraic-product}.

\section{Bi-\texorpdfstring{$\varepsilon$}{epsilon}-Independence and Its Conditional Version}
\label{sec:bi-epsilon-independence}

In this section, we use the left and right representations introduced
in the preceding section to define two notions of independence for pairs
of faces. As in the case of bi-free independence, the definitions are
given in terms of joint distributions.

\subsection{Joint distributions and product representations}

Recall that a \emph{pair of faces} in a noncommutative probability space
$(\mathcal{A}, \psi)$ is an ordered pair
$(\mcA_\ell,\mcA_r)$ of unital subalgebras of $\mcA$. We call
$\mcA_\ell$ the \emph{left face} and $\mcA_r$ the \emph{right face}.
In the next two definitions, we use $K$ as the index set for both the
family of pairs of faces and the matrix $\varepsilon$.

\begin{definition}
Let $\Gamma=((\mcA_{k,\ell},\mcA_{k,r}))_{k\in K}$ be a family of pairs
of faces in $(\mathcal{A},\psi)$. We denote by $\mathcal F_\Gamma$ the
labeled free product of the faces,
\[
\mathcal F_\Gamma=\mathop{*}_{k \in K}(\mcA_{k,\ell} * \mcA_{k,r}).
\]
Let $\alpha:\mathcal F_\Gamma\to\mathcal A$ be the homomorphism induced
by the inclusions of the labeled faces. The \emph{joint distribution}
of the family is the linear functional $\nu_\Gamma=\psi\circ\alpha$.
\end{definition}

\begin{definition}\label{def:bi-epsilon-independence}
A family $\Gamma=((\mcA_{k,\ell},\mcA_{k,r}))_{k\in K}$ of pairs of
faces in $(\mathcal A,\psi)$ is said to be
\emph{bi-$\varepsilon$-independent} if there are vector spaces
with specified vectors
\[
\bigl((\mathcal X_k,\mathcal X_k^\circ,\xi_k)\bigr)_{k\in K}
\]
and unital homomorphisms
\[
l_k:\mcA_{k,\ell}\to\mathcal L(\mathcal X_k),
\qquad
r_k:\mcA_{k,r}\to\mathcal L(\mathcal X_k)
\]
with the following property. If
\[
(\mathcal X,\mathcal X^\circ,\xi)
=\eprod_{k\in K}(\mathcal X_k,\mathcal X_k^\circ,\xi_k),
\]
then the homomorphism induced by the maps $\lambda_k\circ l_k$ and
$\rho_k\circ r_k$, denoted by
$\widetilde\alpha:\mathcal F_\Gamma\to\mathcal L(\mathcal X)$,
satisfies $\nu_\Gamma=\psi_\xi\circ\widetilde\alpha$.
\end{definition}

As we shall see in Corollary~\ref{cor:moment-characterization}, the
distributions $(\nu_k)_{k\in K}$ of the individual pairs uniquely determine
the joint distribution of a bi-$\varepsilon$-independent family. In
particular, this distribution, which we denote by $\nu$, does not depend
on the choice of vector spaces or representations.
Here $\nu_k$ includes the joint moments of the two faces of the $k$th
pair. We call $\nu$ the \emph{bi-$\varepsilon$ product} of these
distributions and write
\[
\nu=\mathop{\eprod\!\eprod}_{k\in K}\nu_k.
\]

We now turn to the two-state case. Recall that a two-state
noncommutative probability space $(\mathcal A,\varphi,\psi)$ consists
of a unital algebra $\mathcal A$ and two unital linear functionals
$\varphi,\psi$ on this algebra.

\begin{definition}
Let $\Gamma=((\mathcal A_{i,\ell},\mathcal A_{i,r}))_{i\in I}$ be a family
of pairs of faces in $(\mathcal A,\varphi,\psi)$, and let $\alpha$ be the
multiplication homomorphism used to define the joint distribution with respect to
$\psi$. The \emph{joint pair-distribution} of the family is the pair
of linear functionals $(\mu_\Gamma,\nu_\Gamma)$ given by
$\mu_\Gamma=\varphi\circ\alpha$ and $\nu_\Gamma=\psi\circ\alpha$.
\end{definition}

\begin{definition}\label{cbeps:spatial-definition}
The family $\Gamma$ is said to be
\emph{conditionally bi-$\varepsilon$-independent}
(or \emph{c-bi-$\varepsilon$-independent} for short) if there exist
two-state vector spaces $(\mathcal X_i,\mathcal X_i^\circ,\xi_i,\varphi_i)$
and unital homomorphisms
\[
 l_i:\mathcal A_{i,\ell}\longrightarrow\mathcal L(\mathcal X_i),
 \qquad r_i:\mathcal A_{i,r}\longrightarrow\mathcal L(\mathcal X_i)
\]
such that, on the two-state $\varepsilon$-product $\mathcal X$ of
these spaces, the homomorphism induced by $\lambda_i\circ l_i$ and
$\rho_i\circ r_i$, denoted by
$\widetilde\alpha:\mathcal F_\Gamma\to\mathcal L(\mathcal X)$, satisfies
\[
 (\mu_\Gamma,\nu_\Gamma)
 =(\varphi_\xi\circ\widetilde\alpha,\psi_\xi\circ\widetilde\alpha).
\]
\end{definition}

It follows immediately from the definition that $\Gamma$ is
bi-$\varepsilon$-independent with respect to $\psi$. Moreover, on the
invariant subspace $\mathbb C\xi\oplus\mathcal X_i^\circ$, both
$\lambda_i(T)$ and $\rho_i(T)$ can be identified with $T$ on $\mathcal X_i$.
Hence the distribution of a product of elements from a single pair is
preserved with respect to both states, even if the product involves elements
from both faces. We shall see in
Corollary~\ref{cbeps:diagram-moment-characterization} that the joint
pair-distribution of a conditionally bi-$\varepsilon$-independent family is
uniquely determined by the pair-distributions of its individual pairs.

\begin{proposition}
\label{cbeps:reference-positivity}
The bi-$\varepsilon$ product of states on pairs of unital $*$-faces is a state.
\end{proposition}

\begin{proof}
Let $\mathcal A_i=\mathcal A_{i,\ell}*\mathcal A_{i,r}$ and let
$\psi_i$ be the given state of the $i$th pair. We represent both
faces by left multiplication and consider the left and right
representations of~\cite[Section~3.1]{MR3626564} on the
$\varepsilon$-product as in Subsection~\ref{sec:algebraic-product}.
The same construction applies to the positive semidefinite forms
$\langle u,v\rangle_i=\psi_i(v^*u)$ on the spaces
$\mathcal X_i=\mathcal A_i$, where $\mathcal X_i^\circ=\ker\psi_i$ and
$\xi_i=1$. Let $\widetilde\alpha:\mathcal F_\Gamma\to\mathcal L(\mathcal X)$
be the induced homomorphism. Since $V_i,W_i$ preserve the induced tensor
product forms, the adjoint relations for left multiplication give, for
every $S\in\mathcal F_\Gamma$,
\[
 (\psi_\xi\circ\widetilde\alpha)(S^*S)
 =\langle\widetilde\alpha(S)\xi,\widetilde\alpha(S)\xi\rangle\geq0.
\]
\end{proof}

On the other hand, the conditional product $\varphi_\xi\circ\widetilde\alpha$
on $\mathcal F_\Gamma$ need not be positive even if $\varphi_i$ and
$\psi_i$ are states on $\mathcal A_i$ for every $i$. This is already
the case for the c-bi-free product
(see~\cite[Definition~2.1 and Example~2.7]{GuHasebeSkoufranis2020}).

\subsection{Restrictions to the left and right faces}

In this subsection, we study the restrictions of a
bi-$\varepsilon$-independent family to its left and right faces.
In the two-state case, the following results concern the joint
distribution with respect to $\psi$.

\begin{proposition}\label{prop:one-faced-restrictions}
Let $\bigl((\mathcal B_k,\mathcal C_k)\bigr)_{k\in K}$ be a family of pairs
of faces in $(\mathcal A,\psi)$.
\begin{enumerate}[(1)]
\item If the family is bi-$\varepsilon$-independent, then each of the
families $(\mathcal B_k)_{k\in K}$ and $(\mathcal C_k)_{k\in K}$ has
the same joint distribution as an $\varepsilon$-independent family.
\item If $(\mathcal B_k)_{k\in K}$ is $\varepsilon$-independent, then
$\bigl((\mathcal B_k,\mathbb C1)\bigr)_{k\in K}$ is
bi-$\varepsilon$-independent. The same statement holds with the left and
right faces interchanged.
\end{enumerate}
\end{proposition}

\begin{proof}
For (1), let the representations be as in
Definition~\ref{def:bi-epsilon-independence}. By
Proposition~\ref{prop:one-faced-epsilon-product}, each of the families
$\bigl(\lambda_k(l_k(\mathcal B_k))\bigr)_{k\in K}$ and
$\bigl(\rho_k(r_k(\mathcal C_k))\bigr)_{k\in K}$ is
$\varepsilon$-independent. By definition, their joint distributions are
the same as those of $(\mathcal B_k)_{k\in K}$ and
$(\mathcal C_k)_{k\in K}$, respectively. This proves (1).

To prove (2), let $\psi_k=\psi|_{\mathcal B_k}$ and consider the universal
realization given by
\[
\mathcal X_k=\mathcal B_k,
\qquad \mathcal X_k^\circ=\ker\psi_k,
\qquad \xi_k=1.
\]
We define two unital homomorphisms by
\[
l_k(b)x=bx,
\qquad r_k(c1)=c1,
\quad b,x\in\mathcal B_k,\ c\in\mathbb C.
\]
Notice that the vacuum expectation of $l_k(b)$ on the corresponding
space is $\psi_k(b)$. Thus, by
Proposition~\ref{prop:one-faced-epsilon-product}, the family
$\bigl(\lambda_k(l_k(\mathcal B_k))\bigr)_{k\in K}$ is
$\varepsilon$-independent and has the same individual distributions as
$(\mathcal B_k)_{k\in K}$.

By the argument following Definition~\ref{ceps:def:strict} with
$\varphi=\psi$, we can determine the joint distribution from the
individual distributions by successively centering the variables and
reducing the length of the products. Hence the two families have the
same joint distribution. Since $\rho_k(r_k(c1))=c1$, the equality of
the joint distributions still holds when we adjoin the scalar right
faces. This proves (2). The assertion for the right faces follows by
interchanging the left and right representations.
\end{proof}

\begin{proposition}\label{prop:disjoint-left-right}
Let $\bigl((\mathcal B_k,\mathcal C_k)\bigr)_{k\in K}$ be a family of
bi-$\varepsilon$-independent pairs of faces and let $I,J\subseteq K$
be disjoint. Then the algebras
\[
\bigvee_{k\in I}\mathcal B_k
\qquad\text{and}\qquad
\bigvee_{k\in J}\mathcal C_k
\]
have the same joint distribution as two classically independent algebras.
\end{proposition}

\begin{proof}
Consider a realization of the given family on an $\varepsilon$-product
space. We denote by $\mathfrak B_I$ and $\mathfrak C_J$ the algebras
generated by the left representations with indices in $I$ and the
right representations with indices in $J$, respectively. Let
$\mathcal M_J$ be the direct sum of all summands indexed by
$\mathbf i=(i_1,\ldots,i_n)$ such that $i_k\in J$ for some $k$.

By the formulas for the right representations in
Subsection~\ref{sec:algebraic-product}, for every $Y\in\mathfrak C_J$
we have
\[
Y\xi=\psi_\xi(Y)\xi+\eta_Y,
\qquad \eta_Y\in\mathcal M_J.
\]
Indeed, starting with $\xi$, the right representations can create or
remove only tensor factors with indices in $J$.
Since $I\cap J=\varnothing$, none of the left representations with
indices in $I$ can remove a factor with index in $J$. Thus
$\mathcal M_J$ is invariant under $\mathfrak B_I$. It follows that
$\psi_\xi(X\eta_Y)=0$ for every $X\in\mathfrak B_I$ and hence
\[
\psi_\xi(XY)=\psi_\xi(XY\xi)
     =\psi_\xi(Y)\psi_\xi(X\xi)
     =\psi_\xi(X)\psi_\xi(Y).
\]
Moreover, by~\eqref{alg:left-right-commute}, we have
$[\mathfrak B_I,\mathfrak C_J]=0$. Thus we can write each alternating
product of elements of these two algebras in the form $XY$ without
changing the relative order of the elements from either algebra.

Write $\mathcal B_I=\bigvee_{k\in I}\mathcal B_k$ and
$\mathcal C_J=\bigvee_{k\in J}\mathcal C_k$. Express each factor in a
word from $\mathcal B_I$ and $\mathcal C_J$ as a polynomial in the
original faces. By Definition~\ref{def:bi-epsilon-independence}, evaluating
these polynomials in the model preserves the moment of the word and the
moments of the two ordered subproducts. Hence the same factorization
holds in $\mathcal A$. Thus $\mathcal B_I$ and $\mathcal C_J$ have the
same joint distribution as $\mathcal B_I\otimes 1$ and
$1\otimes\mathcal C_J$ in
\[
 \bigl(\mathcal B_I\otimes\mathcal C_J,\,
       \psi|_{\mathcal B_I}\otimes\psi|_{\mathcal C_J}\bigr).
\]
\end{proof}

\section{Conditional \texorpdfstring{$\varepsilon$}{epsilon}-Independence}
\label{ceps:section}

In this section, we study conditional $\varepsilon$-independence for
families of unital subalgebras. We construct the conditional
$\varepsilon$-product and prove that its conditional functional is
positive when the marginal functionals are states. We then derive
the moment formulas and characterize conditional $\varepsilon$-independence
by the vanishing of mixed cumulants. In
Section~\ref{cbeps:equivalence-section}, we use the formula for $\varphi$
when all the faces are left faces.

\subsection{The \texorpdfstring{$\varepsilon$}{epsilon}-product of algebras and positivity}

Let $(\mathcal A,\varphi,\psi)$ be a two-state noncommutative probability
space and let $(\mathcal A_i)_{i\in I}$ be a family of unital subalgebras
of $\mathcal A$.

\begin{definition}\label{ceps:def:strict}
The family $(\mathcal A_i)_{i\in I}$ is said to be \emph{conditionally
$\varepsilon$-independent} (or \emph{c-$\varepsilon$-independent} for short)
with respect to $(\varphi,\psi)$ if the following conditions hold.
\begin{enumerate}[(1)]
\item If $i\ne j$ and $\varepsilon_{ij}=1$, then
      $[\mathcal A_i,\mathcal A_j]=0$.
\item For every $n\geq1$ and $\omega\in I_n^\varepsilon$, we have
      $\psi(a_1\cdots a_n)=0$ and
      $\varphi(a_1\cdots a_n)=\prod_{k=1}^n\varphi(a_k)$ whenever
      $a_k\in\mathcal A_{\omega(k)}$ and $\psi(a_k)=0$ for $1\leq k\leq n$.
\end{enumerate}
\end{definition}

The restrictions of $\varphi$ and $\psi$ to the individual algebras
determine all joint moments of a c-$\varepsilon$-independent family.
Indeed, if $(i_1,\ldots,i_n)$ is not reduced, choose $k<l$ with
$l-k$ minimal among the pairs that violate reducedness. Then $i_k=i_l$,
and every intervening index is distinct from and compatible with $i_k$.
Thus, for $a_j\in\mathcal A_{i_j}$, we have
\[
 a_k a_{k+1}\cdots a_{l-1}a_l
 =(a_ka_l)a_{k+1}\cdots a_{l-1},\qquad a_ka_l\in\mathcal A_{i_k}.
\]
If the sequence is reduced, put $x_k=a_k-\psi(a_k)1$. For
$\eta\in\{\varphi,\psi\}$, we have
\[
 \eta(a_1\cdots a_n)
 =\eta(x_1\cdots x_n)
  +\sum_{S\subsetneq[n]}
       \left(\prod_{k\notin S}\psi(a_k)\right)\eta(x_S),
\]
where $x_S$ is the product of the $x_k$ with $k\in S$ in increasing
order and $x_\varnothing=1$. By Definition~\ref{ceps:def:strict},
\[
 \psi(x_1\cdots x_n)=0,\qquad
 \varphi(x_1\cdots x_n)=\prod_{k=1}^n\bigl(\varphi(a_k)-\psi(a_k)\bigr).
\]
All remaining products have length less than $n$.

If all off-diagonal entries of $\varepsilon$ are zero, we recover
conditional freeness as studied by Bo\.zejko, Leinert, and
Speicher~\cite{BLS1996}. Bo\.zejko and Speicher~\cite{BozejkoSpeicher1991}
introduced this notion under the name $\psi$-independence.

\begin{proposition}
\label{ceps:regular-representation}
Suppose that $[\mathcal A_i,\mathcal A_j]=0$ whenever $i\ne j$ and
$\varepsilon_{ij}=1$. Then the family $(\mathcal A_i)_{i\in I}$ is
c-$\varepsilon$-independent if and only if the family
$((\mathcal A_i,\mathbb C1))_{i\in I}$ is c-bi-$\varepsilon$-independent.
\end{proposition}

\begin{proof}
On a two-state $\varepsilon$-product space, the left representations
satisfy the commutation relations in Definition~\ref{ceps:def:strict}
by Proposition~\ref{prop:one-faced-epsilon-product}. Let
$\mathbf i\in I_n^\varepsilon$ and $T_k\in\mathcal L(\mathcal X_{i_k})$
with $\psi_\xi(\lambda_{i_k}(T_k))=0$. As in the proof of that proposition,
for $T=\lambda_{i_1}(T_1)\cdots\lambda_{i_n}(T_n)$ we have
\[
 T\xi=Q_{\mathbf i}(T_1\xi_{i_1}\otimes\cdots\otimes T_n\xi_{i_n})
 \in\mathcal X^\circ.
\]
Hence
\[
 \psi_\xi(T)=\psi_\xi(T\xi)=0,\qquad
 \varphi_\xi(T)=\varphi_\xi(T\xi)
 =\prod_{k=1}^n\varphi_{i_k}(T_k\xi_{i_k})
 =\prod_{k=1}^n\varphi_\xi(\lambda_{i_k}(T_k)).
\]
Thus, if the pairs are c-bi-$\varepsilon$-independent, equality of
their joint moments with those in the model, together with the assumed
commutation relations, gives c-$\varepsilon$-independence.

Conversely, suppose that $(\mathcal A_i)_{i\in I}$ is
c-$\varepsilon$-independent. Take
\[
 \mathcal X_i=\mathcal A_i,\qquad
 \mathcal X_i^\circ=\ker(\psi|_{\mathcal A_i}),\qquad
 \xi_i=1,\qquad \varphi_i=\varphi|_{\mathcal A_i}.
\]
Let $l_i(a)$ be left multiplication by $a$ and let
$r_i(c1)=c\,\mathrm{id}_{\mathcal X_i}$. For $a\in\mathcal A_i$, write
$\widetilde a=\lambda_i(l_i(a))$. Since $l_i(a)\xi_i=a$, we have
$\widetilde a\xi=\psi(a)\xi+(a-\psi(a)1)$ and hence
\[
 \psi_\xi(\widetilde a)=\psi(a),\qquad
 \varphi_\xi(\widetilde a)=\psi(a)+\varphi_i(a-\psi(a)1)=\varphi(a).
\]
By the preceding calculation, the images of the $\mathcal A_i$ are
c-$\varepsilon$-independent. Uniqueness of the joint moments gives
the required realization.
\end{proof}

We now start with an arbitrary family of unital algebras
$(\mathcal A_i)_{i\in I}$. As in Section~\ref{sec:bi-epsilon-independence},
we identify the units in the free product. The \emph{$\varepsilon$-product}
of the algebras $\mathcal A_i$ is the quotient
\[
 \mathcal A_\varepsilon
 =\left(\mathop{*}_{i\in I}\mathcal A_i\right)\big/
 \left\langle ab-ba:
 a\in\mathcal A_i,\ b\in\mathcal A_j,\ i\ne j,\ \varepsilon_{ij}=1
 \right\rangle,
\]
where the brackets denote the two-sided ideal generated by the indicated
commutators. Thus unital homomorphisms $\alpha_i:\mathcal A_i\to\mathcal B$
whose images commute for distinct compatible indices extend uniquely
to a unital homomorphism $\mathcal A_\varepsilon\to\mathcal B$.

Let $\varphi_i,\psi_i$ be unital linear functionals on $\mathcal A_i$
and put $\mathcal A_i^\circ=\ker\psi_i$. We call $a_1\cdots a_n$ a
\emph{reduced word} if $\mathbf i=(i_1,\ldots,i_n)\in I_n^\varepsilon$
and $a_k\in\mathcal A_{i_k}^\circ$ for all $k$. Multiplication induces
a vector space isomorphism
\[
 \mathcal X:=
 \mathbb C\xi\oplus
 \bigoplus_{\mathbf i=(i_1,\ldots,i_n)\in R^\varepsilon}
 \mathcal A_{i_1}^\circ\otimes\cdots\otimes\mathcal A_{i_n}^\circ
 \xrightarrow{\ \mu\ } \mathcal A_\varepsilon,
\]
sending $\xi$ to $1$ and $a_1\otimes\cdots\otimes a_n$ to $a_1\cdots a_n$.
Indeed, by centering the factors and shortening nonreduced products
as above, we see that $1$ and the reduced words span $\mathcal A_\varepsilon$.
Each reduced word can be reordered according to its representative in
$R^\varepsilon$. For injectivity, let $L_a$ denote left multiplication
by $a\in\mathcal A_i$. By Proposition~\ref{prop:one-faced-epsilon-product},
the maps $a\mapsto\lambda_i(L_a)$ induce a homomorphism
$\alpha:\mathcal A_\varepsilon\to\mathcal L(\mathcal X)$. Put
$F(x)=\alpha(x)\xi$. Then $F(\mu(\xi))=\xi$ and, for
$\mathbf i\in R^\varepsilon$ and $a_k\in\mathcal A_{i_k}^\circ$,
\[
 F\bigl(\mu(a_1\otimes\cdots\otimes a_n)\bigr)
 =\lambda_{i_1}(L_{a_1})\cdots\lambda_{i_n}(L_{a_n})\xi
 =Q_{\mathbf i}(a_1\otimes\cdots\otimes a_n)
 =a_1\otimes\cdots\otimes a_n.
\]
Thus $F\circ\mu=\mathrm{id}_{\mathcal X}$.
In particular, we may identify each $\mathcal A_i$ with its canonical
image in $\mathcal A_\varepsilon$. For the case of $*$-algebras
with states, see~\cite[p.~397]{MR3626564}.

The decomposition gives unique unital linear functionals $\varphi,\psi$
on $\mathcal A_\varepsilon$ such that, for every nonempty reduced word,
\[
 \psi(a_1\cdots a_n)=0,\qquad
 \varphi(a_1\cdots a_n)=\prod_{k=1}^n\varphi_{i_k}(a_k).
\]
Indeed, these expressions are multilinear and invariant under
$\varepsilon$-commutations. For $a\in\mathcal A_i$, put
$a^\circ=a-\psi_i(a)1$. Then
\[
 \psi(a)=\psi_i(a)+\psi(a^\circ)=\psi_i(a),\qquad
 \varphi(a)=\psi_i(a)+\varphi_i(a^\circ)=\varphi_i(a).
\]
We call $(\varphi,\psi)$ the
\emph{canonical c-$\varepsilon$ product} of the pairs $(\varphi_i,\psi_i)$.
The canonical copies of the algebras are c-$\varepsilon$-independent.

Suppose now that each $\mathcal A_i$ is a unital $*$-algebra. Since
$(ab-ba)^*=b^*a^*-a^*b^*$, the defining ideal is $*$-invariant.
If the marginal functionals are self-adjoint and $u=a_1\cdots a_n$
is a nonempty reduced word, then $u^*=a_n^*\cdots a_1^*$ is reduced and
\[
 \psi(u^*)=0=\overline{\psi(u)},\qquad
 \varphi(u^*)=\prod_{k=1}^n\varphi_{i_k}(a_k^*)
 =\overline{\prod_{k=1}^n\varphi_{i_k}(a_k)}
 =\overline{\varphi(u)}.
\]
Thus $\varphi$ and $\psi$ are self-adjoint on $\mathcal A_\varepsilon$.

Recall that a linear functional $\varphi$ on a unital $*$-algebra
$\mathcal A$ over $\mathbb C$ is said to be \emph{positive} if
\[
 \varphi(a^*a)\geq0\qquad\text{for every }a\in\mathcal A.
\]
A \emph{state} on $\mathcal A$ is a positive linear functional $\varphi$
such that $\varphi(1)=1$.

\begin{proposition}
\label{ceps:positivity}
Suppose that each $\mathcal A_i$ is a unital $*$-algebra and that
$\varphi_i,\psi_i$ are states on $\mathcal A_i$. Then the canonical
c-$\varepsilon$ product functional $\varphi$ is a state on
$\mathcal A_\varepsilon$.
\end{proposition}

For unital $C^*$-algebras, this follows from Atkinson's result on
$\varepsilon$-products of unital completely positive maps~\cite[Equation~(2.1) and
Theorem~2.1]{Atkinson2019} by taking $\psi_i$ as the reference states
and $\varphi_i$ as the scalar-valued maps.

For general unital $*$-algebras, we adapt the Gram matrix argument
of~\cite[Lemma~2.1 and Theorem~2.2]{BLS1996}. In the next two lemmas
we require only that $\varphi_i$ and $\psi_i$ be unital and self-adjoint.

In what follows, we fix the factors and their indices in each reduced
word and allow the empty word $1$. We say that $\mathbf i=(i_1,\ldots,i_d)$
is \emph{initial} for $u$ if $\varepsilon$-commutations give
\[
 u=a_1\cdots a_d u',\qquad a_r\in\mathcal A_{i_r}^\circ.
\]
The selected factors are uniquely determined, since occurrences of
the same index retain their relative order (Lemma~\ref{lem:reduced-index}).

A set of factors can be moved to the beginning if and only if the
index of each selected factor is distinct from and compatible with
that of every preceding unselected factor. Indeed, each such pair
must be interchanged, and these interchanges suffice to move the
selected factors to the front in their original order. Such sets
are closed under unions. Thus for any $J\subseteq I$ there is a
largest set of factors with indices in $J$ that can be moved to
the beginning.

\begin{lemma}\label{ceps:lem:elementary-moment-recursion}
Let $u,v$ be reduced words with a common initial index $i$, and let
$J_i=\{j\in I:j\ne i,\ \varepsilon_{ij}=1\}$. Write
\[
 u=u_0au_1,\qquad v=v_0bv_1,\qquad a,b\in\ker\psi_i,
\]
where $u_0,v_0$ consist of the largest sets of factors with indices in
$J_i$ that can be moved to the beginning of $u,v$, respectively.
With $s=\psi_i(a^*b)$ and $t=\varphi_i(a^*b)$, we have
\[
 \varphi(u^*v)
 =s\,\varphi\bigl((u_0u_1)^*(v_0v_1)\bigr)
  +(t-s)\overline{\varphi(u_1)}\varphi(v_1)\varphi(u_0^*v_0).
\]
\end{lemma}

\begin{proof}
Since $i$ is initial and compatible with every index in $J_i$, we can
place $a,b$ just after $u_0,v_0$, respectively, or at the very beginning.
Thus $u_0u_1,v_0v_1$ are reduced. No initial index of $u_1$ or $v_1$
can be $i$ by reducedness, or belong to $J_i$ by maximality.

Put $c=a^*b-s1$, so that $\psi_i(c)=0$ and $\varphi_i(c)=t-s$.
Commuting $b$ past $u_0^*v_0$ gives
\[
 u^*v
 =u_1^*a^*u_0^*v_0bv_1
 =u_1^*(s1+c)u_0^*v_0v_1
 =s(u_0u_1)^*(v_0v_1)+u_1^*c\,u_0^*v_0v_1.
\]
Write $u_0^*v_0=\sum_{\ell=0}^L\gamma_\ell z_\ell$, where $z_0=1$
and the other $z_\ell$ are reduced words with indices in $J_i$.
We claim that $u_1^*cz_\ell v_1$ is reduced for every $\ell$.
Otherwise, among pairs of positions violating
reducedness, choose one of minimal distance. Since $cz_\ell$ is reduced, one
endpoint lies in $u_1^*$ or $v_1$. By minimality, its index is initial
in $u_1$ or $v_1$, respectively. If the other endpoint lies in $cz_\ell$, this index
belongs to $\{i\}\cup J_i$. If it lies in the opposite tail, the common
index must be distinct from and compatible with $i$, so it belongs to
$J_i$. Both cases are impossible. Hence
\begin{align*}
 \varphi(u^*v)
 &=s\,\varphi\bigl((u_0u_1)^*(v_0v_1)\bigr)
   +\sum_{\ell=0}^L\gamma_\ell\varphi(u_1^*cz_\ell v_1)\\
 &=s\,\varphi\bigl((u_0u_1)^*(v_0v_1)\bigr)
   +\overline{\varphi(u_1)}\varphi_i(c)\varphi(v_1)
      \sum_{\ell=0}^L\gamma_\ell\varphi(z_\ell)\\
 &=s\,\varphi\bigl((u_0u_1)^*(v_0v_1)\bigr)
   +(t-s)\overline{\varphi(u_1)}\varphi(v_1)\varphi(u_0^*v_0).
   \qedhere
\end{align*}
\end{proof}

For $\mathbf i=(i_1,\ldots,i_d)\in R^\varepsilon$, put
\[
 T(\mathbf i)=
 \{r\in[d]:i_s\ne i_r,\ \varepsilon_{i_ri_s}=1
                    \text{ for every }s>r\}.
\]
Thus a position belongs to this set if and only if it can be moved
to the right end of $\mathbf i$. If $\mathbf i$ is initial for both
reduced words $u,v$, we write
\[
 u=a_1\cdots a_d u',\qquad
 v=b_1\cdots b_d v',
 \qquad a_r,b_r\in\ker\psi_{i_r},
\]
and set
\[
 G_{\mathbf i}(u,v)
 =\overline{\varphi(u')}\varphi(v')
   \prod_{r\in[d]\setminus T(\mathbf i)}\psi_{i_r}(a_r^*b_r)
 \times\prod_{r\in T(\mathbf i)}
   \bigl(\varphi_{i_r}(a_r^*b_r)
       -\overline{\varphi_{i_r}(a_r)}\varphi_{i_r}(b_r)\bigr).
\]
Otherwise, we put $G_{\mathbf i}(u,v)=0$. Replacing $\mathbf i$ by
a commutation-equivalent sequence merely permutes the selected factors
and the corresponding positions in $T(\mathbf i)$, leaving the value
unchanged. For fixed $u,v$, only finitely many terms are nonzero.

\begin{lemma}\label{ceps:lem:elementary-gram-expansion}
For any two reduced words $u,v$, including the empty word, we have
\[
 \varphi(u^*v)
 =\overline{\varphi(u)}\varphi(v)
       +\sum_{\mathbf i\in R^\varepsilon}G_{\mathbf i}(u,v).
\]
\end{lemma}

\begin{proof}
Let $\mathcal I(u,v)$ denote the common initial sequences of $u,v$
up to commutation equivalence, including the empty sequence. Put
\[
 G_\varnothing(u,v)=\overline{\varphi(u)}\varphi(v),\qquad
 G(u,v)=\sum_{\mathbf j\in\mathcal I(u,v)}G_{\mathbf j}(u,v).
\]
We proceed by induction on the total length of $u,v$. If there is no
common initial index, then $u^*v$ is reduced. Indeed, a closest pair
violating reducedness would have one endpoint in each word and would
give a common initial index. Thus, also when either word is empty,
\[
 \varphi(u^*v)=\overline{\varphi(u)}\varphi(v)
 =G_\varnothing(u,v)=G(u,v).
\]

Now fix a common initial index $i$ and use the notation of
Lemma~\ref{ceps:lem:elementary-moment-recursion}. Put
\[
 \mathcal I_0=\mathcal I(u_0,v_0),\quad
 \mathcal I_1=\mathcal I(u_0u_1,v_0v_1),\qquad
 m=\overline{\varphi_i(a)}\varphi_i(b),\quad
 h=\overline{\varphi(u_1)}\varphi(v_1).
\]
Every factor selected by a common initial sequence omitting $i$ must
be able to pass the initial $i$, so its index lies in $J_i$.
In a common initial sequence containing $i$, its first occurrence corresponds to
$a,b$ and can be moved to the front. Deleting this occurrence and,
conversely, prepending $i$ give the decomposition
\[
 \mathcal I(u,v)
 =\mathcal I_0\sqcup\{(i,\mathbf j):\mathbf j\in\mathcal I_1\}.
\]
Here $\mathcal I_0$ consists precisely of the sequences in $\mathcal I_1$
with all indices in $J_i$, since neither $u_1$ nor $v_1$ has an
initial index in $J_i$.

For $\mathbf j\in\mathcal I_0$, we have
\begin{align*}
 G_{\mathbf j}(u_0u_1,v_0v_1)
 &=\overline{\varphi(u_1)}\varphi(v_1)\,G_{\mathbf j}(u_0,v_0)
 =hG_{\mathbf j}(u_0,v_0),\\
 G_{\mathbf j}(u,v)
 &=\overline{\varphi(au_1)}\varphi(bv_1)\,G_{\mathbf j}(u_0,v_0)\\
 &=\overline{\varphi_i(a)}\varphi_i(b)\,
   \overline{\varphi(u_1)}\varphi(v_1)\,G_{\mathbf j}(u_0,v_0)
 =mhG_{\mathbf j}(u_0,v_0).
\end{align*}
Prepending $i$ does not affect which of the other factors can be moved
to the right end. The first $i$ can be moved there exactly when
$\mathbf j\in\mathcal I_0$. Thus
\[
 G_{(i,\mathbf j)}(u,v)=
 \begin{cases}
 (t-m)hG_{\mathbf j}(u_0,v_0),&\mathbf j\in\mathcal I_0,\\
 sG_{\mathbf j}(u_0u_1,v_0v_1),&\mathbf j\in\mathcal I_1\setminus\mathcal I_0.
 \end{cases}
\]
Summing the three contributions gives
\begin{align*}
 G(u,v)
 &=\sum_{\mathbf j\in\mathcal I_0}G_{\mathbf j}(u,v)
   +\sum_{\mathbf j\in\mathcal I_0}G_{(i,\mathbf j)}(u,v)
   +\sum_{\mathbf j\in\mathcal I_1\setminus\mathcal I_0}G_{(i,\mathbf j)}(u,v)\\
 &=mhG(u_0,v_0)+(t-m)hG(u_0,v_0)\\
 &\quad+s\left(G(u_0u_1,v_0v_1)
     -\sum_{\mathbf j\in\mathcal I_0}G_{\mathbf j}(u_0u_1,v_0v_1)\right)\\
 &=thG(u_0,v_0)+s\bigl(G(u_0u_1,v_0v_1)-hG(u_0,v_0)\bigr)\\
 &=sG(u_0u_1,v_0v_1)+(t-s)hG(u_0,v_0).
\end{align*}
By induction and Lemma~\ref{ceps:lem:elementary-moment-recursion},
\[
 G(u,v)
 =s\,\varphi\bigl((u_0u_1)^*(v_0v_1)\bigr)
   +(t-s)\overline{\varphi(u_1)}\varphi(v_1)\varphi(u_0^*v_0)
 =\varphi(u^*v).\qedhere
\]
\end{proof}

\begin{lemma}\label{ceps:lem:positive-gram-terms}
Suppose that $\varphi_i,\psi_i$ are states for all $i\in I$. For every
$\mathbf i\in R^\varepsilon$ and any reduced words $u_1,\ldots,u_N$,
the matrix $\bigl(G_{\mathbf i}(u_r,u_s)\bigr)_{r,s=1}^N$ is positive
semidefinite.
\end{lemma}

\begin{proof}
If $\mathbf i=(i_1,\ldots,i_d)$ is not initial for $u_r$, the
corresponding row and column are zero. We may therefore assume that
$\mathbf i$ is initial for every $u_r$. Write
\[
 u_r=a_{r,1}\cdots a_{r,d}u_r',\qquad
 a_{r,k}\in\ker\psi_{i_k},\qquad
 b_{r,k}=a_{r,k}-\varphi_{i_k}(a_{r,k})1.
\]
Since
\[
 \varphi_{i_k}(b_{r,k}^*b_{s,k})
 =\varphi_{i_k}(a_{r,k}^*a_{s,k})
   -\overline{\varphi_{i_k}(a_{r,k})}\varphi_{i_k}(a_{s,k}),
\]
we have
\[
 G_{\mathbf i}(u_r,u_s)
 =\overline{\varphi(u_r')}\varphi(u_s')\prod_{k=1}^d B_k(r,s),
\]
where
\[
 B_k(r,s)=
 \begin{cases}
 \psi_{i_k}(a_{r,k}^*a_{s,k}),& k\notin T(\mathbf i),\\
 \varphi_{i_k}(b_{r,k}^*b_{s,k}),& k\in T(\mathbf i).
 \end{cases}
\]
Each $B_k$ is positive semidefinite by positivity of the marginal
states. Write $B_k(r,s)=\sum_{\ell=1}^N
\overline{\beta_{r,k,\ell}}\beta_{s,k,\ell}$. For $c_1,\ldots,c_N\in\mathbb C$,
\begin{align*}
 \sum_{r,s=1}^N\overline{c_r}c_sG_{\mathbf i}(u_r,u_s)
 &=\sum_{r,s=1}^N\overline{c_r\varphi(u_r')}\,c_s\varphi(u_s')
   \prod_{k=1}^d\left(\sum_{\ell=1}^N
        \overline{\beta_{r,k,\ell}}\beta_{s,k,\ell}\right)\\
 &=\sum_{\ell_1,\ldots,\ell_d=1}^N
   \left|\sum_{r=1}^N c_r\varphi(u_r')
      \prod_{k=1}^d\beta_{r,k,\ell_k}\right|^2\geq0.
   \qedhere
\end{align*}
\end{proof}

\begin{proof}[Proof of Proposition~\ref{ceps:positivity}]
Write $x=\sum_{r=1}^N c_ru_r\in\mathcal A_\varepsilon$ with $u_r$
reduced, allowing $u_r=1$. By
Lemmas~\ref{ceps:lem:elementary-gram-expansion}
and~\ref{ceps:lem:positive-gram-terms},
\begin{align*}
 \varphi(x^*x)-|\varphi(x)|^2
 &=\sum_{r,s=1}^N\overline{c_r}c_s
     \bigl(\varphi(u_r^*u_s)-\overline{\varphi(u_r)}\varphi(u_s)\bigr)\\
 &=\sum_{\mathbf i\in R^\varepsilon}\sum_{r,s=1}^N
      \overline{c_r}c_sG_{\mathbf i}(u_r,u_s)\geq0.
\end{align*}
Thus $\varphi(x^*x)\geq|\varphi(x)|^2\geq0$ and $\varphi(1)=1$.
\end{proof}

\subsection{\texorpdfstring{$\varepsilon$}{epsilon}-noncrossing partitions and cumulants}
\label{ceps:partition-notation}

We return to an arbitrary two-state noncommutative probability space
$(\mathcal A,\varphi,\psi)$ and a family $(\mathcal A_i)_{i\in I}$ of
unital subalgebras of $\mathcal A$. We make no independence assumption
in this subsection.

We first recall the decorated $\varepsilon$-noncrossing
partitions introduced in~\cite{EbrahimiFardPatrasSpeicher2018}.
For $n\geq1$, a map $\omega:[n]\to I$ is called a \emph{decoration}.
We denote by $P(n)$ the set of all partitions of $[n]$, ordered by
refinement. Thus $\pi\leq\sigma$ if every block of $\pi$ is contained
in a block of $\sigma$. Two distinct blocks $V,W$ of $\pi$ \emph{cross}
if, after interchanging $V$ and $W$ if necessary, there exist
$p<q<r<s$ such that $p,r\in V$ and $q,s\in W$. We denote by $NC(n)$
the set of partitions of $[n]$ with no crossing blocks.

A nonempty subset $V\subseteq[n]$ is said to be
\emph{$\omega$-monochromatic} if $\omega$ is constant on $V$. We denote
the common value by $\omega_V$. Following~\cite{MR3666726}, we write
$\pi\leq\omega$ if every block of $\pi$ is $\omega$-monochromatic.
When the decoration is clear, we simply call such a partition
monochromatic.

The restriction $\pi|_X$ of $\pi$ to a subset $X$ of its underlying
set consists of all nonempty intersections
$V\cap X$ with $V\in\pi$. We write $p\sim_\pi q$ if $p$ and $q$ belong
to the same block of $\pi$. For a nonempty finite ordered set $V$, we
denote the one-block partition by $1_V=\{V\}$. In particular,
$\pi|_V=1_V$ for each $V\in\pi$. We write $1_n=1_{[n]}$ and denote
the discrete partition of $[n]$ by $0_n=\{\{1\},\ldots,\{n\}\}$.

For restrictions of tuples and maps, we use the notation of
Section~\ref{sec:preliminaries}. Given $a=(a_1,\ldots,a_n)$, a nonempty
subset $V=\{v_1<\cdots<v_m\}\subseteq[n]$ and a linear functional $\eta$
on $\mathcal A$, we write
\[
 a_V=a_{v_1}\cdots a_{v_m},\qquad
 \eta_\pi(a)=\prod_{V\in\pi}\eta(a_V).
\]
In the sequel, when we write $\kappa_{\pi|_X}(a|_X)$ or
$\Kappa_{\pi|_X}(a|_X)$ for a nonempty set $X$, the decoration is
understood to be $\omega|_X$. If a face map is given, we also restrict
it to $X$.

For $\sigma\in S_n$, the image of $\pi$ under $\sigma$ is
$\sigma\cdot\pi=\{\sigma(V):V\in\pi\}$ with decoration $\sigma\cdot\omega$.
We use the same notation for the action on sets of partitions.

\begin{definition}\label{ceps:def:decorated-partitions}
Let $\pi\in P(n)$ be a partition with decoration $\omega:[n]\to I$.
\begin{enumerate}[(1)]
\item\label{def:allowed-move-decorated-partition}
An adjacent transposition $\tau_k=(k,k+1)$ is an \emph{allowed move} if
$\varepsilon_{\omega(k),\omega(k+1)}=1$ and either
$\omega(k)\ne\omega(k+1)$ or $k$ and $k+1$ belong to different blocks
of $\pi$. An \emph{allowed permutation} is a product of adjacent
transpositions, each of which is allowed for the decorated partition
obtained after the preceding moves. We allow the empty product.

\item\label{def:epsilon-reduction}
A block $V\in\pi$ is \emph{reducible} if an allowed permutation takes
$V$ to an interval. A \emph{reduction} consists of deleting the resulting
interval block and relabeling the remaining points, if any, in increasing
order while preserving their decorations.

\item\label{def:epsilon-noncrossing-partition}
We call $\pi$ \emph{$\varepsilon$-noncrossing} if all its blocks can be
deleted by successive reductions. We denote the set of such partitions
by $P^{\omega,\varepsilon}(n)$.

\item
Two distinct blocks $V,W\in\pi$ are \emph{completely
$\varepsilon$-compatible} if
\[
 \varepsilon_{\omega(v),\omega(w)}=1
 \qquad\text{for every }v\in V\text{ and }w\in W.
\]

\item\label{ceps:def:inner-exterior}
Suppose that $\pi\in P^{\omega,\varepsilon}(n)$. A block $V\in\pi$ is
\emph{$\varepsilon$-inner} if some $W\in\pi$ distinct from $V$ is not
completely $\varepsilon$-compatible with $V$ and
\[
 \min W<v<\max W\qquad\text{for some }v\in V.
\]
Otherwise, $V$ is \emph{$\varepsilon$-outer}. We denote the sets of
inner and outer blocks by $\IntE(\pi)$ and $\ExtE(\pi)$, respectively.
\end{enumerate}
\end{definition}

\begin{remark}
If $\varepsilon_{ii}=1$, an allowed move may interchange two occurrences
of $i$ in different blocks. Such a move is distinct from an
$\varepsilon$-commutation and requires no commutativity within
$\mathcal A_i$. We therefore keep the diagonal entries of $\varepsilon$
in the combinatorial description. Changing these entries may change
the partitions and the cumulants, but each choice yields a
characterization of the same independence relation
(see~\cite[Theorem~11]{EbrahimiFardPatrasSpeicher2018}).
\end{remark}

For a nonempty finite ordered set $X=\{x_1<\cdots<x_m\}$, we call the
order-preserving bijection $\operatorname{std}_X:X\to[m]$ given by
$\operatorname{std}_X(x_j)=j$ the \emph{standardization} of $X$.
For a decoration $\omega:X\to I$, we denote by
$P^{\omega,\varepsilon}(X)$ the set of partitions of $X$ whose
standardizations belong to
$P^{\omega\circ\operatorname{std}_X^{-1},\varepsilon}(m)$.

By~\cite[Corollary~4]{EbrahimiFardPatrasSpeicher2018}, we have
$\pi|_X\in P^{\omega|_X,\varepsilon}(X)$ for every nonempty subset $X$
whenever $\pi\in P^{\omega,\varepsilon}(n)$. Moreover,
$P^{\omega,\varepsilon}(n)$ is a lattice with respect to the refinement
order and its meet agrees with that of $P(n)$
(see~\cite[Proposition~5]{EbrahimiFardPatrasSpeicher2018}).

A monochromatic block $V\in\pi$ is reducible if and only if
\[
\varepsilon_{\omega_V,\omega(k)}=1
\qquad
\text{for every }k\in[\min V,\max V]\setminus V.
\]
Indeed, to make $V$ an interval, we must interchange each such $k$
with at least one element of $V$. Conversely, under the above condition,
we may move these points, in increasing order, to the left of $V$ by
allowed moves.

For monochromatic blocks $V,W$, we simply say that they are compatible
if $\varepsilon_{\omega_V,\omega_W}=1$ and incompatible otherwise.

When all diagonal entries of $\varepsilon$ are zero, the following
crossing criterion appears in the discussion after Definition~5.1
in~\cite{SpeicherWysoczanski2016}. We prove it for arbitrary diagonal
entries.

\begin{lemma}\label{ceps:lem:crossing-and-nesting}
Let $\pi\in P(n)$ be $\omega$-monochromatic. Then
$\pi\in P^{\omega,\varepsilon}(n)$ if and only if every pair of crossing
blocks $V,W$ satisfies $\varepsilon_{\omega_V,\omega_W}=1$.
\end{lemma}

\begin{proof}
Allowed moves preserve the relative order of the points of any two
incompatible blocks. If these blocks cross, neither can be made into
an interval while the other is present. This proves necessity.

Suppose now that every pair of crossing blocks is compatible. Let $V,W$
be incompatible blocks and suppose that $w<v<w'$ for some $v\in V$
and consecutive elements $w,w'$ of $W$. If $u\in V$ were outside
$(w,w')$, we would have either $u<w<v<w'$ or $w<v<w'<u$. Both orders
give a crossing. Hence $V\subseteq(w,w')$.

Choose $V\in\pi$ with $\max V-\min V$ minimal. By the preceding
observation, if a block $W$ incompatible with $V$ had a point between
$\min V$ and $\max V$, then $\max W-\min W<\max V-\min V$. Hence $V$
is reducible. After we reduce $V$, the relative order of the points of
any two remaining incompatible blocks is unchanged. The crossing
condition thus holds after each reduction, so we can delete all the
blocks.
\end{proof}

In particular, for a monochromatic $\pi\in P^{\omega,\varepsilon}(n)$,
a block $V$ is $\varepsilon$-inner if and only if it lies strictly
between two consecutive elements of an incompatible block. This follows
from Definition~\ref{ceps:def:decorated-partitions}(\ref{ceps:def:inner-exterior})
and the observation in the preceding proof.

Fix $n\geq1$, a decoration $\omega:[n]\to I$, and a tuple
$a=(a_1,\ldots,a_n)$ with $a_k\in\mathcal A_{\omega(k)}$.
Following~\cite[Definition~5]{EbrahimiFardPatrasSpeicher2018}, we denote by
$\kappa_\omega=\kappa_{1_n}$ the $\varepsilon$-cumulant with respect
to $\psi$ and by $\kappa_{1_V}$ the one-block cumulant on $V$. Thus
\begin{equation*}
 \psi(a_1\cdots a_n)
 =\sum_{\pi\in P^{\omega,\varepsilon}(n)}
   \kappa_\pi(a_1,\ldots,a_n),
 \qquad
 \kappa_\pi(a)
 =\prod_{V\in\pi}\kappa_{\pi|_V}(a|_V).
\end{equation*}

\begin{definition}\label{ceps:def:conditional-cumulants}
We define the \emph{conditional $\varepsilon$-cumulants}
$\Kappa_\omega=\Kappa_{1_n}$ with respect to $(\varphi,\psi)$
recursively by
\begin{equation*}
 \varphi(a_1\cdots a_n)
 =\sum_{\pi\in P^{\omega,\varepsilon}(n)}
   \Kappa_\pi(a_1,\ldots,a_n),
\end{equation*}
where
\begin{equation*}
 \Kappa_\pi(a)
 =
 \prod_{V\in\IntE(\pi)}
       \kappa_{\pi|_V}(a|_V)
 \prod_{V\in\ExtE(\pi)}
       \Kappa_{\pi|_V}(a|_V).
\end{equation*}
\end{definition}

Since the only block of $1_n$ is outer, separating its contribution
gives
\[
 \Kappa_\omega(a)
 =\varphi(a_1\cdots a_n)
  -\sum_{\substack{\pi\in P^{\omega,\varepsilon}(n)\\ \pi\ne 1_n}}
    \Kappa_\pi(a).
\]
The same recursion holds for $\kappa$ with $\psi$ in place of $\varphi$.
Every factor in the sum has order less than $n$, so the existence and
uniqueness of both families follow by induction on $n$.

For the constant decoration $\underline i_m:[m]\to I$
with value $i$, we call
\[
 \kappa_{i,m}:=\kappa_{\underline i_m},
 \qquad
 \Kappa_{i,m}:=\Kappa_{\underline i_m}
\]
the \emph{marginal cumulants} of the $i$th algebra. For fixed
$\varepsilon_{ii}$, they depend only on $\varphi|_{\mathcal A_i}$ and
$\psi|_{\mathcal A_i}$.

For example, let $\omega=(i,j,i)$ with $i\ne j$ and
$\pi=\{\{1,3\},\{2\}\}$. At order one we have
$\kappa_{j,1}(a_2)=\psi(a_2)$ and $\Kappa_{j,1}(a_2)=\varphi(a_2)$.
At order two the only partition other than $1_2$ consists of two
outer singletons. Hence
\[
 \Kappa_{i,2}(a_1,a_3)
 =\varphi(a_1a_3)-\Kappa_{i,1}(a_1)\Kappa_{i,1}(a_3)
 =\varphi(a_1a_3)-\varphi(a_1)\varphi(a_3).
\]
In $\pi$, the block $\{1,3\}$ is outer, whereas $\{2\}$ is inner
precisely when $\varepsilon_{ij}=0$. Thus
\[
 \Kappa_\pi(a_1,a_2,a_3)
 =\bigl(\varphi(a_1a_3)-\varphi(a_1)\varphi(a_3)\bigr)
 \begin{cases}
 \psi(a_2),&\varepsilon_{ij}=0,\\
 \varphi(a_2),&\varepsilon_{ij}=1.
 \end{cases}
\]

For a constant decoration, Lemma~\ref{ceps:lem:crossing-and-nesting}
gives
\begin{equation*}
 P^{\underline i_m,\varepsilon}(m)
 =
 \begin{cases}
 NC(m),&\varepsilon_{ii}=0,\\
 P(m),&\varepsilon_{ii}=1.
 \end{cases}
\end{equation*}
Consequently, if $\varepsilon_{ii}=0$, then $\kappa_{i,m}$ are the
free cumulants with respect to $\psi|_{\mathcal A_i}$ and
$\Kappa_{i,m}$ are the c-free cumulants with respect to
$(\varphi|_{\mathcal A_i},\psi|_{\mathcal A_i})$ as
in~\cite[Definition~2.12]{MR3666726}. On the other hand, if
$\varepsilon_{ii}=1$, then all blocks are $\varepsilon$-outer. In this
case, $\kappa_{i,m}$ and $\Kappa_{i,m}$ are the classical cumulants
with respect to $\psi|_{\mathcal A_i}$ and $\varphi|_{\mathcal A_i}$,
respectively.

\subsection{The product moment formula and mixed cumulants}

For a decoration $\omega:[n]\to I$, write
\[
 \mathcal P_\omega
 =\{\pi\in P^{\omega,\varepsilon}(n):\pi\leq\omega\}.
\]
Following the argument for conditional freeness
in~\cite[proof of Theorem~3.1 and the following Remark~(1)]{BLS1996},
we define the multilinear functional
\[
 \mathsf M_\omega(a)
 =\sum_{\pi\in\mathcal P_\omega}\Kappa_\pi(a),
 \qquad a=(a_1,\ldots,a_n),\quad a_k\in\mathcal A_{\omega(k)}.
\]
Only marginal cumulants occur in this sum. To show that
$\mathsf M_\omega(a)=\varphi(a_1\cdots a_n)$ under
c-$\varepsilon$-independence, we first examine how $\mathsf M_\omega$
behaves under deletion of a unit, multiplication of adjacent factors
from the same algebra, and $\varepsilon$-commutations.

Recall from~\cite[Lemma~6]{EbrahimiFardPatrasSpeicher2018} that
$\kappa_\omega$ vanishes if its order is at least two and one of its
arguments is the unit. Also, $\kappa_{i,1}(1)=1$.

\begin{lemma}\label{ceps:lem:unit-cumulants}
We have $\Kappa_{i,1}(1)=1$. If $m\geq2$ and $a_1,\ldots,a_m\in\mathcal A_i$
with $a_r=1$ for some $r$, then $\Kappa_{i,m}(a_1,\ldots,a_m)=0$.
\end{lemma}

\begin{proof}
We have $\Kappa_{i,1}(1)=\varphi(1)=1$. For $m\geq2$, we proceed by
induction on $m$ for both choices of $\varepsilon_{ii}$
(see also~\cite[Proposition~4.16]{MR3666726} for the c-free case
with all faces on the left). Suppose that $a_r=1$, and let
$\widehat a$ be obtained by deleting $a_r$ from $a=(a_1,\ldots,a_m)$.
In a partition other than
$1_m$, a nonsingleton block containing $r$ contributes zero by induction
if it is outer and by the unit property of $\kappa$ if it is inner.
Deleting the singleton $\{r\}$ preserves the status of all other blocks.
Hence
\begin{align*}
 \varphi(a_1\cdots a_m)
 &=\Kappa_{i,m}(a)
   +\sum_{\substack{\pi\in P^{\underline i_m,\varepsilon}(m)\\
                     \{r\}\in\pi}}\Kappa_\pi(a)
 =\Kappa_{i,m}(a)
   +\sum_{\sigma\in P^{\underline i_{m-1},\varepsilon}(m-1)}
      \Kappa_\sigma(\widehat a)\\
 &=\Kappa_{i,m}(a)+\varphi(a_1\cdots a_{r-1}a_{r+1}\cdots a_m).
\end{align*}
Since $a_r=1$, this gives $\Kappa_{i,m}(a)=0$.
\end{proof}

For $n\geq2$ and $1\leq r<n$, let $q:[n]\to[n-1]$ be the
order-preserving surjection identifying $r$ and $r+1$. For a partition
$\tau$ of a nonempty subset $U\subseteq[n]$, let $q_*\tau$ denote the
partition of $q(U)$ generated by the sets $q(B)$, $B\in\tau$.
For $a=(a_1,\ldots,a_n)$, write
\[
 b=(a_1,\ldots,a_{r-1},a_ra_{r+1},a_{r+2},\ldots,a_n).
\]

\begin{lemma}
\label{ceps:lem:product-argument}
If $n=m+1$ and $a_1,\ldots,a_{m+1}\in\mathcal A_i$, then
\[
 \Kappa_{i,m}(b)
 =\sum_{\substack{\tau\in P^{\underline i_{m+1},\varepsilon}(m+1)\\
                   q_*\tau=1_m}}
   \prod_{V\in\IntE(\tau)}
       \kappa_{i,|V|}(a|_V)
   \prod_{V\in\ExtE(\tau)}
       \Kappa_{i,|V|}(a|_V).
\]
\end{lemma}

\begin{proof}
Let $\eta_r$ be the partition of $[m+1]$ whose only nonsingleton
block is $\{r,r+1\}$. With the join taken in $P(m+1)$, we have
\[
 q^{-1}(q_*\tau)=\tau\vee\eta_r,\qquad
 q_*\tau=1_m\ \Longleftrightarrow\ \tau\vee\eta_r=1_{m+1},
\]
where $q^{-1}\sigma=\{q^{-1}(V):V\in\sigma\}$. If $\varepsilon_{ii}=0$,
applying~\cite[Lemma~4.21]{MR3666726} with all faces on the left gives
\[
 \Kappa_{i,m}(b)
 =\sum_{\substack{\tau\in NC(m+1)\\\tau\vee\eta_r=1_{m+1}}}
     \Kappa_\tau(a)
 =\sum_{\substack{\tau\in NC(m+1)\\q_*\tau=1_m}}\Kappa_\tau(a).
\]

For $\varepsilon_{ii}=1$, all partitions are $\varepsilon$-noncrossing
and all blocks are outer. The identity is the product formula of Leonov
and Shiryaev~\cite{LeonovShiryaev1959}. To see that it holds for
noncommuting arguments, observe that $b_V=a_{q^{-1}(V)}$ for
every $V\subseteq[m]$, $V\ne\varnothing$, since $a_r$ and $a_{r+1}$
are adjacent. For $\sigma\in P(m)$, the moment formula on each block
therefore gives
\[
 \sum_{\substack{\tau\in P(m+1)\\q_*\tau\leq\sigma}}\Kappa_\tau(a)
 =\sum_{\tau\leq q^{-1}\sigma}\Kappa_\tau(a)
 =\prod_{V\in\sigma}\varphi(a_{q^{-1}(V)})
 =\prod_{V\in\sigma}\varphi(b_V)
 =\sum_{\rho\leq\sigma}\Kappa_\rho(b).
\]
By Möbius inversion on $P(m)$,
\[
 \sum_{\substack{\tau\in P(m+1)\\q_*\tau=\sigma}}\Kappa_\tau(a)
 =\Kappa_\sigma(b).
\]
Taking $\sigma=1_m$ proves the formula.
\end{proof}

\begin{lemma}\label{ceps:lem:global-contraction-fiber}
Suppose that $\omega(r)=\omega(r+1)=i$ and write
$\omega=\widehat\omega\circ q$. For every monochromatic partition
$\sigma\in P^{\widehat\omega,\varepsilon}(n-1)$, we have
\[
 \sum_{\substack{\pi\in P^{\omega,\varepsilon}(n),\ \pi\leq\omega\\
                   q_*\pi=\sigma}}
   \Kappa_\pi(a)
 =\Kappa_\sigma(b).
\]
\end{lemma}

\begin{proof}
We first check that $q_*\pi$ is monochromatic and
$\varepsilon$-noncrossing whenever $\pi$ is. Let $A,B$ be the blocks
containing $r,r+1$, respectively, possibly with $A=B$. Both have
index $i$. If $H$ is any other block with $\varepsilon_{i,\omega_H}=0$
and $h<h'$ are consecutive in $H$, Lemma~\ref{ceps:lem:crossing-and-nesting}
gives
\[
 A\cap(h,h')\ne\varnothing
 \ \Longleftrightarrow\ h<r<h'
 \ \Longleftrightarrow\ h<r+1<h'
 \ \Longleftrightarrow\ B\cap(h,h')\ne\varnothing.
\]
Whenever these conditions hold, $A\cup B\subseteq(h,h')$. Hence
merging $A,B$ creates no crossing with $H$.

Fix $\sigma$ as in the statement. Let $V\in\sigma$ contain $r$, put
$U=q^{-1}(V)$, and set
\[
 \mathcal T=\{\tau\in P^{\omega|_U,\varepsilon}(U):q_*\tau=1_V\}.
\]
The partitions in the sum are precisely
\[
 \pi(\tau)=\tau\cup
 \{q^{-1}(H'):H'\in\sigma,\ H'\ne V\},\qquad \tau\in\mathcal T.
\]
Indeed, contraction leaves the blocks outside $U$ unchanged up to
relabeling. Conversely, any crossing between a block of $\tau$ and
an incompatible outside block would persist after contraction, since
no point of the outside block lies between $r$ and $r+1$.

Since $q_*\tau=1_V$, each $W\in\tau$ meets $\{r,r+1\}$. Thus for
$h\in[n]\setminus U$,
\begin{align*}
 \min V<q(h)<\max V
 &\ \Longleftrightarrow\ \min U<h<\max U\\
 &\ \Longleftrightarrow\ \min W<h<\max W\text{ for some }W\in\tau.
\end{align*}
All blocks of $\tau$ have index $i$. By
Definition~\ref{ceps:def:decorated-partitions}(\ref{ceps:def:inner-exterior}),
each outside block $q^{-1}(H')$ is therefore inner in $\pi(\tau)$ exactly
when $H'$ is inner in $\sigma$. Their common contribution is
\[
 C=\prod_{\substack{H'\in\IntE(\sigma)\\H'\ne V}}
      \kappa_{\widehat\omega_{H'},|H'|}(b|_{H'})
   \prod_{\substack{H'\in\ExtE(\sigma)\\H'\ne V}}
      \Kappa_{\widehat\omega_{H'},|H'|}(b|_{H'}).
\]

Write $U=\{u_1<\cdots<u_p\}$ with $u_j=r$ and $u_{j+1}=r+1$. Then
\[
 b|_V=(a_{u_1},\ldots,a_{u_{j-1}},a_ra_{r+1},
                  a_{u_{j+2}},\ldots,a_{u_p}).
\]
If $V$ is inner, it lies between consecutive points of an incompatible
block. Hence every $W\in\tau$ is inner in $\pi(\tau)$. Applying the
product formula for free cumulants~\cite[Theorem~2.2]{KrawczykSpeicher2000}
if $\varepsilon_{ii}=0$ and for classical cumulants~\cite{LeonovShiryaev1959}
if $\varepsilon_{ii}=1$, we obtain
\[
 \sum_{\tau\in\mathcal T}\Kappa_{\pi(\tau)}(a)
 =C\sum_{\tau\in\mathcal T}\prod_{W\in\tau}\kappa_{i,|W|}(a|_W)
 =C\,\kappa_{i,|V|}(b|_V)=\Kappa_\sigma(b).
\]
If $V$ is outer, no incompatible outside block encloses a point of $U$.
Thus $W\in\tau$ is inner in $\pi(\tau)$ exactly when it is inner in
$\tau$. By Lemma~\ref{ceps:lem:product-argument},
\begin{align*}
 \sum_{\tau\in\mathcal T}\Kappa_{\pi(\tau)}(a)
 &=C\sum_{\tau\in\mathcal T}
     \prod_{W\in\IntE(\tau)}\kappa_{i,|W|}(a|_W)
     \prod_{W\in\ExtE(\tau)}\Kappa_{i,|W|}(a|_W)\\
 &=C\,\Kappa_{i,|V|}(b|_V)=\Kappa_\sigma(b).
 \qedhere
\end{align*}
\end{proof}

\begin{lemma}\label{ceps:lem:normal-moves}
The functionals $\mathsf M_\omega$ have the following properties.
\begin{enumerate}[(1)]
\item If $\tau_r=(r,r+1)$ is an $\varepsilon$-commutation for $\omega$,
      then $\mathsf M_{\tau_r\cdot\omega}(\tau_r\cdot a)=\mathsf M_\omega(a)$.
\item If $n\geq2$ and $a_k=1$ for some $k\in[n]$, let $\widehat\omega$
      and $\widehat a$ be obtained from $\omega$ and $a$ by deleting
      position $k$. Then
      $\mathsf M_\omega(a)=\mathsf M_{\widehat\omega}(\widehat a)$.
      For $n=1$, we have $\mathsf M_{\underline i_1}(1)=1$.
\item If $\omega(r)=\omega(r+1)$, then
      $\mathsf M_\omega(a)=\mathsf M_{\widehat\omega}(b)$, with the
      notation of Lemma~\ref{ceps:lem:global-contraction-fiber}.
\end{enumerate}
\end{lemma}

\begin{proof}
For (1), the transposition preserves the relative order of points of
incompatible blocks and the order of the arguments in each block.
By Lemma~\ref{ceps:lem:crossing-and-nesting},
\[
 \tau_r\cdot\mathcal P_\omega=\mathcal P_{\tau_r\cdot\omega},\qquad
 \IntE(\tau_r\cdot\pi)=\{\tau_r(V):V\in\IntE(\pi)\},
\]
and likewise for the outer blocks. Thus
\[
 \mathsf M_{\tau_r\cdot\omega}(\tau_r\cdot a)
 =\sum_{\pi\in\mathcal P_\omega}\Kappa_{\tau_r\cdot\pi}(\tau_r\cdot a)
 =\sum_{\pi\in\mathcal P_\omega}\Kappa_\pi(a)=\mathsf M_\omega(a).
\]

For (2), the unit properties of the cumulants
in~\cite[Lemma~6]{EbrahimiFardPatrasSpeicher2018} and
Lemma~\ref{ceps:lem:unit-cumulants} imply that only partitions
containing the singleton $\{k\}$ can contribute. Its factor is $1$.
For $n\geq2$, deleting or inserting this singleton preserves the
crossing condition and the inner or outer status of every other block.
Hence
\[
 \mathsf M_\omega(a)
 =\sum_{\substack{\pi\in\mathcal P_\omega\\\{k\}\in\pi}}\Kappa_\pi(a)
 =\sum_{\sigma\in\mathcal P_{\widehat\omega}}\Kappa_\sigma(\widehat a)
 =\mathsf M_{\widehat\omega}(\widehat a).
\]
For $n=1$, $\mathsf M_{\underline i_1}(1)=\Kappa_{i,1}(1)=1$.

For (3), the proof of Lemma~\ref{ceps:lem:global-contraction-fiber}
shows that $q_*\pi\in\mathcal P_{\widehat\omega}$ whenever
$\pi\in\mathcal P_\omega$. Applying the lemma to each inner sum gives
\[
 \mathsf M_\omega(a)
 =\sum_{\sigma\in\mathcal P_{\widehat\omega}}
   \sum_{\substack{\pi\in\mathcal P_\omega\\q_*\pi=\sigma}}\Kappa_\pi(a)
 =\sum_{\sigma\in\mathcal P_{\widehat\omega}}\Kappa_\sigma(b)
 =\mathsf M_{\widehat\omega}(b).\qedhere
\]
\end{proof}

\begin{lemma}\label{ceps:lem:inner-singleton}
Let $\omega\in I_n^\varepsilon$. Every non-discrete monochromatic
partition $\pi\in P^{\omega,\varepsilon}(n)$ has an
$\varepsilon$-inner singleton block.
\end{lemma}

\begin{proof}
Among all pairs of consecutive elements of non-singleton blocks,
choose $v<v'$ such that $v'-v$ is minimal. Let $V$ be the block
containing these two elements. By reducedness, there exists $t$ such
that
\[
 v<t<v',\qquad \omega(t)\ne\omega_V,\qquad
 \varepsilon_{\omega_V,\omega(t)}=0.
\]
The block $W$ containing $t$ cannot cross $V$ by
Lemma~\ref{ceps:lem:crossing-and-nesting}. Hence $W\subset(v,v')$.
If $w<w'$ were consecutive in $W$, we would have
\[
 v<w<w'<v',\qquad w'-w<v'-v,
\]
contrary to the choice of $v,v'$. Thus $W=\{t\}$ is an inner singleton.
\end{proof}

\begin{proposition}
\label{ceps:moment-formula}
Let $(\mathcal A_i)_{i\in I}$ be a c-$\varepsilon$-independent family
in $(\mathcal B,\varphi,\psi)$. Then for every
decoration $\omega:[n]\to I$ and all $a_k\in\mathcal A_{\omega(k)}$,
we have
\begin{align*}
 \psi(a_1\cdots a_n)
 &=\sum_{\substack{\pi\in P^{\omega,\varepsilon}(n)\\
                    \pi\leq\omega}}
     \prod_{V\in\pi}\kappa_{\omega_V,|V|}(a|_V),
 \\
 \varphi(a_1\cdots a_n)
 &=\sum_{\substack{\pi\in P^{\omega,\varepsilon}(n)\\
                    \pi\leq\omega}}
     \prod_{V\in\IntE(\pi)}
       \kappa_{\omega_V,|V|}(a|_V)
     \prod_{V\in\ExtE(\pi)}
       \Kappa_{\omega_V,|V|}(a|_V).
\end{align*}
\end{proposition}

\begin{proof}
The family is $\varepsilon$-independent with respect to $\psi$.
By~\cite[Theorem~11 and Corollary~15]{EbrahimiFardPatrasSpeicher2018},
every mixed $\varepsilon$-cumulant with respect to $\psi$ vanishes.
Hence
\[
 \psi(a_1\cdots a_n)
 =\sum_{\pi\in P^{\omega,\varepsilon}(n)}\kappa_\pi(a)
 =\sum_{\pi\in\mathcal P_\omega}
    \prod_{V\in\pi}\kappa_{\omega_V,|V|}(a|_V).
\]

For the second formula, we prove $\mathsf M_\omega(a)=\varphi(a_1\cdots a_n)$
by induction on $n$. We have $\mathsf M_{\underline i_1}(a_1)
=\Kappa_{i,1}(a_1)=\varphi(a_1)$. If $\omega$ is not reduced, choose
a commutation permutation $\sigma$ bringing two equal indices together,
as observed after Definition~\ref{ceps:def:strict}. Let $\widehat\omega,b$
be obtained from $\sigma\cdot\omega,\sigma\cdot a$ by contracting
these positions. By parts~(1) and~(3) of Lemma~\ref{ceps:lem:normal-moves}
and the induction hypothesis,
\[
 \mathsf M_\omega(a)
 =\mathsf M_{\sigma\cdot\omega}(\sigma\cdot a)
 =\mathsf M_{\widehat\omega}(b)
 =\varphi(b_1\cdots b_{n-1})=\varphi(a_1\cdots a_n).
\]

Now suppose that $\omega$ is reduced. Put $x_k=a_k-\psi(a_k)1$ and
$x=(x_1,\ldots,x_n)$. We relabel each subset $S\subseteq[n]$ in
increasing order and use the conventions $x_\varnothing=1$ and
$\mathsf M_\varnothing=1$. By multilinearity and
Lemma~\ref{ceps:lem:normal-moves}(2),
\begin{align*}
 \varphi(a_1\cdots a_n)-\mathsf M_\omega(a)
 &=\sum_{S\subseteq[n]}
     \left(\prod_{k\notin S}\psi(a_k)\right)
     \bigl(\varphi(x_S)-\mathsf M_{\omega|_S}(x|_S)\bigr)\\
 &=\varphi(x_1\cdots x_n)-\mathsf M_\omega(x),
\end{align*}
where the terms with $S\subsetneq[n]$ vanish by induction.
By Lemma~\ref{ceps:lem:inner-singleton},
each $\pi\in\mathcal P_\omega\setminus\{0_n\}$ has an inner singleton
$\{k\}$, so $\Kappa_\pi(x)$ contains the factor
$\kappa_{\omega(k),1}(x_k)=\psi(x_k)=0$. Hence
\[
 \mathsf M_\omega(x)
 =\Kappa_{0_n}(x)
 =\prod_{k=1}^n\Kappa_{\omega(k),1}(x_k)
 =\prod_{k=1}^n\varphi(x_k)=\varphi(x_1\cdots x_n),
\]
where the last equality follows from Definition~\ref{ceps:def:strict}.
\end{proof}

A cumulant indexed by $\omega$ is called \emph{mixed} if $\omega$
is not constant.

\begin{theorem}\label{ceps:thm:mixed-vanishing}
Let $(\mathcal A_i)_{i\in I}$ be a family of unital subalgebras in
$(\mathcal A,\varphi,\psi)$ such that $[\mathcal A_i,\mathcal A_j]=0$
whenever $i\ne j$ and $\varepsilon_{ij}=1$. Then the following are
equivalent.
\begin{enumerate}[(1)]
\item The family is c-$\varepsilon$-independent.
\item For every $n\geq2$, every nonconstant decoration
      $\omega:[n]\to I$, and all $a_k\in\mathcal A_{\omega(k)}$,
      \[
      \kappa_\omega(a_1,\ldots,a_n)=0,
      \qquad
      \Kappa_\omega(a_1,\ldots,a_n)=0.
      \]
\end{enumerate}
\end{theorem}

\begin{proof}
Suppose that (1) holds. We prove (2) by simultaneous induction on
the order of the two cumulants. There are no mixed cumulants of
order one. Let $\omega:[n]\to I$ be nonconstant, with $n\geq2$.
If $\pi\nleq\omega$ and $\pi\ne 1_n$, then $\pi$ has a block $V$
with $|V|<n$ and $\omega|_V$ nonconstant. Its factor vanishes by
induction in both moment formulas. Since $1_n\nleq\omega$ and its
only block is outer, Proposition~\ref{ceps:moment-formula} gives
\begin{align*}
 \kappa_\omega(a)
 &=\sum_{\substack{\pi\in P^{\omega,\varepsilon}(n)\\\pi\nleq\omega}}
       \kappa_\pi(a)
 =\psi(a_1\cdots a_n)-\sum_{\pi\in\mathcal P_\omega}\kappa_\pi(a)=0,\\
 \Kappa_\omega(a)
 &=\sum_{\substack{\pi\in P^{\omega,\varepsilon}(n)\\\pi\nleq\omega}}
       \Kappa_\pi(a)
 =\varphi(a_1\cdots a_n)-\sum_{\pi\in\mathcal P_\omega}\Kappa_\pi(a)=0.
\end{align*}

Conversely, suppose that (2) holds. Only monochromatic partitions
can contribute to either moment formula. Let $\omega\in I_n^\varepsilon$
and $\psi(a_k)=0$ for all $k$. By Lemma~\ref{ceps:lem:inner-singleton},
every $\pi\in\mathcal P_\omega\setminus\{0_n\}$ has an inner singleton
$\{k\}$ and thus contributes a factor $\psi(a_k)=0$ to both sums.
It follows that
\begin{align*}
 \psi(a_1\cdots a_n)
 &=\sum_{\pi\in\mathcal P_\omega}\kappa_\pi(a)
 =\kappa_{0_n}(a)=\prod_{k=1}^n\psi(a_k)=0,\\
 \varphi(a_1\cdots a_n)
 &=\sum_{\pi\in\mathcal P_\omega}\Kappa_\pi(a)
 =\Kappa_{0_n}(a)=\prod_{k=1}^n\varphi(a_k).
\end{align*}
Together with the assumed commutation relations, this proves (1).
\end{proof}

\section{Bi-\texorpdfstring{$\varepsilon$}{epsilon}-Noncrossing Partitions and Diagrams}
\label{sec:bi-epsilon-diagrams}

In this section, we introduce two-faced partitions by relabeling
the decorated partitions of Section~\ref{ceps:section} according to the
face order. We then give a recursive construction of the diagrams
that describe the left and right actions for both states.

\subsection{The face order and noncrossing partitions}

For $n\in\mathbb{N}$, let
\[
\chi:[n]\to\{\ell,r\}, \qquad \omega:[n]\to I,
\]
and let $\varepsilon$ be as in Section~\ref{sec:preliminaries}.

We write
\[
\chi^{-1}(\ell)=\{i_1<\cdots<i_p\}, \qquad
\chi^{-1}(r)=\{j_1<\cdots<j_{n-p}\}.
\]

We define a permutation $s_\chi\in S_n$ by
\[
s_\chi(k)=
\begin{cases}
i_k, & 1\le k\le p,\\[4pt]
j_{n-k+1}, & p<k\le n.
\end{cases}
\]
We write $u\prec_\chi v$ if $s_\chi^{-1}(u)<s_\chi^{-1}(v)$.

\begin{definition}
A partition $\pi\in P(n)$ is said to be
\emph{bi-$\varepsilon$-noncrossing} with respect to
$(\chi,\omega,\varepsilon)$ if
\[
s_\chi^{-1}\cdot \pi \in P^{s_\chi^{-1}\cdot \omega,\varepsilon}(n),
\]
where $s_\chi^{-1}\cdot \omega=\omega\circ s_\chi$ is the decoration
with respect to the $\chi$-order. We denote by
$\BPeps{\chi}{\omega}{n}$ the set of all such partitions.
\end{definition}

Notice that relabeling by $s_\chi^{-1}$ preserves the refinement order
in both directions. Thus the lattices $\BPeps{\chi}{\omega}{n}$ and
$P^{s_\chi^{-1}\cdot\omega,\varepsilon}(n)$ are isomorphic.

More generally, given a nonempty finite ordered set $X$ and maps
$\chi,\omega$ on $X$, we denote by $\BPeps{\chi}{\omega}{X}$ the
corresponding set of partitions of $X$, where we relabel the elements
of $X$ in increasing order. In particular, for a subset $V$ of the
original set of positions, we use the restrictions $\chi|_V$ and
$\omega|_V$.

\begin{example}
Let $\pi=\{\{1,3,4\},\{2,6\},\{5\}\}$,
$\chi^{-1}(\ell)=\{1,2,4\}$, and $\chi^{-1}(r)=\{3,5,6\}$.
Let the indices be as in the following diagrams. If $\varepsilon_{bc}=1$,
then $\tau_2$ is an allowed move for $s_\chi^{-1}\cdot\pi$. After this
move, $\{3,4\}$ is an interval block. Removing this block and
standardizing the remaining partition, we obtain the last diagram.
\begin{center}
\begin{tikzpicture}[x=.78cm,y=.57cm]
  \begin{scope}[shift={(0,6.2)}]
    \draw[rail] (0,.45)--(0,5.45);
    \draw[rail] (3.6,.45)--(3.6,5.45);
    \node[above,font=\small] at (0,5.45) {$\ell$};
    \node[above,font=\small] at (3.6,5.45) {$r$};
    \draw[pedge] (0,5.0)--(2.1,5.0)--(2.1,2.6)--(0,2.6);
    \draw[pedge] (2.1,3.4)--(3.6,3.4);
    \draw[pedge] (0,4.2)--(1.0,4.2);
    \draw[pedge,bridge] (1.0,4.2)--(1.0,1.0);
    \draw[pedge] (1.0,1.0)--(3.6,1.0);
    \foreach \k/\lab/\yy in {1/a/5.0,2/b/4.2,4/c/2.6}{
      \node[pnode] (o\k) at (0,\yy) {};
      \node[anchor=east,xshift=-3pt,font=\small] at (o\k) {$\k_{\lab}$};
    }
    \foreach \k/\lab/\yy in {3/c/3.4,5/b/1.8,6/a/1.0}{
      \node[pnode] (o\k) at (3.6,\yy) {};
      \node[anchor=west,xshift=3pt,font=\small] at (o\k) {$\k_{\lab}$};
    }
  \end{scope}
  \draw[arr] (4.35,9.2)--node[above,font=\small]
    {$s_\chi^{-1}$}(6.85,9.2);
  \begin{scope}[shift={(7.1,9.2)}]
    \foreach \k/\lab in {1/a,2/b,3/c,4/a,5/b,6/c}{
      \node[pnode] (p\k) at (\k,0) {};
      \node[below=4pt,font=\small] at (p\k) {$\k_{\lab}$};
    }
    \draw[pedge] (1,0)--(1,2.25)--(6,2.25)--(6,0);
    \draw[pedge] (3,0)--(3,2.25);
    \draw[pedge] (2,0)--(2,1.2) (4,0)--(4,1.2);
    \draw[pedge,bridge] (2,1.2)--(4,1.2);
  \end{scope}

  \draw[arr] (-.1,3.4)--node[above,font=\small] {$\tau_2$}(1.0,3.4);
  \begin{scope}[shift={(1.0,3.4)}]
    \foreach \k/\lab in {1/a,2/c,3/b,4/a,5/b,6/c}{
      \node[pnode] (q\k) at (\k,0) {};
      \node[below=4pt,font=\small] at (q\k) {$\k_{\lab}$};
    }
    \draw[pedge] (1,0)--(1,2.0)--(6,2.0)--(6,0);
    \draw[pedge] (2,0)--(2,2.0);
    \draw[pedge] (3,0)--(3,.9)--(4,.9)--(4,0);
  \end{scope}
  \draw[arr] (7.65,3.4)--node[above,font=\scriptsize]
    {reduction}(9.15,3.4);
  \begin{scope}[shift={(9.15,3.4)}]
    \foreach \k/\lab in {1/a,2/c,3/b,4/c}{
      \node[pnode] (r\k) at (\k,0) {};
      \node[below=4pt,font=\small] at (r\k) {$\k_{\lab}$};
    }
    \draw[pedge] (1,0)--(1,1.8)--(4,1.8)--(4,0);
    \draw[pedge] (2,0)--(2,1.8);
  \end{scope}
\end{tikzpicture}
\end{center}
\end{example}

\subsection{Decorated LR-diagrams and their partitions}

For $n\geq1$, $\chi:[n]\to\{\ell,r\}$, and $\omega:[n]\to I$, we define
the set $LR(\chi,\omega,\varepsilon)$ of $\varepsilon$-LR-diagrams
recursively as follows. We identify two diagrams if they have the same
rib--spine incidences and the same ordered list of spines at each node
level and at the top. The same definition applies to finite subsets
with the order inherited from the original set.

For $n=1$, we draw two parallel vertical guide lines and place a node on the
left line if $\chi(1)=\ell$ and on the right line if $\chi(1)=r$. We
assign the index $\omega(1)$ to this node. We either leave the node
isolated or connect it by a rib to a spine with index $\omega(1)$
reaching the top of the diagram.

For $n>1$, let $\chi_0=\chi|_{\{2,\ldots,n\}}$ and
$\omega_0=\omega|_{\{2,\ldots,n\}}$. We obtain the diagrams in
$LR(\chi,\omega,\varepsilon)$ by extending each diagram
$D\in LR(\chi_0,\omega_0,\varepsilon)$ as follows.

We add a node $p$ to the top of $D$ on the side determined by $\chi(1)$
and assign to it the index $\omega(1)$. We extend all open spines to
the new top. Among the open spines with index $\omega(1)$, consider
the one nearest to $p$, if any. If there is such a spine and the index
of each intervening spine is compatible with $\omega(1)$, we connect
$p$ to this spine by a rib. We then either terminate the spine at $p$
or let it reach the top.

Otherwise, we either leave $p$ isolated or connect it to a new spine
reaching the top. In the latter case, we draw the new spine on the
same side as $p$, outside all the other open spines.

\medskip
\noindent
For example, let $a\ne b$. In the first diagram below,
$\varepsilon_{ab}=1$ and hence the new $a$-node can be connected
to the $a$-spine by a rib crossing the $b$-spine. In the second
diagram, $\varepsilon_{ab}=0$ and this is no longer possible.
Here we have drawn a new $a$-spine.

\begin{center}
\begin{tikzpicture}[x=1cm,y=.8cm,font=\small]
  \foreach \panel in {0,5.4}{
    \begin{scope}[shift={(\panel,0)}]
      \draw[rail] (-1.65,.15)--(-1.65,3.25)
                 (1.65,.15)--(1.65,3.25);
      \draw[spine,densely dashed] (-.2,.3)--(-.2,3.1);
      \draw[spine] (.8,.3)--(.8,3.1);
      \node[below=4pt] at (-.2,.3) {$b$};
      \node[below=4pt] at (.8,.3) {$a$};
    \end{scope}
  }
  \draw[rib,bridge] (-1.65,2.05)--(.8,2.05);
  \draw[rib] (3.75,2.05)--(4.45,2.05);
  \draw[spine] (4.45,2.05)--(4.45,3.1);
  \foreach \xx in {-1.65,3.75}{
    \node[dnode,fill=black] (p) at (\xx,2.05) {};
    \node[left=4pt] at (p) {$a$};
  }
  \node at (0,3.65) {$\varepsilon_{ab}=1$};
  \node at (5.4,3.65) {$\varepsilon_{ab}=0$};
\end{tikzpicture}
\end{center}
\medskip

For a diagram $D$ obtained by this construction, we regard its
connected components as the blocks of a partition of $[n]$. We call
the blocks with no spine reaching the top \emph{closed blocks} and
denote them by $V_1,\ldots,V_p$. These include the isolated nodes.
We call the blocks whose spines reach the top \emph{open blocks} and
denote them by $W_1,\ldots,W_q$ in the order of their spines from
left to right. We write
$|D|=p+q$ and $q(D)=q$. For $0\leq t\leq n$, we denote by
$LR_t(\chi,\omega,\varepsilon)$ the set of all diagrams with $t$ open
blocks. Notice that in the above construction we only consider
compatibility between distinct indices. Thus these sets of diagrams
do not depend on the diagonal entries $\varepsilon_{ii}$.

\begin{lemma}\label{lem:closed-diagram-partition-bijection}
For fixed $\chi,\omega,\varepsilon$, each diagram in
$LR(\chi,\omega,\varepsilon)$ is uniquely determined by the partition
it induces and the collection of its open blocks.
\end{lemma}

\begin{proof}
We consider the nodes from bottom to top. If a singleton is closed,
we leave its node isolated. For any other block $V$, we start a spine
at $\max V$ on the outer edge determined by $\chi(\max V)$ and
connect all subsequent nodes of the block to this spine. The spine
terminates at $\min V$ if $V$ is closed and reaches the top if
$V$ is open. Thus the diagram, including the order of its open
spines from left to right, is uniquely determined.
\end{proof}

In particular, we may identify $LR_0(\chi,\omega,\varepsilon)$ with the
set of partitions induced by closed diagrams. Hence, when we speak of
the spines and ribs of $\sigma\in LR_0$, we refer to the unique
$LR$-diagram corresponding to this partition for the given
$\chi,\omega,\varepsilon$.

\begin{proposition}\label{prop:lr-underlying-partition}
For each $D\in LR(\chi,\omega,\varepsilon)$, the partition induced by
the diagram belongs to $\BPeps{\chi}{\omega}{n}$ and satisfies
$D\leq\omega$.
\end{proposition}
\begin{proof}
By construction, each block is monochromatic. Suppose that two blocks
$U,V$ cross with respect to the $\chi$-order. Then we may choose two
nodes from each block so that the four nodes alternate as we go down
the left side of the diagram and up the right side. Hence the paths joining the two
nodes of each block must intersect. Since the spines retain their order
from left to right and no two ribs are at the same level, a rib of one
block must cross the spine of the other. By the definition of
$LR(\chi,\omega,\varepsilon)$, we have
\[
\varepsilon_{\omega_U,\omega_V}=1.
\]

Applying Lemma~\ref{ceps:lem:crossing-and-nesting} to
$s_\chi^{-1}\cdot D$, we obtain that $D\in\BPeps{\chi}{\omega}{n}$.
\end{proof}

\subsection{Lateral refinements and caps}
\label{cbeps:diagrams}

\begin{definition}
Let $\pi\in \BPeps{\chi}{\omega}{n}$ and let $V,W\in\pi$ be two blocks.
We say that $V$ and $W$ are \emph{piled} if
\[
\max(\min V,\min W)\le \min(\max V,\max W).
\]
\end{definition}

\begin{definition}\label{def:separator}
Let $D\in LR(\chi,\omega,\varepsilon)$ and let $V,W$ be distinct blocks
of $D$ with the same index. We say that a block $U$ of $D$
\emph{separates} $V$ and $W$ if the following conditions hold.
\begin{enumerate}[(1)]
\item $U$ has a spine, $\omega_U \neq \omega_V$, and
$\varepsilon_{\omega_U,\omega_V}=0$.
\item\label{def:separator-lines}
For each $B\in\{V,W\}$, there exists a horizontal line meeting both
$B$ and the spine of $U$.
\item At these respective heights, $V$ and $W$ lie on opposite sides of the spine of $U$.
\end{enumerate}
When $U,V,W$ are closed and $U$ has a spine, condition~(\ref{def:separator-lines})
is equivalent to saying that $U$ is piled with both $V$ and $W$.
\end{definition}

\begin{example}
Let $a,b,c$ be distinct indices with $\varepsilon_{ac}=0$. In the following
diagram, the isolated nodes $1$ and $7$ have index $b$. The blocks
$V_1=\{3,8\}$ and $V_2=\{4,5\}$ are piled and have the same index $a$.
The block $U=\{2,6\}$ is piled with both $V_1$ and $V_2$, and its
$c$-spine lies between their spines. Thus $U$ separates $V_1$ and $V_2$.

\begin{center}
\begin{tikzpicture}[x=.68cm,y=.48cm]
  \draw[rail] (-4,.45)--(-4,8.55); \draw[rail] (4,.45)--(4,8.55);
  \node[above,font=\small] at (-4,8.55) {$\ell$};
  \node[above,font=\small] at (4,8.55) {$r$};
  \node[pnode] (n1) at (-4,8) {}; \node[anchor=east,xshift=-4pt] at (n1) {$1$};
  \node[pnode] (n2) at (-4,7) {}; \node[anchor=east,xshift=-4pt] at (n2) {$2$};
  \node[pnode] (n3) at (-4,6) {}; \node[anchor=east,xshift=-4pt] at (n3) {$3$};
  \node[pnode] (n4) at (4,5) {};  \node[anchor=west,xshift=4pt] at (n4) {$4$};
  \node[pnode] (n5) at (4,4) {};  \node[anchor=west,xshift=4pt] at (n5) {$5$};
  \node[pnode] (n6) at (4,3) {};  \node[anchor=west,xshift=4pt] at (n6) {$6$};
  \node[pnode] (n7) at (4,2) {};  \node[anchor=west,xshift=4pt] at (n7) {$7$};
  \node[pnode] (n8) at (-4,1) {}; \node[anchor=east,xshift=-4pt] at (n8) {$8$};
  \draw[spine] (-1.55,1)--(-1.55,6);
  \draw[rib] (n8)--(-1.55,1) (n3)--(-1.55,6);
  \draw[spine] (0,3)--(0,7);
  \draw[rib] (n6)--(0,3) (n2)--(0,7);
  \draw[spine] (1.55,4)--(1.55,5);
  \draw[rib] (n5)--(1.55,4) (n4)--(1.55,5);
  \node[right,font=\small] at (-1.4,1) {$V_1:a$};
  \node[right,font=\small] at (.15,7) {$U:c$};
  \node[above,font=\small] at (2.75,5.10) {$V_2:a$};
\end{tikzpicture}
\end{center}

\end{example}

\begin{lemma}\label{piled}
Let $D\in LR(\chi,\omega,\varepsilon)$. If two distinct blocks of $D$
have the same index and some horizontal line meets both blocks, then
there exists a block of $D$ which separates them. In particular, this
holds for two distinct piled blocks with the same index.
\end{lemma}
\begin{proof}
Let $V_1,V_2$ be distinct blocks of index $a$ such that some horizontal
line meets both blocks. We may assume that
$k:=\max V_2<\max V_1$. Then the spine of $V_1$ is open when we insert
node $k$. Since $k$ is the first node of $V_2$, we either start a new
spine or leave the node isolated. In particular, we cannot connect it to
the nearest open $a$-spine. By the choice of this $a$-spine, every
intervening spine has an index different from $a$. Hence, by construction,
one of the intervening spines belongs to a block $U$ such that
$\omega_U\ne a$ and $\varepsilon_{\omega_U,a}=0$. The spine of $V_1$
is either the nearest open $a$-spine or lies beyond it. Thus, at level $k$,
the spine of $U$ lies between the spine of $V_1$ and
the new spine or isolated node of $V_2$. The horizontal line through
node $k$ meets both $V_1$ and $V_2$ as well as the spine of $U$.
It follows that $U$ separates $V_1$ and $V_2$ in the sense of
Definition~\ref{def:separator}.
\end{proof}

\begin{definition}
Suppose $\pi,\sigma\in \BPeps{\chi}{\omega}{n}$ are such that $\pi\leq \sigma$.
We say that $\pi$ is a \emph{lateral refinement} of $\sigma$, and write
$\pi\le_{\mathrm{lat}}\sigma$, if no two piled blocks in $\pi$ are
contained in the same block of $\sigma$. Equivalently, for each block
$V$ of $\sigma$, the blocks of $\pi$ contained in $V$ are intervals
in the increasing order on $V$.
\end{definition}

Let $D\in LR(\chi,\omega,\varepsilon)$. By a \emph{lateral cut} we mean
the removal of the portion of a spine between two successive ribs
attached to that spine.
We write $E\le_{\mathrm{lat}}D$ if $E$ is obtained from $D$ by making
a finite number of lateral cuts, possibly none. The set of all lateral
refinements of diagrams in $LR(\chi,\omega,\varepsilon)$ is denoted by
$LR^{\mathrm{lat}}(\chi,\omega,\varepsilon)$. Notice that if we cut an
open spine, its uppermost piece remains open. Thus neither the number
nor the relative order of the open spines changes. The partition
induced by $E$ is a monochromatic bi-$\varepsilon$-noncrossing lateral
refinement of the partition induced by $D$.

We \emph{cap} an open spine by removing the portion above its highest
rib. The corresponding block is then closed. We write
$E\le_{\mathrm{cap}}D$ if $E$ is obtained from $D$ by capping some of its
open spines, possibly none, and $E<_{\mathrm{cap}}D$ if at least one spine
is capped. Clearly, capping does not change the underlying partition.
After making cuts or capping spines, we draw each closed singleton as
an isolated node.

We write $E\le_{\mathrm{latcap}}D$ if $E$ is obtained by taking a lateral
refinement of $D$ and then capping any number of the remaining open
spines. The set of all diagrams obtained in this manner from elements
of $LR(\chi,\omega,\varepsilon)$ is denoted by
$LR^{\mathrm{latcap}}(\chi,\omega,\varepsilon)$. For a given diagram $D$,
the blocks of $E$ uniquely determine the lateral cuts and its open
blocks determine the caps.

In the same way, we define the relations $\le_{\mathrm{lat}}$ and
$\le_{\mathrm{cap}}$ on $LR^{\mathrm{latcap}}(\chi,\omega,\varepsilon)$.
This set is closed under both operations. Indeed, if a spine is capped
and then cut, we may first make the cuts and then cap the uppermost
piece of the spine.

\begin{example}
Let $\chi=(\ell,r,\ell,r)$ and $\omega=(a,a,a,a)$. In the following
diagrams, $D$ consists of a single open block $\{1,2,3,4\}$. By cutting
the spine between ribs $2$ and $3$, we obtain the diagram $E$, in which
$\{1,2\}$ is open and $\{3,4\}$ is closed. Capping the remaining
open spine, we obtain the diagram $F$, in which both blocks are closed.
Thus we have
\[
 E\le_{\mathrm{lat}}D,\qquad
 F\le_{\mathrm{cap}}E,\qquad
 F\le_{\mathrm{latcap}}D.
\]
\begin{center}
\begin{tikzpicture}[x=1cm,y=.72cm]
  \foreach \panel in {0,4.8,9.6} {
    \begin{scope}[shift={(\panel,0)}]
      \draw[rail] (0,.4)--(0,3.8) (2,.4)--(2,3.8);
      \node[above,font=\small] at (0,3.8) {$\ell$};
      \node[above,font=\small] at (2,3.8) {$r$};
      \draw[rib] (0,3.2)--(1,3.2) (2,2.4)--(1,2.4)
                 (0,1.6)--(1,1.6) (2,.8)--(1,.8);
      \node[pnode,label=left:{$1$}] at (0,3.2) {};
      \node[pnode,label=right:{$2$}] at (2,2.4) {};
      \node[pnode,label=left:{$3$}] at (0,1.6) {};
      \node[pnode,label=right:{$4$}] at (2,.8) {};
    \end{scope}
  }
  \draw[spine] (1,.8)--(1,3.8);
  \draw[spine] (5.8,.8)--(5.8,1.6) (5.8,2.4)--(5.8,3.8);
  \draw[spine] (10.6,.8)--(10.6,1.6) (10.6,2.4)--(10.6,3.2);
  \draw[arr] (2.7,2)--node[above,font=\small] {lateral cut}(4.1,2);
  \draw[arr] (7.5,2)--node[above,font=\small] {cap}(8.9,2);
  \node[below] at (1,.3) {$D$};
  \node[below] at (5.8,.3) {$E$};
  \node[below] at (10.6,.3) {$F$};
\end{tikzpicture}
\end{center}
\end{example}

By Lemma~\ref{lem:closed-diagram-partition-bijection}, an original
LR-diagram is uniquely determined by its partition and its open blocks. The
following example shows that this need no longer be the case after we cut or
cap the spines.

\begin{example}\label{ex:cut-diagrams-same-marking}
Let $\chi=(\ell,\ell,r)$ and $\omega=(a,b,a)$, where $a\ne b$ and
$\varepsilon_{ab}=1$. First, we leave node $3$ isolated and start open
spines first at node $2$ and then at node $1$. All the blocks are
singletons. The blocks
$\{1\}$ and $\{2\}$ are open, and the indices of the spines at the top, from
left to right, are $(a,b)$. On the other hand, we may start open
spines at nodes $3$ and $2$, in that order, and connect node $1$ to
the $a$-spine without terminating it. The connecting rib crosses the $b$-spine. If we cut
the spine between the ribs of nodes $1$ and $3$, we obtain the same
partition and the same open blocks. However,
the indices of the spines at the top are now $(b,a)$. Thus we obtain
two distinct diagrams in $LR^{\mathrm{lat}}$.

Moreover, we cannot prescribe the open blocks arbitrarily. For example,
consider a diagram consisting of just two nodes, both with index $a$.
The two blocks of the singleton partition cannot both be open. Indeed,
$q(D)\leq1$ for every original diagram in this case, and neither cutting
nor capping a spine can increase $q(D)$.
\end{example}

\section{Bi-\texorpdfstring{$\varepsilon$}{epsilon} Cumulants}
\label{sec:bi-epsilon-cumulants}

In this section, we define the cumulants associated with the two
notions of independence introduced above. We consider the incidence
algebra of the decorated $\varepsilon$-noncrossing partitions
of~\cite{EbrahimiFardPatrasSpeicher2018} with respect to the face order.
Following the construction of bi-free cumulants in~\cite{MR3415654},
we use M\"obius inversion to define the cumulants with respect to $\psi$.
In the two-state case, we assign these cumulants to the inner blocks.
We use the notation of
Subsection~\ref{ceps:partition-notation} for block moments and
restrictions.

Fix $n\geq1$, $\chi:[n]\to\{\ell,r\}$, and $\omega:[n]\to I$.
The \emph{incidence algebra} of $\BPeps{\chi}{\omega}{n}$ consists of
all functions
\[
 f:\{(\pi,\sigma)\in\BPeps{\chi}{\omega}{n}^2:
                   \pi\leq\sigma\}\longrightarrow\mathbb C,
\]
where the convolution of two such functions is given by
\[
 (f*g)(\pi,\sigma)
 =\sum_{\pi\leq\rho\leq\sigma}f(\pi,\rho)g(\rho,\sigma).
\]
Recall that the delta and zeta functions are given by
\[
 \delta(\pi,\sigma)=
 \begin{cases}
  1,&\pi=\sigma,\\
  0,&\pi\ne\sigma,
 \end{cases}
 \qquad
 \zeta(\pi,\sigma)=1\quad(\pi\leq\sigma).
\]
The delta function is the unit with respect to convolution. The
M\"obius function $\mu$ is the inverse of $\zeta$ with respect to
convolution. Thus we have
\[
 \zeta*\mu=\mu*\zeta=\delta.
\]
For simplicity, we suppress the dependence of $\mu$ on the lattice
determined by $(\chi,\omega,\varepsilon)$. For a subtuple, we always
use the corresponding restrictions of the maps.

\begin{definition}
Let $\Gamma=((\mathcal A_{i,\ell},\mathcal A_{i,r}))_{i\in I}$ be a family of
pairs of faces in $(\mathcal A,\psi)$.
Given $n\geq1$, $\chi:[n]\to\{\ell,r\}$, $\omega:[n]\to I$, and
$\pi\in \BPeps{\chi}{\omega}{n}$, the \emph{partitioned
bi-$\varepsilon$ cumulant} associated with this partition is the
multilinear functional
\[
\kappa_{\pi}
:
\mathcal A_{\omega(1),\chi(1)}
\times\cdots\times
\mathcal A_{\omega(n),\chi(n)}
\longrightarrow \mathbb C
\]
defined via M\"obius inversion by
\[
\kappa_{\pi}(z_1,\dots,z_n)
=
\sum_{\substack{\sigma\in \BPeps{\chi}{\omega}{n}\\ \sigma\le \pi}}
\psi_\sigma(z_1,\dots,z_n)\,
\mu(\sigma,\pi),
\]
where \(z_j\in \mathcal A_{\omega(j),\chi(j)}\) for \(1\le j\le n\).
For notational simplicity, we omit $(\chi,\omega,\varepsilon)$ from
the notation $\kappa_\pi$.

Equivalently, we have
\[
\psi_\pi(z_1,\dots,z_n)
=
\sum_{\substack{\sigma\in \BPeps{\chi}{\omega}{n}\\ \sigma\le \pi}}
\kappa_{\sigma}(z_1,\dots,z_n).
\]

In particular, for the one-block partition $1_n\in\BPeps{\chi}{\omega}{n}$,
we write
\[
\kappa_{\chi,\omega}(z_1,\dots,z_n)
:=
\kappa_{1_n}(z_1,\dots,z_n).
\]

\end{definition}

We now show that the partitioned cumulants are multiplicative over
the blocks of a partition.

\begin{lemma}\label{lem:partitioned-cumulant-factorization}
Let $n\geq1$, $\chi:[n]\to\{\ell,r\}$, $\omega:[n]\to I$, and
$\pi\in\BPeps{\chi}{\omega}{n}$. For $z=(z_1,\ldots,z_n)$ with
$z_j\in\mathcal A_{\omega(j),\chi(j)}$, we have
\[
\kappa_{\pi}(z)
=
\prod_{V\in\pi} \kappa_{\pi|_V}(z|_V).
\]
\end{lemma}

\begin{proof}
Let $\pi=\{V_1,\dots,V_m\}\in \BPeps{\chi}{\omega}{n}$. We first show
that the restriction map
\[
 \{\sigma\in\BPeps{\chi}{\omega}{n}:\sigma\leq\pi\}
 \longrightarrow\prod_{V\in\pi}\BPeps{\chi|_V}{\omega|_V}{V},
 \qquad
 \sigma\longmapsto(\sigma|_{V_1},\dots,\sigma|_{V_m})
\]
is an isomorphism of partially ordered sets whose inverse is given
by taking the union of the partitions of the individual blocks.
Clearly, the restriction of a bi-$\varepsilon$-noncrossing partition
has the same property with respect to the restricted maps.
Conversely, relabel by $s_\chi^{-1}$ and consider a reduction of the
resulting partition. Each allowed move is still allowed after we refine
the blocks. Indeed, a move involving distinct indices is unaffected by
the refinement, and elements in distinct blocks of $\pi$ remain in
distinct blocks. Moves within a block of $\pi$ act on its refinement
by reversible allowed moves. As soon as the block becomes an interval,
we reduce its refinement within this interval and then continue with
the reduction. Thus the union of the partitions of the blocks is
bi-$\varepsilon$-noncrossing.

Restricting the above isomorphism to $[\sigma,\pi]$ and using the
multiplicativity of the M\"obius function, we have
\[
\mu(\sigma,\pi)
=
\prod_{V\in\pi}
\mu(\sigma|_V,1_V).
\]
Hence, by M\"obius inversion on each block, we obtain
\begin{align*}
 \kappa_{\pi}(z)
 &=\sum_{\substack{\sigma\in \BPeps{\chi}{\omega}{n}\\ \sigma\le \pi}}
   \prod_{V\in\pi}
     \bigl[\psi_{\sigma|_V}(z|_V)\,\mu(\sigma|_V,1_V)\bigr]\\
 &=\prod_{V\in\pi}\left(
    \sum_{\tau\in\BPeps{\chi|_V}{\omega|_V}{V}}
      \psi_\tau(z|_V)\,\mu(\tau,1_V)\right)
 =\prod_{V\in\pi}
   \kappa_{\pi|_V}(z|_V).\qedhere
\end{align*}
\end{proof}

We now turn to the conditional case. Let $(\mathcal A,\varphi,\psi)$
be a two-state noncommutative probability space and let
$\Gamma=((\mathcal A_{i,\ell},\mathcal A_{i,r}))_{i\in I}$ be a family
of pairs of faces in $\mathcal A$. We denote by $\kappa$ the cumulants
with respect to $\psi$. Given $\pi\in\BPeps{\chi}{\omega}{n}$ and
$V\in\pi$, we say that $V$ is inner (respectively, outer) if
$s_\chi^{-1}(V)$ is inner (respectively, outer) in $s_\chi^{-1}\cdot\pi$
with decoration $\omega\circ s_\chi$ in the sense of
Definition~\ref{ceps:def:decorated-partitions}(\ref{ceps:def:inner-exterior}).
As before, we denote the sets of inner and outer blocks by $\IntE(\pi)$
and $\ExtE(\pi)$, respectively.

\begin{definition}\label{cbeps:conditional-cumulants}
For $n\geq1$, let $\chi:[n]\to\{\ell,r\}$, $\omega:[n]\to I$, and
$z=(z_1,\ldots,z_n)$ with $z_k\in\mathcal A_{\omega(k),\chi(k)}$.
We write $\Kappa_{\chi,\omega}=\Kappa_{1_n}$ and define the
conditional bi-$\varepsilon$ cumulants recursively by
\begin{equation*}
 \varphi(z_1\cdots z_n)
 =\sum_{\pi\in\BPeps{\chi}{\omega}{n}}
      \Kappa_\pi(z_1,\ldots,z_n),
\end{equation*}
where
\begin{equation*}
 \Kappa_\pi(z)
 =\prod_{V\in\IntE(\pi)}
     \kappa_{\pi|_V}(z|_V)
  \prod_{V\in\ExtE(\pi)}
     \Kappa_{\pi|_V}(z|_V).
\end{equation*}
\end{definition}

Notice that the only block of $1_n$ is outer. Hence the term
corresponding to this partition is $\Kappa_{\chi,\omega}$. Since all
the other terms involve only cumulants of smaller orders, the above
recursion uniquely determines a family of multilinear functionals
with $\Kappa_{\chi,\omega}=\varphi$ for tuples of length one.

When all nodes are on the left, we recover the cumulants of
Section~\ref{ceps:section}. Suppose that $\omega$ is constant with value
$i$. Then we obtain the usual recursions for bi-free and conditionally
bi-free cumulants if $\varepsilon_{ii}=0$. If $\varepsilon_{ii}=1$,
then $\kappa$ and $\Kappa$ are the classical cumulants with respect
to $\psi$ and $\varphi$, respectively.

In the next two sections, we characterize the two notions of
independence in terms of the vanishing of mixed cumulants. To this
end, we compare the above moment--cumulant formulas with the moment
formulas for the corresponding products, in which the sums are taken
over monochromatic partitions.

\section[Diagram Expansions and Mixed Cumulants]{Diagram Expansions and the Bi-\texorpdfstring{$\varepsilon$}{epsilon} Cumulant Criterion}
\label{sec:ordinary-moments}

\subsection{Diagram contributions and vacuum moments}
\label{cbeps:common-weights}

To compute the joint moments, we first extend the expansion
in terms of shaded LR-diagrams given in~\cite[Section~4]{MR3415654}.
Let $\chi:[n]\to\{\ell,r\}$, $\omega:[n]\to I$, and $T=(T_1,\ldots,T_n)$
be such that $T_k\in\mathcal L(\mathcal X_{\omega(k)})$. We write
$\Lambda_k=\lambda_{\omega(k)}$ or $\rho_{\omega(k)}$ according as
$\chi(k)=\ell$ or $r$.

For each block $U=\{u_1<\cdots<u_s\}$ of a diagram $D$, let $i=\omega_U$.
If $U$ is closed, then its contribution is the scalar
\[
 \Psi_D(U;T)=\psi_i(T_{u_1}(1-p_i)\cdots(1-p_i)T_{u_s}\xi_i).
\]
On the other hand, if $U$ is open, then its contribution is the vector
\[
 \Psi_D(U;T)=(1-p_i)T_{u_1}(1-p_i)\cdots(1-p_i)T_{u_s}\xi_i
 \in\mathcal X_i^\circ.
\]

Let the closed blocks of $D$ be $V_1,\ldots,V_p$. If $D$ has no
open blocks, we define
\[
 \Psi(D;T)=\left(\prod_{V\in D}\Psi_D(V;T)\right)\xi.
\]
If $D$ has $q>0$ open blocks $W_1,\ldots,W_q$ ordered from left to
right, let $\mathbf i_D=(\omega_{W_1},\ldots,\omega_{W_q})$. By the
recursive definition of $LR(\chi,\omega,\varepsilon)$, the sequence
$\mathbf i_D$ is $\varepsilon$-reduced. In this case we define
\[
 \Psi(D;T)
 =\left(\prod_{j=1}^p\Psi_D(V_j;T)\right)
 Q_{\mathbf i_D}\bigl(
     \Psi_D(W_1;T)\otimes\cdots\otimes\Psi_D(W_q;T)\bigr).
\]

\begin{proposition}
\label{cbeps:common-diagram-expansion}
Let $(\mathcal X,\mathcal X^\circ,\xi)$ be the $\varepsilon$-product of
$(\mathcal X_i,\mathcal X_i^\circ,\xi_i)_{i\in I}$, with left and right
representations $\lambda_i,\rho_i$.
For $n\geq1$, let $\chi:[n]\to\{\ell,r\}$, $\omega:[n]\to I$, and
$T_k\in\mathcal L(\mathcal X_{\omega(k)})$ for $1\leq k\leq n$.
Then
\[
 \Lambda_1(T_1)\cdots\Lambda_n(T_n)\xi
 =\sum_{D\in LR(\chi,\omega,\varepsilon)}\Psi(D;T).
\]
\end{proposition}

\begin{proof}
We prove the assertion by induction on $n$. For $n=1$, let $i=\omega(1)$.
For both the left and the right representations, we have
\[
 \Lambda_1(T_1)\xi
 =\psi_i(T_1\xi_i)\xi+Q_{(i)}((1-p_i)T_1\xi_i).
\]
The two terms on the right-hand side correspond to the isolated node
and the open singleton, respectively.

Now let $n>1$ and assume that the assertion holds for all tuples
of smaller length. Let $i=\omega(1)$ and write
$\chi_0=\chi|_{\{2,\ldots,n\}}$, $\omega_0=\omega|_{\{2,\ldots,n\}}$,
and $T_0=(T_2,\ldots,T_n)$, keeping the original labels of the nodes.
By the induction hypothesis, we have
\[
 \Lambda_2(T_2)\cdots\Lambda_n(T_n)\xi
 =\sum_{D\in LR(\chi_0,\omega_0,\varepsilon)}\Psi(D;T_0).
\]
For each diagram $D$ in the above sum, let
$C=\prod_{j=1}^p\Psi_D(V_j;T_0)$. If $D$ has no open spines, then
its contribution is $C\xi$. As in the first step of the induction,
we obtain the two terms corresponding to the two ways of adding
node $1$.

Suppose now that $q>0$. Let $i_j=\omega_{W_j}$ and
$x_j=\Psi_D(W_j;T_0)$. Then
\[
 \Psi(D;T_0)=C\,Q_{\mathbf i_D}(x_1\otimes\cdots\otimes x_q).
\]
First suppose that $\chi(1)=\ell$. If the new node can be connected
to the $k$th open spine, then $i_k=i$ and we have
$i_j\ne i$ and $\varepsilon_{i,i_j}=1$ for all $j<k$. If $q>1$, we move
$i_k$ to the left end by successive commutations and then delete it.
The remaining sequence is $\varepsilon$-reduced. Hence,
by the formula for the left action in
Subsection~\ref{sec:algebraic-product}, we have
\begin{align*}
 \lambda_i(T_1)\Psi(D;T_0)
 &=C\,Q_{\mathbf i_D}
   (x_1\otimes\cdots\otimes(1-p_i)T_1x_k\otimes\cdots\otimes x_q)\\
 &\quad+C\,\psi_i(T_1x_k)
 Q_{(i_1,\ldots,\widehat{i_k},\ldots,i_q)}
 (x_1\otimes\cdots\otimes\widehat{x_k}\otimes\cdots\otimes x_q).
\end{align*}
If $q=1$, the second term is $C\psi_i(T_1x_1)\xi$. The first and
second terms correspond to continuing and terminating the spine of
$W_k$, respectively.

Suppose next that the new node cannot be connected to any open spine
from the left. Then $(i,\mathbf i_D)$ is reduced. Indeed, if $i$
occurs in $\mathbf i_D$, its first occurrence is preceded by a
distinct index incompatible with $i$. By the creation formula, we have
\[
 \lambda_i(T_1)\Psi(D;T_0)
 =C\,Q_{(i,\mathbf i_D)}
      ((1-p_i)T_1\xi_i\otimes x_1\otimes\cdots\otimes x_q)
 +\psi_i(T_1\xi_i)\Psi(D;T_0).
\]
Here the first term corresponds to starting a new open singleton
and the second to leaving the new node isolated.

Since each diagram in $LR(\chi,\omega,\varepsilon)$ is obtained from
a unique diagram in $LR(\chi_0,\omega_0,\varepsilon)$ by one of the
above extensions, summing over all such diagrams proves the assertion
for $\chi(1)=\ell$. The proof for $\chi(1)=r$ is similar.
\end{proof}

Applying the vacuum functional to the preceding expansion, we obtain
the following moment formula.

\begin{proposition}\label{prop:diagram-moment-expansion}
For $n\geq1$, let $\chi:[n]\to\{\ell,r\}$, $\omega:[n]\to I$, and
$T_k\in\mathcal L(\mathcal X_{\omega(k)})$ for $1\leq k\leq n$.
Then
\[
 \psi_\xi(\Lambda_1(T_1)\cdots\Lambda_n(T_n))
 =\sum_{\substack{\pi\in\BPeps{\chi}{\omega}{n}\\\pi\leq\omega}}
   \left(
    \sum_{\substack{\sigma\in LR_0(\chi,\omega,\varepsilon)\\
                     \pi\le_{\mathrm{lat}}\sigma}}
       (-1)^{|\pi|-|\sigma|}
   \right)\psi_\pi(T_1,\ldots,T_n).
\]
Here, for a monochromatic partition $\pi$,
\[
 \psi_\pi(T_1,\ldots,T_n)
 =\prod_{V\in\pi}\psi_{\omega_V}(T_V\xi_{\omega_V}).
\]
\end{proposition}

\begin{proof}
By Proposition~\ref{cbeps:common-diagram-expansion}, it suffices to
consider the closed diagrams, since the contribution of each diagram
with an open spine belongs to $\mathcal X^\circ$. Thus we have
\[
 \psi_\xi(\Lambda_1(T_1)\cdots\Lambda_n(T_n))
 =\sum_{\sigma\in LR_0(\chi,\omega,\varepsilon)}
       \prod_{V\in\sigma}\Psi_\sigma(V;T).
\]
For each block $V=\{v_1<\cdots<v_m\}$ of $\sigma$, let $i=\omega_V$.
Expanding the factors $1-p_i$, we obtain
\begin{align*}
 \Psi_\sigma(V;T)
 &=\psi_i(T_{v_1}(1-p_i)\cdots(1-p_i)T_{v_m}\xi_i)\\
 &=\sum_{k=1}^m\ \sum_{0=r_0<r_1<\cdots<r_k=m}
   \psi_i\left(
     \left(\prod_{j=1}^{k-1}
       T_{v_{r_{j-1}+1}}\cdots T_{v_{r_j}}(-p_i)\right)
       T_{v_{r_{k-1}+1}}\cdots T_{v_m}\xi_i\right)\\
 &=\sum_{k=1}^m\ \sum_{0=r_0<r_1<\cdots<r_k=m}
     (-1)^{k-1}
     \prod_{j=1}^k
       \psi_i(T_{v_{r_{j-1}+1}}\cdots T_{v_{r_j}}\xi_i).
\end{align*}

Each summand corresponds to a partition of $V$ into intervals with
respect to its increasing order, and each cut contributes a minus sign.
Taking the product over all blocks of $\sigma$, we have
\[
 \prod_{V\in\sigma}\Psi_\sigma(V;T)
 =\sum_{\pi\le_{\mathrm{lat}}\sigma}
       (-1)^{|\pi|-|\sigma|}\psi_\pi(T_1,\ldots,T_n).
\]
Notice that the intervals obtained from the same block do not cross
in the $\chi$-order. If two intervals from distinct blocks cross, the
indices of these blocks are compatible. It follows that each such
refinement belongs to $\BPeps{\chi}{\omega}{n}$. Moreover, the
refinement uniquely determines the cuts in each block. Summing over
$\sigma$ and interchanging the order of summation, we obtain
\begin{align*}
 \psi_\xi(\Lambda_1(T_1)\cdots\Lambda_n(T_n))
 &=\sum_{\sigma\in LR_0(\chi,\omega,\varepsilon)}
   \ \sum_{\substack{\pi\in\BPeps{\chi}{\omega}{n}\\
                      \pi\leq\omega,\ \pi\le_{\mathrm{lat}}\sigma}}
       (-1)^{|\pi|-|\sigma|}\psi_\pi(T_1,\ldots,T_n)\\
 &=\sum_{\substack{\pi\in\BPeps{\chi}{\omega}{n}\\\pi\leq\omega}}
   \left(\sum_{\substack{\sigma\in LR_0(\chi,\omega,\varepsilon)\\
                         \pi\le_{\mathrm{lat}}\sigma}}
       (-1)^{|\pi|-|\sigma|}\right)\psi_\pi(T_1,\ldots,T_n).
\end{align*}
\end{proof}
As a consequence, we have the following characterization of
independence in terms of joint moments.

\begin{corollary}\label{cor:moment-characterization}
A family
$\Gamma=((\mathcal{A}_{i,\ell},\mathcal{A}_{i,r}))_{i\in I}$ of pairs of faces in a noncommutative probability space
$(\mathcal A,\psi)$ is bi-$\varepsilon$-independent if and only if for all $n\ge 1$, 
$
\chi:[n]\to\{\ell,r\},
\omega:[n]\to I,
$
and
$
z_j\in \mathcal A_{\omega(j),\chi(j)}
(1\le j\le n),
$
we have 
\[
\psi(z_1\cdots z_n)
=
\sum_{\substack{\pi\in \BPeps{\chi}{\omega}{n}\\\pi\leq\omega}}
\left(
\sum_{\substack{\sigma\in LR_0(\chi,\omega,\varepsilon)\\ \pi\le_{\mathrm{lat}}\sigma}}
(-1)^{|\pi|-|\sigma|}
\right)
\psi_\pi(z_1,\dots,z_n).
\]

\end{corollary}

\begin{proof}
If $\Gamma$ is bi-$\varepsilon$-independent, the assertion follows by
applying the preceding proposition to a representation as in
Definition~\ref{def:bi-epsilon-independence}.

Conversely, suppose that the joint moments of $\Gamma$ satisfy the
above formula. For each $i\in I$, let
\[
\nu_i:\mathcal A_{i,\ell}*\mathcal A_{i,r}\longrightarrow\mathbb C
\]
be the distribution of $(\mathcal A_{i,\ell},\mathcal A_{i,r})$, and set
\[
\mathcal X_i=\mathcal A_{i,\ell}*\mathcal A_{i,r},
\qquad
\mathcal X_i^\circ=\ker\nu_i,
\qquad
\xi_i=1.
\]
Let $l_i,r_i$ be the left multiplication representations of the two faces
on $\mathcal X_i$, and let $\lambda_i,\rho_i$ be the left and right
representations on the $\varepsilon$-product $\mathcal X$ of these spaces.

The family
\[
\widetilde\Gamma
=
\bigl((\lambda_i\circ l_i(\mathcal A_{i,\ell}),
        \rho_i\circ r_i(\mathcal A_{i,r}))\bigr)_{i\in I}
\]
is bi-$\varepsilon$-independent and has individual distributions
$\nu_i$. By the first part of the proof, its joint moments are given by
the same formula as those of $\Gamma$. Since every block in the formula
is monochromatic, the two families have the same moments on each block.
Consequently, they have the same joint distribution. This proves that
$\Gamma$ is bi-$\varepsilon$-independent.
\end{proof}

\subsection{Möbius coefficients for vacuum moments}

In Corollary~\ref{cor:moment-characterization}, the coefficient of
each product of block moments is a signed sum over closed LR-diagrams.
To express the joint moments in terms of partitioned cumulants associated
with monochromatic partitions, we show that this coefficient is also a
sum of values of the M\"obius function.

\begin{proposition}\label{prop:mobius-coefficient-identity}
Let $n\ge 1$, $\chi:[n]\to\{\ell,r\}$, and $\omega:[n]\to I$. Then
for each $\pi\in \BPeps{\chi}{\omega}{n}$ such that $\pi\le \omega$,
we have
\begin{equation}\label{eq:mobius-coefficient-identity}
\sum_{\substack{\sigma\in LR_0(\chi,\omega,\varepsilon)\\ \pi\le_{\mathrm{lat}}\sigma}}
(-1)^{|\pi|-|\sigma|}
=
\sum_{\substack{\sigma\in \BPeps{\chi}{\omega}{n}\\ \pi\le \sigma\le \omega}}
\mu(\pi,\sigma).
\end{equation}
\end{proposition}

We first prove the proposition in the case where all the nodes are
on the left. To obtain the general case, we will show that neither
side of the equality changes if we change the side of the last node
or interchange two adjacent nodes on opposite sides.

\begin{lemma}\label{lem:all-left-case}
If $\chi(k)=\ell$ for every $k\in[n]$, then
\eqref{eq:mobius-coefficient-identity} holds.
\end{lemma}

\begin{proof}
Since $s_\chi$ is the identity permutation, we have
\[
\BPeps{\chi}{\omega}{n}=P^{\omega,\varepsilon}(n).
\]

Let $(\mathcal A_i)_{i\in I}$ be a family of unital algebras with
unital linear functionals, realized in their canonical
$\varepsilon$-product $(\mathcal A,\psi)$. Let
$x_j\in \mathcal A_{\omega(j)}$ for $1\le j\le n$. Taking the right
faces to be trivial, we see that the family
\[
(\mathcal A_i,\mathbb C1)_{i\in I}
\]
is itself the canonical bi-$\varepsilon$ product model. Thus, by
Corollary~\ref{cor:moment-characterization}, we have
\[
\psi(x_1\cdots x_n)
=
\sum_{\substack{\pi\in \BPeps{\chi}{\omega}{n}\\\pi\leq\omega}}
\left(
\sum_{\substack{\sigma\in LR_0(\chi,\omega,\varepsilon)\\ \pi\le_{\mathrm{lat}}\sigma}}
(-1)^{|\pi|-|\sigma|}
\right)
\psi_\pi(x_1,\dots,x_n).
\]

On the other hand, the mixed one-faced $\varepsilon$-cumulants vanish
by~\cite[Theorem~11]{EbrahimiFardPatrasSpeicher2018}. Since
$\BPeps{\chi}{\omega}{n}=P^{\omega,\varepsilon}(n)$, we obtain
\[
\begin{aligned}
\psi(x_1\cdots x_n)
&=
\sum_{\substack{\sigma\in P^{\omega,\varepsilon}(n)\\ \sigma\le \omega}}
\kappa_\sigma(x_1,\dots,x_n)\\
&=
\sum_{\substack{\sigma\in \BPeps{\chi}{\omega}{n}\\ \sigma\le \omega}}
\sum_{\substack{\pi\in \BPeps{\chi}{\omega}{n}\\ \pi\le \sigma}}
\mu(\pi,\sigma)\,\psi_\pi(x_1,\dots,x_n)\\
&=
\sum_{\substack{\pi\in \BPeps{\chi}{\omega}{n}\\\pi\leq\omega}}
\left(
\sum_{\substack{\sigma\in \BPeps{\chi}{\omega}{n}\\
\pi\le \sigma\le \omega}}
\mu(\pi,\sigma)
\right)
\psi_\pi(x_1,\dots,x_n).
\end{aligned}
\]
Taking the individual algebras to be free algebras, we may prescribe
the local moments arbitrarily. Thus, comparing the coefficients of
the monomials $\psi_\pi(x_1,\ldots,x_n)$ in the above two expressions,
we obtain~\eqref{eq:mobius-coefficient-identity}.
\end{proof}

\begin{lemma}\label{lem:change-last-node}
Let $\pi\in\BPeps{\chi}{\omega}{n}$ be such that $\pi\leq\omega$ and
suppose that $\chi(n)=\ell$. By changing only the value of $\chi(n)$
to $r$, we obtain a map $\widehat\chi$. Then
\begin{align*}
 \sum_{\substack{\sigma\in LR_0(\chi,\omega,\varepsilon)\\
                  \pi\le_{\mathrm{lat}}\sigma}}
       (-1)^{|\pi|-|\sigma|}
 &=\sum_{\substack{\sigma\in LR_0(\widehat\chi,\omega,\varepsilon)\\
                    \pi\le_{\mathrm{lat}}\sigma}}
       (-1)^{|\pi|-|\sigma|},\\
 \sum_{\substack{\sigma\in\BPeps{\chi}{\omega}{n}\\
                  \pi\leq\sigma\leq\omega}}
       \mu(\pi,\sigma)
 &=\sum_{\substack{\sigma\in\BPeps{\widehat\chi}{\omega}{n}\\
                    \pi\leq\sigma\leq\omega}}
       \mu(\pi,\sigma).
\end{align*}
\end{lemma}

\begin{proof}
Since $s_{\widehat\chi}=s_\chi$, the two decorated lattices coincide.
Hence their M\"obius functions are the same, which proves the second
equality.

To prove the first equality, notice that node $n$ is the first node
we insert. We either leave it isolated or draw a single open spine.
By changing the side of this node and making the same choices at all
subsequent steps, we obtain a bijection between the two sets of
LR-diagrams. This bijection preserves the blocks, the collection of open
blocks, and the lateral refinements. In particular, the signs are
preserved.
\end{proof}

\begin{lemma}\label{lem:swap-adjacent-lr}
Let $\pi\in\BPeps{\chi}{\omega}{n}$ with $\pi\leq\omega$, and suppose
$\chi(k)=\ell$ and $\chi(k+1)=r$. Put $\tau_k=(k,k+1)$ and set
\[
 \widehat\chi=\tau_k\cdot\chi,\qquad
 \widehat\omega=\tau_k\cdot\omega,\qquad
 \widehat\pi=\tau_k\cdot\pi.
\]
Then
\begin{align*}
 \sum_{\substack{\sigma\in LR_0(\chi,\omega,\varepsilon)\\
                  \pi\le_{\mathrm{lat}}\sigma}}
       (-1)^{|\pi|-|\sigma|}
 &=\sum_{\substack{\widehat\sigma\in LR_0(\widehat\chi,\widehat\omega,\varepsilon)\\
                    \widehat\pi\le_{\mathrm{lat}}\widehat\sigma}}
       (-1)^{|\widehat\pi|-|\widehat\sigma|},\\
 \sum_{\substack{\sigma\in\BPeps{\chi}{\omega}{n}\\
                  \pi\leq\sigma\leq\omega}}
       \mu(\pi,\sigma)
 &=\sum_{\substack{\widehat\sigma\in\BPeps{\widehat\chi}{\widehat\omega}{n}\\
                    \widehat\pi\leq\widehat\sigma\leq\widehat\omega}}
       \mu(\widehat\pi,\widehat\sigma).
\end{align*}
\end{lemma}

\begin{proof}
Since $s_{\widehat\chi}=\tau_k\circ s_\chi$, relabeling by $\tau_k$
gives an isomorphism between the two decorated lattices and preserves
the condition $\pi\leq\sigma\leq\omega$. Hence the two sums involving
the M\"obius function are equal.

To prove the first equality, consider the horizontal strip extending
from just below node $k+1$ to just above node $k$. We call the lists
of open spines immediately below and above the strip, taken from left
to right, the incoming and outgoing lists, respectively. We say that
two lists are equivalent if one can be obtained from the other by
successively interchanging adjacent spines with distinct compatible
indices.

Notice that such an interchange does not affect the choice of the
spine to which a new node on either side can be connected. Indeed,
for either of the two spines interchanged, the other spine has a
distinct compatible index. For any other spine, the set of intervening
spines is unchanged. Thus, if the outgoing lists are equivalent, we
can make the same choices of connecting a node to a spine, starting
a new spine, or terminating a spine at each of the nodes
$k-1,\ldots,1$. We distinguish three cases.

\medskip
\noindent\emph{Case 1. The two nodes have different indices $a,b$.}
In this case, we may interchange the order in which the two nodes
are inserted and make the same choices for both nodes. Indeed, for
the node on the left with index $a$, adding a new $b$-spine at the
right edge does not affect the choice of an existing spine to which
this node can be connected. Terminating a $b$-spine can permit a
connection to an $a$-spine on its right only if $\varepsilon_{ab}=0$.
But in this case the $a$-spine would have prevented the node on the
right from being connected to the $b$-spine. The argument for the
node on the right is similar. Thus we obtain the same outgoing list
after relabeling.

Since the two nodes are in distinct blocks, relabeling preserves the
order of the blocks of $\pi$ contained in each block of $\sigma$.
Hence the resulting bijection preserves the lateral cuts, the open
and closed blocks, and the signs.

\smallskip
{\centering
\begin{tikzpicture}[x=.76cm,y=.51cm,label distance=3pt]
  \begin{scope}[local bounding box=diffbefore]
    \draw[rail] (-2.35,.25)--(-2.35,3.45);
    \draw[rail] (2.35,.25)--(2.35,3.45);
    \draw[localstrip] (-2.54,.8) rectangle (2.54,2.97);
    \draw[epsB,spine] (-.95,.3)--(-.95,3.38);
    \draw[epsA,spine] (.95,.3)--(.95,3.38);
    \draw[epsA,rib,bridge] (-2.35,2.46)--(.95,2.46);
    \draw[epsB,rib,bridge] (2.35,1.28)--(-.95,1.28);
    \node[pnode,label=left:{$k{:}a$}] at (-2.35,2.46) {};
    \node[pnode,fill=epsB,label=right:{$k+1{:}b$}] at (2.35,1.28) {};
    \node[font=\small] at (0,-.25) {Before swapping};
  \end{scope}
  \begin{scope}[xshift=8cm,local bounding box=diffafter]
    \draw[rail] (-2.35,.25)--(-2.35,3.45);
    \draw[rail] (2.35,.25)--(2.35,3.45);
    \draw[localstrip] (-2.54,.8) rectangle (2.54,2.97);
    \draw[epsB,spine] (-.95,.3)--(-.95,3.38);
    \draw[epsA,spine] (.95,.3)--(.95,3.38);
    \draw[epsB,rib,bridge] (2.35,2.46)--(-.95,2.46);
    \draw[epsA,rib,bridge] (-2.35,1.28)--(.95,1.28);
    \node[pnode,fill=epsB,label=right:{$k{:}b$}] at (2.35,2.46) {};
    \node[pnode,label=left:{$k+1{:}a$}] at (-2.35,1.28) {};
    \node[font=\small] at (0,-.25) {After swapping};
  \end{scope}
  \coordinate (diffmid) at (0,1.87);
  \draw[arr,<->]
    ([xshift=4pt]diffbefore.east |- diffmid)
    -- node[midway,above,font=\small] {$\tau_k$}
    ([xshift=-4pt]diffafter.west |- diffmid);
\end{tikzpicture}\\*[-1pt]
{\small For $\varepsilon_{ab}=1$, each rib can cross the opposite spine.}\par}

\medskip
\noindent\emph{Case 2. The two nodes lie in the same block of $\pi$.}
In this case the two nodes have the same index $a$ and are connected
to the same spine in each diagram $\sigma$ occurring in the sum.
If there were an incoming spine with index $b\ne a$ such that
$\varepsilon_{ab}=0$, this spine would remain open during both
insertions and prevent the two nodes from being connected to the
same spine. Thus every incoming spine whose index differs from $a$ has an
index compatible with $a$. Since the sequence of indices is
reduced, there is at most one incoming $a$-spine.

After interchanging the two nodes, we connect the lower node to this
spine if it exists. Otherwise, we start a new spine at the opposite
edge. We then connect the upper node to the spine and continue or
terminate it as before. Since the outgoing lists are equivalent, the
connections at nodes $k-1,\ldots,1$ are preserved, as is the collection
of open blocks. Since there is no cut between the two nodes in $\pi$,
the bijection also preserves the cuts and the signs.

\smallskip
{\centering
\begin{tikzpicture}[x=.76cm,y=.50cm,label distance=3pt]
  \begin{scope}[local bounding box=beforeswap]
    \draw[rail] (-2.35,.55)--(-2.35,5.55);
    \draw[rail] (2.35,.55)--(2.35,5.55);
    \draw[localstrip] (-2.54,1.55) rectangle (2.54,3.36);
    \draw[epsB,spine] (-.95,.9)--(-.95,5.2);
    \draw[epsA,spine] (.95,2)--(.95,4.18);
    \foreach \y/\id in {.9/5,5.2/1}{
      \draw[epsB,rib] (-2.35,\y)--(-.95,\y);
      \node[pnode,fill=epsB,label=left:{$\id{:}b$}] at (-2.35,\y) {};
    }
    \draw[epsA,rib,bridge] (-2.35,4.18)--(.95,4.18);
    \draw[epsA,rib,bridge] (-2.35,3.08)--(.95,3.08);
    \draw[epsA,rib] (2.35,2)--(.95,2);
    \node[pnode,label=left:{$2{:}a$}] at (-2.35,4.18) {};
    \node[pnode,label=left:{$3{:}a$}] at (-2.35,3.08) {};
    \node[pnode,label=right:{$4{:}a$}] at (2.35,2) {};
    \node[font=\scriptsize] at (0,3.77) {$(b,a)$};
    \node[font=\small] at (0,.1) {Before swapping};
  \end{scope}
  \begin{scope}[xshift=7.5cm,local bounding box=afterswap]
    \draw[rail] (-2.35,.55)--(-2.35,5.55);
    \draw[rail] (2.35,.55)--(2.35,5.55);
    \draw[localstrip] (-2.54,1.55) rectangle (2.54,3.36);
    \draw[epsB,spine] (.95,.9)--(.95,5.2);
    \draw[epsA,spine] (-.95,2)--(-.95,4.18);
    \foreach \y/\id in {.9/5,5.2/1}{
      \draw[epsB,rib] (-2.35,\y)--(.95,\y);
      \node[pnode,fill=epsB,label=left:{$\id{:}b$}] at (-2.35,\y) {};
    }
    \draw[epsA,rib] (-2.35,4.18)--(-.95,4.18);
    \draw[epsA,rib,bridge] (2.35,3.08)--(-.95,3.08);
    \draw[epsA,rib] (-2.35,2)--(-.95,2);
    \node[pnode,label=left:{$2{:}a$}] at (-2.35,4.18) {};
    \node[pnode,label=right:{$3{:}a$}] at (2.35,3.08) {};
    \node[pnode,label=left:{$4{:}a$}] at (-2.35,2) {};
    \node[font=\scriptsize] at (0,3.77) {$(a,b)$};
    \node[font=\small] at (0,.1) {After swapping};
  \end{scope}
  \coordinate (swapy) at (0,2.66);
  \draw[arr,<->]
    ([xshift=4pt]beforeswap.east |- swapy)
    -- node[midway,above,font=\small] {$(3,4)$}
    ([xshift=-4pt]afterswap.west |- swapy);
\end{tikzpicture}\\*[-1pt]
{\small Node $2$ closes the $a$-spine in both diagrams. Its rib crosses the $b$-spine only before the swap.}\par}

\medskip
\noindent\emph{Case 3. The nodes have the same index $a$ and lie in
different blocks of $\pi$.}
Let $V_1,V_2$ be the blocks of $\pi$ containing $k,k+1$, respectively.
For each diagram $\sigma$ occurring in the sum, let $W_j$ be the
block containing $V_j$. We say that the two nodes are separated in
$\sigma$ if $W_1,W_2$ are distinct and separated in the sense of
Definition~\ref{def:separator}. Otherwise, we say that the two nodes
are not separated. Following the argument in the proof
of~\cite[Lemma~4.13]{MR3666726}, we write the sum as follows.
\[
 \sum_{\substack{\sigma\in LR_0(\chi,\omega,\varepsilon)\\
                  \pi\le_{\mathrm{lat}}\sigma}}
       (-1)^{|\pi|-|\sigma|}
 =\sum_{\substack{\sigma\in LR_0(\chi,\omega,\varepsilon)\\
                  \pi\le_{\mathrm{lat}}\sigma\\
                  W_1,W_2\text{ separated}}}
       (-1)^{|\pi|-|\sigma|}
 +\sum_{\substack{\sigma\in LR_0(\chi,\omega,\varepsilon)\\
                  \pi\le_{\mathrm{lat}}\sigma\\
                  W_1,W_2\text{ not separated}}}
       (-1)^{|\pi|-|\sigma|}.
\]

For the diagrams in the first sum, we interchange the two insertions
as in Case~1. Since the outgoing lists are unchanged, we obtain a
bijection onto the corresponding collection of diagrams for
$(\widehat\chi,\widehat\omega;\widehat\pi)$ which preserves the lateral
cuts and the signs.

We claim that the second sum is zero. First suppose that $V_1,V_2$
are piled. If $W_1=W_2$, then we cannot have $\pi\le_{\mathrm{lat}}\sigma$.
If $W_1\ne W_2$, the two blocks are piled and have the same index.
Hence they are separated by Lemma~\ref{piled}. It follows that in
this case the second sum is empty.

Now suppose that $V_1,V_2$ are not piled. Since $k,k+1$ are adjacent,
we have $\max V_1=k$ and $\min V_2=k+1$. If $W_1\ne W_2$, it follows
from Lemma~\ref{piled} that these two blocks are not piled either.
Hence $\max W_1=k$ and $\min W_2=k+1$. For each diagram $\sigma$
in the second sum we construct a diagram $\sigma'$ as follows.
\begin{itemize}
\item \emph{Split.} If $W_1=W_2$, split this block into $W_1\cap[k]$ and
$W_1\cap\{k+1,\ldots,n\}$, closing the lower piece at $k+1$.
\item \emph{Join.} If $W_1\ne W_2$, join them into $W_1\cup W_2$ by continuing
or starting the spine of $W_2$ at $k+1$ and attaching node $k$ to it.
\end{itemize}
In either case we leave the continuation above $k$ unchanged.

To see that both operations are possible, notice that an intervening
spine with index different from and incompatible with $a$ would either
separate $W_1,W_2$ or prevent $k,k+1$ from being connected to the same
spine. On the other hand, if there were an intervening $a$-spine, then
$k$ would necessarily belong to its block, contradicting $k\in W_1$.
Thus the index of each intervening spine is distinct from and compatible
with $a$. In either case we obtain an LR-diagram in which the two nodes
are not separated. The outgoing lists are either the same or differ
only by moving one $a$-spine past these compatible spines. The following
diagrams illustrate the two operations.

\begin{center}
\begin{tikzpicture}[x=.76cm,y=.62cm,label distance=3pt]
  \begin{scope}[local bounding box=stripjoined]
    \draw[rail] (-2.35,.25)--(-2.35,3.45);
    \draw[rail] (2.35,.25)--(2.35,3.45);
    \draw[localstrip] (-2.54,.8) rectangle (2.54,2.97);
    \draw[epsB,spine] (-.15,.3)--(-.15,3.38);
    \draw[epsA,spine] (.95,.3)--(.95,3.38);
    \draw[epsA,rib,bridge] (-2.35,2.46)--(.95,2.46);
    \draw[epsA,rib] (2.35,1.28)--(.95,1.28);
    \node[pnode,label=left:{$k{:}a$}] at (-2.35,2.46) {};
    \node[pnode,label=right:{$k+1{:}a$}] at (2.35,1.28) {};
    \node[font=\small] at (0,-.05) {Join};
  \end{scope}
  \begin{scope}[xshift=8cm,local bounding box=stripsplit]
    \draw[rail] (-2.35,.25)--(-2.35,3.45);
    \draw[rail] (2.35,.25)--(2.35,3.45);
    \draw[localstrip] (-2.54,.8) rectangle (2.54,2.97);
    \draw[epsB,spine] (-.15,.3)--(-.15,3.38);
    \draw[epsA,spine] (.95,.3)--(.95,1.28);
    \draw[epsA,spine] (-.95,2.46)--(-.95,3.38);
    \draw[epsA,rib] (-2.35,2.46)--(-.95,2.46);
    \draw[epsA,rib] (2.35,1.28)--(.95,1.28);
    \node[pnode,label=left:{$k{:}a$}] at (-2.35,2.46) {};
    \node[pnode,label=right:{$k+1{:}a$}] at (2.35,1.28) {};
    \node[font=\small] at (0,-.05) {Split};
  \end{scope}
  \coordinate (splitmid) at (0,1.87);
  \draw[arr,<->]
    ([xshift=4pt]stripjoined.east |- splitmid)
    -- node[midway,above,font=\small] {split / join}
    ([xshift=-4pt]stripsplit.west |- splitmid);
\end{tikzpicture}\\*[-1pt]
{\small The lower block is closed in the split diagram. The dashed spine is compatible with $a$.}
\end{center}

It remains to show that $\pi\le_{\mathrm{lat}}\sigma'$. If we split the
block, then $k,k+1$ belong to consecutive blocks of the interval
partition $\pi|_{W_1}$. Hence no block of $\pi$ is split. If we join
the two blocks, the blocks of $\pi|_{W_1}$ are followed by those of
$\pi|_{W_2}$ in their natural order. Thus in either case we obtain a
lateral refinement. Since the two operations are inverse to each other
and change the number of blocks by one, we have
\[
 (-1)^{|\pi|-|\sigma|}+(-1)^{|\pi|-|\sigma'|}=0.
\]
Consequently, the second sum is zero. By the same argument, the
corresponding sum for $(\widehat\chi,\widehat\omega;\widehat\pi)$ is
also zero. Together with the bijection for the first sum, this proves
the desired equality.
\end{proof}

\begin{proof}[Proof of Proposition~\ref{prop:mobius-coefficient-identity}]
We move the last right node to position $n$ by successively
interchanging it with the left nodes that follow it, relabeling
the decoration and the partition at each step. We then change the
side of this node from right to left. By
Lemmas~\ref{lem:change-last-node} and~\ref{lem:swap-adjacent-lr},
neither the sum over diagrams nor the sum involving the M\"obius
function changes under these operations. Since the number of right
nodes decreases by one, repeating this procedure reduces the proof
to the case where all the nodes are on the left. The assertion now
follows from Lemma~\ref{lem:all-left-case}, which proves
\eqref{eq:mobius-coefficient-identity} for $(\chi,\omega;\pi)$.
\end{proof}

Combining Proposition~\ref{prop:mobius-coefficient-identity} with
Corollary~\ref{cor:moment-characterization}, we obtain the following
result.
\begin{corollary}\label{cor:partitioned-cumulant-expansion}
Let
$\Gamma=\bigl((\mathcal A_{i,\ell},\mathcal A_{i,r})\bigr)_{i\in I}$
be a family of pairs of faces in a noncommutative probability space
$(\mathcal A,\psi)$.
Then $\Gamma$ is bi-$\varepsilon$-independent if and only if for every $n\ge 1$,
$
\chi:[n]\to\{\ell,r\},
\omega:[n]\to I,
$
and
$
z_j\in \mathcal A_{\omega(j),\chi(j)}
(1\le j\le n),
$
we have 
\[
\psi(z_1\cdots z_n)
=
\sum_{\pi\in \BPeps{\chi}{\omega}{n}}
\left(
\sum_{\substack{\sigma\in \BPeps{\chi}{\omega}{n}\\ \pi\le \sigma\le \omega}}
\mu(\pi,\sigma)
\right)
\psi_\pi(z_1,\dots,z_n).
\]
\end{corollary}

\subsection{Vanishing of mixed bi-\texorpdfstring{$\varepsilon$}{epsilon} cumulants}

We can now prove the main result of this section.

\begin{theorem}\label{thm:vanishing-mixed-bi-epsilon-cumulants}
Let $\Gamma=\bigl((\mathcal A_{i,\ell},\mathcal A_{i,r})\bigr)_{i\in I}$
be a family of pairs of faces in a noncommutative probability space $(\mathcal A,\psi)$.
Then $\Gamma$ is bi-$\varepsilon$-independent if and only if for all
$n\ge 1$, $\chi:[n]\to\{\ell,r\}$, $\omega:[n]\to I$, and
$z_j\in \mathcal A_{\omega(j),\chi(j)}$ $(1\le j\le n)$, we have
\[
\kappa_{\chi,\omega}(z_1,\dots,z_n)=0
\]
whenever $\omega$ is not constant.
\end{theorem}

\begin{proof}
First suppose that $\Gamma$ is bi-$\varepsilon$-independent. Let
$n\geq1$, $\chi:[n]\to\{\ell,r\}$, and a nonconstant map
$\omega:[n]\to I$ be given, and let $z_j\in\mathcal A_{\omega(j),\chi(j)}$
for $1\leq j\leq n$. By the moment--cumulant formula and
Corollary~\ref{cor:partitioned-cumulant-expansion}, we have
\[
 \psi(z_1\cdots z_n)
 =\sum_{\sigma\in \BPeps{\chi}{\omega}{n}}
   \kappa_\sigma(z_1,\dots,z_n)
 =\sum_{\substack{\sigma\in \BPeps{\chi}{\omega}{n}\\ \sigma\le \omega}}
   \kappa_\sigma(z_1,\dots,z_n).
\]

We show by induction on $n$ that the mixed cumulants vanish. For
$n=1$ there is nothing to prove. Assume that the assertion holds for
all cumulants of smaller orders. If
$\sigma\in\BPeps{\chi}{\omega}{n}\setminus\{1_n\}$ and
$\sigma\nleq\omega$, then there exists a block $V\in\sigma$ such
that $\omega$ is not constant on this block. Since $|V|<n$, by
the induction hypothesis and the multiplicativity of the partitioned
cumulants, we have
\[
 \kappa_{\sigma|_V}\bigl((z_1,\ldots,z_n)|_V\bigr)=0,
 \qquad \kappa_\sigma(z_1,\ldots,z_n)=0.
\]
Therefore
\[
\sum_{\sigma\in \BPeps{\chi}{\omega}{n}}
\kappa_\sigma(z_1,\dots,z_n)
=
\kappa_{\chi,\omega}(z_1,\dots,z_n)
+
\sum_{\substack{\sigma\in \BPeps{\chi}{\omega}{n}\\ \sigma\le \omega}}
\kappa_\sigma(z_1,\dots,z_n).
\]
Comparing this equality with the two expressions for the moment
above, we obtain
\[
\kappa_{\chi,\omega}(z_1,\dots,z_n)=0.
\]
Conversely, suppose that all mixed bi-$\varepsilon$ cumulants vanish.
Then, for all $n,\chi,\omega$ and $z_1,\dots,z_n$ as in the statement
of the theorem, we have
\begin{align*}
 \psi(z_1\cdots z_n)
 &=\sum_{\sigma\in \BPeps{\chi}{\omega}{n}}
   \kappa_\sigma(z_1,\dots,z_n)
 =\sum_{\substack{\sigma\in \BPeps{\chi}{\omega}{n}\\ \sigma\le \omega}}
   \kappa_\sigma(z_1,\dots,z_n)\\
 &=\sum_{\substack{\sigma\in \BPeps{\chi}{\omega}{n}\\ \sigma\le \omega}}
   \ \sum_{\substack{\pi\in \BPeps{\chi}{\omega}{n}\\ \pi\le \sigma}}
   \mu(\pi,\sigma)\,\psi_\pi(z_1,\dots,z_n)\\
 &=\sum_{\pi\in \BPeps{\chi}{\omega}{n}}
   \left(\sum_{\substack{\sigma\in \BPeps{\chi}{\omega}{n}\\ \pi\le \sigma\le \omega}}
        \mu(\pi,\sigma)\right)\psi_\pi(z_1,\dots,z_n).
\end{align*}

It follows from Corollary~\ref{cor:partitioned-cumulant-expansion}
that $\Gamma$ is bi-$\varepsilon$-independent.
\end{proof}

\section[Conditional Moments and Mixed Cumulants]{Conditional Bi-\texorpdfstring{$\varepsilon$}{epsilon} Moments and Mixed Cumulants}
\label{cbeps:equivalence-section}

\subsection{Diagram contributions and conditional moments}
\label{cbeps:marked-coefficients}

In this subsection, we obtain a formula for the conditional moments in terms
of diagrams. Let $n\geq1$, $\chi:[n]\to\{\ell,r\}$, $\omega:[n]\to I$, and
$T=(T_1,\ldots,T_n)$ be as in Subsection~\ref{cbeps:common-weights}. On each
local space, let $\varphi_i$ be a linear functional such that
$\varphi_i(\xi_i)=1$. Consider the conditional $\varepsilon$-product of
these spaces as in Subsection~\ref{sec:two-state-product} and denote the
associated functionals by $(\varphi_\xi,\psi_\xi)$. We evaluate the vector
expansion in Proposition~\ref{cbeps:common-diagram-expansion} with respect
to $\varphi_\xi$. For simplicity, we omit $(\chi,\omega,\varepsilon)$ in the
notation for $LR$, $LR^{\mathrm{lat}}$, and $LR^{\mathrm{latcap}}$.

Given $D\in LR^{\mathrm{lat}}$, let $V_1,\ldots,V_p$ be the closed blocks of
the diagram, listed in any order, and let $W_1,\ldots,W_q$ be its open blocks,
listed from left to right. If $q=0$, we define
\[
 E_D(T)=\left(\prod_{j=1}^p
      \psi_{\omega_{V_j}}(T_{V_j}\xi_{\omega_{V_j}})\right)\xi.
\]
If $q>0$, let $\mathbf i_D=(\omega_{W_1},\ldots,\omega_{W_q})$ and define
\[
 E_D(T)
 =\left(\prod_{j=1}^p\psi_{\omega_{V_j}}(T_{V_j}\xi_{\omega_{V_j}})\right)
  Q_{\mathbf i_D}\bigl(
    (1-p_{\omega_{W_1}})T_{W_1}\xi_{\omega_{W_1}}\otimes\cdots\otimes
    (1-p_{\omega_{W_q}})T_{W_q}\xi_{\omega_{W_q}}\bigr).
\]
Notice that for an LR-diagram, the sequence $\mathbf i_D$ is
$\varepsilon$-reduced and that a lateral cut does not change this sequence.
For $D\in LR^{\mathrm{latcap}}$, we list the blocks in the same way and,
following~\cite[Section~4.1]{MR3666726}, define
\[
 \varphi_D(T)
 =\prod_{j=1}^p\psi_{\omega_{V_j}}(T_{V_j}\xi_{\omega_{V_j}})
   \prod_{j=1}^q\varphi_{\omega_{W_j}}(T_{W_j}\xi_{\omega_{W_j}}).
\]
As in~\cite[Lemmas~4.6 and~4.7]{MR3666726}, we first make lateral cuts to
expand the internal projections. We then cap spines to remove the remaining
projections on the open blocks.

\begin{lemma}\label{cbeps:projected-moment-expansion}
For each $D\in LR^{\mathrm{latcap}}$, let
\[
 C_D=\sum_{\substack{D_0\in LR\\ D\le_{\mathrm{lat}}D_0}}
          (-1)^{|D|-|D_0|}.
\]
In particular, $C_D=0$ if $D\notin LR^{\mathrm{lat}}$. Then we have
\[
 \varphi_\xi(\Lambda_1(T_1)\cdots\Lambda_n(T_n))
 =\sum_{D\in LR^{\mathrm{lat}}}C_D\varphi_\xi(E_D(T)).
\]
\end{lemma}

\begin{proof}
Let $D_0\in LR$ and let $U=\{u_1<\cdots<u_b\}$ be a block of this diagram with
$\omega_U=i$. For $0=j_0<j_1<\cdots<j_r=b$, let
$U_a=\{u_{j_{a-1}+1},\ldots,u_{j_a}\}$ for $1\leq a\leq r$. If the block is
closed, we expand the internal factors $1-p_i$ to obtain
\[
 \Psi_{D_0}(U;T)
 =\sum_{r=1}^b\ \sum_{0=j_0<j_1<\cdots<j_r=b}
    (-1)^{r-1}\prod_{a=1}^{r}\psi_i(T_{U_a}\xi_i),
\]
as in the proof of Proposition~\ref{prop:diagram-moment-expansion}. On the
other hand, if the block is open, we have
\begin{align*}
 \Psi_{D_0}(U;T)
 &=(1-p_i)T_{u_1}(1-p_i)\cdots(1-p_i)T_{u_b}\xi_i\\
 &=\sum_{r=1}^b\ \sum_{0=j_0<j_1<\cdots<j_r=b}
    (-1)^{r-1}
    \left(\prod_{a=2}^r\psi_i(T_{U_a}\xi_i)\right)
    (1-p_i)T_{U_1}\xi_i.
\end{align*}
Notice that the breakpoints determine the lateral cuts and that each cut
contributes a minus sign. In the case of an open block, $U_1$ retains the open
spine and the leftmost factor $1-p_i$. Taking the product over all blocks, we
obtain
\[
 \Psi(D_0;T)
 =\sum_{\substack{D\in LR^{\mathrm{lat}}\\D\le_{\mathrm{lat}}D_0}}
     (-1)^{|D|-|D_0|}E_D(T).
\]
Thus, applying $\varphi_\xi$ to the vector expansion in
Proposition~\ref{cbeps:common-diagram-expansion}, we have
\begin{align*}
 \varphi_\xi(\Lambda_1(T_1)\cdots\Lambda_n(T_n))
 &=\sum_{D_0\in LR}
   \sum_{\substack{D\in LR^{\mathrm{lat}}\\D\le_{\mathrm{lat}}D_0}}
     (-1)^{|D|-|D_0|}\varphi_\xi(E_D(T))\\
 &=\sum_{D\in LR^{\mathrm{lat}}}
   \left(\sum_{\substack{D_0\in LR\\D\le_{\mathrm{lat}}D_0}}
        (-1)^{|D|-|D_0|}\right)\varphi_\xi(E_D(T)).
\end{align*}
\end{proof}

In order to express the above sum in terms of $\varphi_D(T)$, we define the
following coefficients recursively, starting with $q(D)=n$ and proceeding in
decreasing order of the number of open spines.
\[
 C'_D=C_D-
   \sum_{\substack{D_1\in LR^{\mathrm{latcap}}\\
                    D<_{\mathrm{cap}}D_1}}C'_{D_1}.
\]
Notice that each diagram $D_1$ occurring in the sum has more open spines than
$D$.

\begin{lemma}\label{cbeps:cap-coefficients}
For each $D\in LR^{\mathrm{latcap}}$, we have
\[
 C'_D=
   \sum_{\substack{D_0\in LR\\D\le_{\mathrm{latcap}}D_0}}
       (-1)^{|D|-|D_0|+q(D_0)-q(D)}.
\]
Consequently,
\begin{equation}\label{cbeps:history-coefficient}
 \varphi_\xi(\Lambda_1(T_1)\cdots\Lambda_n(T_n))
 =\sum_{D\in LR^{\mathrm{latcap}}}
   \left(
   \sum_{\substack{D_0\in LR\\D\le_{\mathrm{latcap}}D_0}}
   (-1)^{|D|-|D_0|+q(D_0)-q(D)}
   \right)\varphi_D(T).
\end{equation}
\end{lemma}

\begin{proof}
We first show that the coefficients in the moment formula are given by $C'_D$.
Let $W$ be an open block of index $i$. The two terms on the right-hand side of
the identity
\[
 \varphi_i(T_W\xi_i)
 =\varphi_i((1-p_i)T_W\xi_i)+\psi_i(T_W\xi_i)
\]
correspond to leaving the spine open and capping it, respectively. Thus we
have
\[
 \varphi_D(T)=
 \prod_{j=1}^{p}\psi_{\omega_{V_j}}(T_{V_j}\xi_{\omega_{V_j}})
 \prod_{j=1}^{q}
 \left(\varphi_{\omega_{W_j}}
          ((1-p_{\omega_{W_j}})T_{W_j}\xi_{\omega_{W_j}})
       +\psi_{\omega_{W_j}}(T_{W_j}\xi_{\omega_{W_j}})\right).
\]
Expanding the product and collecting the terms corresponding to the same
capped diagram, we obtain
\begin{align*}
 \sum_{D\in LR^{\mathrm{latcap}}}C'_D\varphi_D(T)
 &=\sum_{D_1\in LR^{\mathrm{latcap}}}
   \left(\sum_{\substack{D\in LR^{\mathrm{latcap}}\\
                        D_1\le_{\mathrm{cap}}D}}C'_D\right)
   \prod_{\substack{V\in D_1\\V\text{ closed}}}
       \psi_{\omega_V}(T_V\xi_{\omega_V})\\
 &\hspace{3em}\times
   \prod_{\substack{W\in D_1\\W\text{ open}}}
       \varphi_{\omega_W}((1-p_{\omega_W})T_W\xi_{\omega_W})\\
 &=\sum_{D_1\in LR^{\mathrm{lat}}}C_{D_1}
       \varphi_\xi(E_{D_1}(T))
 =\varphi_\xi(\Lambda_1(T_1)\cdots\Lambda_n(T_n)).
\end{align*}
Indeed, by the recursive definition, the coefficient in parentheses is
$C_{D_1}$, which is zero for diagrams outside $LR^{\mathrm{lat}}$. For the
remaining diagrams, the product over the blocks is $\varphi_\xi(E_{D_1}(T))$.
The last equality follows from Lemma~\ref{cbeps:projected-moment-expansion}.

It remains to prove the formula for $C'_D$. We proceed by downward induction
on $q(D)$. For each $D$ with $q(D)=t$, the terms in the formula for which
$q(D_0)=t$ sum to
\[
 C_D
 =\sum_{\substack{D_0\in LR\\D\le_{\mathrm{latcap}}D_0,\ q(D_0)=t}}
       (-1)^{|D|-|D_0|},
\]
since a lateral cut does not change the number of open spines and each cap
decreases this number by one. If $t=n$, then no diagram has more than $t$ open
spines. Thus both the recursion and the formula in the lemma give $C'_D=C_D$.

Suppose that $t<n$ and that the assertion holds for all diagrams with more
than $t$ open spines. Let $D$ be such that $q(D)=t$. By the induction
hypothesis and the recursive definition, we have
\begin{align*}
 C'_D
 &=C_D-\sum_{\substack{D_1\in LR^{\mathrm{latcap}}\\D<_{\mathrm{cap}}D_1}}
           \ \sum_{\substack{D_0\in LR\\D_1\le_{\mathrm{latcap}}D_0}}
          (-1)^{|D_1|-|D_0|+q(D_0)-q(D_1)}\\
 &=C_D-\sum_{\substack{D_0\in LR\\D\le_{\mathrm{latcap}}D_0,\ q(D_0)>t}}
           \ \sum_{\substack{D_1\in LR^{\mathrm{latcap}}\\
                      D<_{\mathrm{cap}}D_1\le_{\mathrm{latcap}}D_0}}
          (-1)^{|D|-|D_0|+q(D_0)-q(D_1)}.
\end{align*}
In the second equality we have used the fact that $D\le_{\mathrm{latcap}}D_0$,
$q(D_0)\ge q(D_1)>t$, and $|D_1|=|D|$.

For a fixed $D_0$, the blocks of $D$ uniquely determine the lateral cuts. To
obtain an intermediate diagram $D_1$, we leave open the $t$ spines which are
open in $D$ and choose $a$ of the remaining $r=q(D_0)-t$ spines to leave open.
Thus there are $\binom{r}{a}$ such diagrams with $q(D_1)=t+a$. Since
$D<_{\mathrm{cap}}D_1$, we have $1\leq a\leq r$. It follows that
\begin{align*}
 &\sum_{\substack{D_1\in LR^{\mathrm{latcap}}\\
                  D<_{\mathrm{cap}}D_1\le_{\mathrm{latcap}}D_0}}
          (-1)^{|D|-|D_0|+q(D_0)-q(D_1)}\\
 &\qquad=(-1)^{|D|-|D_0|}
       \sum_{a=1}^{r}\binom{r}{a}(-1)^{r-a}
       =-(-1)^{|D|-|D_0|+q(D_0)-t}.
\end{align*}
For the last equality, notice that $r>0$ and hence the sum is zero if we
include the term corresponding to $a=0$. Substituting in the preceding
expression and using the formula for $C_D$, we obtain
\begin{align*}
 C'_D
 &=\sum_{\substack{D_0\in LR\\D\le_{\mathrm{latcap}}D_0,\ q(D_0)=t}}
       (-1)^{|D|-|D_0|}
   +\sum_{\substack{D_0\in LR\\D\le_{\mathrm{latcap}}D_0,\ q(D_0)>t}}
       (-1)^{|D|-|D_0|+q(D_0)-t}\\
 &=\sum_{\substack{D_0\in LR\\D\le_{\mathrm{latcap}}D_0}}
       (-1)^{|D|-|D_0|+q(D_0)-q(D)}.
\end{align*}
This completes the induction. Replacing $C'_D$ by the above sum in the
expansion in terms of $\varphi_D(T)$, we obtain
\eqref{cbeps:history-coefficient}.
\end{proof}

We now write \eqref{cbeps:history-coefficient} as a sum of products of local
moments. Let $\Gamma=((\mathcal A_{i,\ell},\mathcal A_{i,r}))_{i\in I}$ be a
family of pairs of faces in $(\mathcal A,\varphi,\psi)$ and let
$z=(z_1,\ldots,z_n)$, where $z_k\in\mathcal A_{\omega(k),\chi(k)}$.

Following~\cite[Section~4.2]{MR3666726}, we index these products by a
monochromatic partition $\pi$ together with a map
$\iota:\pi\to\{\mathrm i,\mathrm e\}$. We write
\[
 \Phi_{\pi,\iota}(z)
 =\prod_{\substack{V\in\pi\\\iota(V)=\mathrm i}}
      \psi(z_V)
  \prod_{\substack{W\in\pi\\\iota(W)=\mathrm e}}
      \varphi(z_W).
\]

In the diagram expansion, a closed block contributes a $\psi$-moment and an
open block contributes a $\varphi$-moment. As in
Example~\ref{ex:cut-diagrams-same-marking}, different diagrams obtained by
cutting and capping may induce the same partition with the same marking of its
open blocks. Hence we denote by $h(\chi,\omega;\pi,\iota)$ the sum of $C'_D$
over all diagrams whose blocks form the partition $\pi$ and whose open blocks
are precisely those marked $\mathrm e$. If there is no such diagram, we take
this sum to be zero.

Let $q_\iota=|\{V\in\pi:\iota(V)=\mathrm e\}|$, and denote by
$\mathcal R(\chi,\omega;\pi,\iota)$ the set of all diagrams
$E\in LR(\chi,\omega,\varepsilon)$ satisfying the following conditions.
\begin{enumerate}[(i)]
\item $\pi\le_{\mathrm{lat}}E$ as partitions;
\item if $\iota(V)=\mathrm e$ and $V\subseteq W\in E$, then $W$ is
open and $\min V=\min W$.
\end{enumerate}
Condition~(i) determines where to cut each spine. By condition~(ii), only the
uppermost part of an open block may remain open, and all other parts are
closed. If this uppermost part is marked $\mathrm i$, we cap its spine. Thus,
for fixed $E,\pi,\iota$, the cuts and caps are uniquely determined. By the
preceding lemma, we have
\[
 h(\chi,\omega;\pi,\iota)
 =\sum_{E\in\mathcal R(\chi,\omega;\pi,\iota)}
       (-1)^{|\pi|-|E|+q(E)-q_\iota}.
\]

\begin{corollary}\label{cbeps:diagram-moment-characterization}
A family $\Gamma=((\mathcal A_{i,\ell},\mathcal A_{i,r}))_{i\in I}$
of pairs of faces in $(\mathcal A,\varphi,\psi)$ is conditionally
bi-$\varepsilon$-independent if and only if it is bi-$\varepsilon$-independent
with respect to $\psi$ and, for all $n\geq1$, $\chi:[n]\to\{\ell,r\}$,
$\omega:[n]\to I$, and $z_k\in\mathcal A_{\omega(k),\chi(k)}$,
\[
 \varphi(z_1\cdots z_n)
 =\sum_{\substack{\pi\in\BPeps{\chi}{\omega}{n}\\\pi\leq\omega}}
    \sum_{\iota:\pi\to\{\mathrm i,\mathrm e\}}
       h(\chi,\omega;\pi,\iota)\Phi_{\pi,\iota}(z),
\]
where $z=(z_1,\ldots,z_n)$. In this case, the joint pair-distribution is
uniquely determined by the individual pair-distributions.
\end{corollary}

\begin{proof}
The proof is similar to that of Corollary~\ref{cor:moment-characterization}.
For the conditional moments, we use Lemma~\ref{cbeps:cap-coefficients} and the
definition of $h$. For the converse, we equip each local multiplication model
with the linear functional induced by $\varphi$. Since each block is
monochromatic, the individual pair-distributions determine all the terms in
the sum and hence the joint pair-distribution.
\end{proof}

\subsection{The marked coefficient identity}
\label{cbeps:coefficient-comparison}

In this subsection, we write the sum of $\Kappa_\sigma(z)$ over the
monochromatic partitions in the decorated lattice as a linear
combination of the same products
$\Phi_{\pi,\iota}(z)$. We will show that the corresponding coefficients agree
with $h(\chi,\omega;\pi,\iota)$.

Let $V$ be a nonempty monochromatic set. By the M\"obius inversion formula in
Section~\ref{sec:bi-epsilon-cumulants}, we have
\[
 \kappa_{1_V}(z|_V)
 =\sum_{\tau\in\BPeps{\chi|_V}{\omega|_V}{V}}
      \mu(\tau,1_V)\prod_{U\in\tau}\psi(z_U).
\]
On the other hand, by separating the term corresponding to the one-block
partition in Definition~\ref{cbeps:conditional-cumulants}, we obtain
\[
 \Kappa_{1_V}(z|_V)
 =\varphi(z_V)
 -\sum_{\substack{\tau\in\BPeps{\chi|_V}{\omega|_V}{V}\\
                    \tau\ne1_V}}
     \prod_{U\in\IntE(\tau)}\kappa_{\tau|_U}(z|_U)
     \prod_{W\in\ExtE(\tau)}\Kappa_{\tau|_W}(z|_W).
\]
In particular, if $|V|=1$, then
\[
 \kappa_{1_V}(z|_V)=\psi(z_V),\qquad
 \Kappa_{1_V}(z|_V)=\varphi(z_V).
\]
Since all the cumulants on the right-hand side of the recursion are of
smaller order, it follows by induction on $|V|$ that each cumulant can be
written as a sum of products of local moments with integer coefficients. Collecting like terms in
the sum over the monochromatic partitions, we obtain integers
$c(\chi,\omega;\pi,\iota)$ such that
\begin{equation}\label{cbeps:partition-coefficient}
 \sum_{\substack{\sigma\in\BPeps{\chi}{\omega}{n}\\\sigma\leq\omega}}
       \Kappa_\sigma(z)
 =\sum_{\substack{\pi\in\BPeps{\chi}{\omega}{n}\\\pi\leq\omega}}
    \sum_{\iota:\pi\to\{\mathrm i,\mathrm e\}}
       c(\chi,\omega;\pi,\iota)\Phi_{\pi,\iota}(z).
\end{equation}
By Lemma~\ref{lem:partitioned-cumulant-factorization}, the partitions
obtained by refining the blocks in this way belong to
$\BPeps{\chi}{\omega}{n}$ and are monochromatic. Here we treat the symbols
$\psi(z_V),\varphi(z_V)$ for all nonempty monochromatic sets $V$ as distinct
indeterminates before substituting any moment values. Consequently, the
coefficients are uniquely determined by the decorated partition lattices,
their restrictions to blocks, and the distinction between inner and outer
blocks.

\begin{lemma}\label{cbeps:coefficient-fold}
Let $\pi\in\BPeps{\chi}{\omega}{n}$ be such that $\pi\leq\omega$, and let
$\iota:\pi\to\{\mathrm i,\mathrm e\}$. Let $\chi_\ell:[n]\to\{\ell\}$ be the
constant map. Set $\widetilde\omega=\omega\circ s_\chi$ and
$\widetilde\pi=s_\chi^{-1}\cdot\pi$, and define
$\widetilde\iota(s_\chi^{-1}(V))=\iota(V)$ for each $V\in\pi$. Then
\[
 c(\chi,\omega;\pi,\iota)
 =c(\chi_\ell,\widetilde\omega;\widetilde\pi,\widetilde\iota).
\]
\end{lemma}

\begin{proof}
Notice that the lattice isomorphism $\sigma\mapsto s_\chi^{-1}\cdot\sigma$
preserves the refinement order and monochromaticity. On monochromatic
partitions, it also preserves inner and outer blocks. Since the order induced
on each block is the restriction of the $\chi$-order, the block restrictions
and the M\"obius coefficients are preserved as well. Hence the terms in the
two cumulant expansions correspond under this relabeling. It follows by
induction on the size of the blocks that the corresponding products of local
moments have the same coefficients.
\end{proof}

The coefficient $c(\chi,\omega;\pi,\iota)$ is the analog of the M\"obius sum
in Proposition~\ref{prop:mobius-coefficient-identity}. Since the products of
local moments occurring in
Corollary~\ref{cbeps:diagram-moment-characterization} and in
\eqref{cbeps:partition-coefficient} are the same, it suffices to show that the
coefficient of $\Phi_{\pi,\iota}$ in the latter expansion is
$h(\chi,\omega;\pi,\iota)$.

\begin{proposition}
\label{cbeps:coefficient-identity}
Let $n\geq1$, $\chi:[n]\to\{\ell,r\}$, and $\omega:[n]\to I$. For every
$\pi\in\BPeps{\chi}{\omega}{n}$ such that $\pi\leq\omega$ and every
$\iota:\pi\to\{\mathrm i,\mathrm e\}$, we have
\[
 h(\chi,\omega;\pi,\iota)=c(\chi,\omega;\pi,\iota).
\]
This equality holds for any fixed choice of the diagonal entries of
$\varepsilon$.
\end{proposition}

As in Section~\ref{sec:ordinary-moments} and~\cite[Lemma~4.13]{MR3666726}, we
first consider the case in which all nodes are on the left. We then show that
changing the side of the last node and interchanging adjacent nodes on
opposite sides both preserve the two coefficients.

\begin{lemma}\label{cbeps:all-left-coefficients}
If $\chi(k)=\ell$ for every $k\in[n]$, then the marked coefficient
identity holds.
\end{lemma}

\begin{proof}
Consider the canonical one-faced conditional $\varepsilon$-product of unital
algebras, each equipped with two unital linear functionals. We compute the
same moment in two ways. The first equality below follows from
Proposition~\ref{ceps:moment-formula} and~\eqref{cbeps:partition-coefficient}.
For the second equality, we apply
Corollary~\ref{cbeps:diagram-moment-characterization} to the left regular
representation in Proposition~\ref{ceps:regular-representation}.
\begin{align*}
 \varphi(z_1\cdots z_n)
 &=\sum_{\substack{\pi\in\BPeps{\chi}{\omega}{n}\\\pi\leq\omega}}
    \sum_{\iota:\pi\to\{\mathrm i,\mathrm e\}}
       c(\chi,\omega;\pi,\iota)\Phi_{\pi,\iota}(z)\\
 &=\sum_{\substack{\pi\in\BPeps{\chi}{\omega}{n}\\\pi\leq\omega}}
    \sum_{\iota:\pi\to\{\mathrm i,\mathrm e\}}
       h(\chi,\omega;\pi,\iota)\Phi_{\pi,\iota}(z).
\end{align*}
By taking the local algebras to be free algebras, we may prescribe the local
$\psi$- and $\varphi$-moments arbitrarily and independently, as in the proof
of Lemma~\ref{lem:all-left-case}. Since distinct marked partitions give rise
to distinct monomials, the assertion follows by comparing coefficients.
\end{proof}

\begin{lemma}\label{cbeps:change-last-coefficients}
Let $\pi\in\BPeps{\chi}{\omega}{n}$ be such that $\pi\leq\omega$, and let
$\iota:\pi\to\{\mathrm i,\mathrm e\}$. Suppose that $\chi(n)=\ell$. By
changing the value of $\chi(n)$ to $r$ and leaving all other values unchanged,
we obtain a map $\widehat\chi$. We keep the blocks of $\pi$ and their marking
fixed. Then
\[
 c(\chi,\omega;\pi,\iota)=c(\widehat\chi,\omega;\pi,\iota),\qquad
 h(\chi,\omega;\pi,\iota)=h(\widehat\chi,\omega;\pi,\iota).
\]
\end{lemma}

\begin{proof}
Since $s_{\widehat\chi}=s_\chi$, Lemma~\ref{cbeps:coefficient-fold} gives the
desired equality for $c$. To prove the second equality, notice that the
bijection between the original LR-diagrams in Lemma~\ref{lem:change-last-node}
preserves the blocks and whether each block is open or closed. Thus it
preserves both the relation $\pi\le_{\mathrm{lat}}E$ and the condition
$\min V=\min W$ for $V\in\pi$ with $V\subseteq W\in E$. It also preserves the
sign of each term in the sum defining $h$. This proves the assertion for $h$.
\end{proof}

\begin{lemma}\label{cbeps:swap-coefficients}
Let $\pi\in\BPeps{\chi}{\omega}{n}$ with $\pi\leq\omega$, and let
$\iota:\pi\to\{\mathrm i,\mathrm e\}$.
Suppose that $\chi(k)=\ell$ and $\chi(k+1)=r$. Let $\tau_k=(k,k+1)$. We
relabel the face map, the decoration, the partition, and the marking by
setting
\[
 \widehat\chi=\tau_k\cdot\chi,\qquad
 \widehat\omega=\tau_k\cdot\omega,\qquad
 \widehat\pi=\tau_k\cdot\pi,\qquad
 \widehat\iota(\tau_k(V))=\iota(V).
\]
Then
\[
 c(\chi,\omega;\pi,\iota)=c(\widehat\chi,\widehat\omega;\widehat\pi,\widehat\iota),\qquad
 h(\chi,\omega;\pi,\iota)=h(\widehat\chi,\widehat\omega;\widehat\pi,\widehat\iota).
\]
\end{lemma}

\begin{proof}
Since $s_{\widehat\chi}=\tau_k\circ s_\chi$, relabeling by $s_\chi^{-1}$ and
$s_{\widehat\chi}^{-1}$, respectively, gives the same decoration, partition,
and marking when all nodes are on the left. Hence, by
Lemma~\ref{cbeps:coefficient-fold}, the two values of $c$ agree.

By the definition of $h$, it remains to show that
\[
 \sum_{E\in\mathcal R(\chi,\omega;\pi,\iota)}
       (-1)^{|\pi|-|E|+q(E)-q_\iota}
 =
 \sum_{\widehat E\in\mathcal R(\widehat\chi,\widehat\omega;\widehat\pi,\widehat\iota)}
       (-1)^{|\widehat\pi|-|\widehat E|+q(\widehat E)-q_{\widehat\iota}}.
\]
As in the proof of Lemma~\ref{lem:swap-adjacent-lr}, we compare the diagrams
in the two sums by considering the strip containing the two nodes.

\smallskip
\noindent\emph{Case 1. $\omega(k)\ne\omega(k+1)$.}
Interchanging the two nodes preserves the order of the blocks of $\pi$
contained in each block $W$ of $E$. It also preserves whether $W$ is open or
closed. In particular, for $V\in\pi$ contained in $W$, we have
\[
 \min V=\min W
 \quad\Longleftrightarrow\quad
 \min\tau_k(V)=\min\tau_k(W).
\]
Consequently, the correspondence preserves both conditions defining
$\mathcal R$, namely lateral refinement and the marking condition, as well as
the sign of each term.

\smallskip
\noindent\emph{Case 2. The nodes lie in the same block of $\pi$.}
In this case, the blocks of $\pi$ and $E$ are unchanged as sets, since the two
nodes belong to the same block of $\pi$. Thus the conditions on lateral
refinement and on the minima are preserved. Moreover, the correspondence
preserves the open and closed blocks of $E$ and the signs of the corresponding
terms.

\smallskip
\noindent\emph{Case 3. $\omega(k)=\omega(k+1)$ and the nodes lie in
different blocks of $\pi$.}
Let $V_1,V_2$ be the blocks of $\pi$ containing $k,k+1$, respectively. For
each $E\in\mathcal R(\chi,\omega;\pi,\iota)$, let $W_j$ be the block
containing $V_j$. As in Case~3 of Lemma~\ref{lem:swap-adjacent-lr} and
in~\cite[Lemma~4.13]{MR3666726}, we distinguish the diagrams in which the two
blocks are separated from those in which they are not. We include the case
$W_1=W_2$ among the latter.

Suppose first that the two blocks are separated. The correspondence in Case~3
of Lemma~\ref{lem:swap-adjacent-lr} preserves the order of the blocks of $\pi$
in each block of $E$ and whether the latter is open or closed. Hence it
preserves the condition on the minima. This gives a bijection between the
separated diagrams in the two sets $\mathcal R$, with the same signs for
corresponding diagrams.

We now show that the sum over the remaining diagrams is zero. If $V_1,V_2$ are
piled, then lateral refinement implies that $W_1\ne W_2$. Since some horizontal
line meets both blocks, they are separated by Lemma~\ref{piled}. Thus there
are no remaining diagrams in this case.

Suppose that $V_1,V_2$ are not piled. Then $\max V_1=k$ and $\min V_2=k+1$. If
$W_1\ne W_2$, no horizontal line meets both blocks by Lemma~\ref{piled}. Hence
$\max W_1=k$, $\min W_2=k+1$, and $W_2$ is closed. To pair the diagrams in
which the blocks are not separated, we use the involution in Case~3 of
Lemma~\ref{lem:swap-adjacent-lr}. As before, this involution splits a block or
joins two blocks. We leave the continuation above $k$ unchanged, so the same
construction and verification of lateral refinement apply.

Suppose that $E'$ is obtained by splitting a block $W$ of $E$. Let
\[
 W_{\mathrm{up}}=W\cap[k],\qquad
 W_{\mathrm{low}}=W\cap\{k+1,\ldots,n\}.
\]
The lower block is closed. The upper block is open if and only if $W$
is open. We illustrate the case of an open block below.

\begin{center}
\begin{tikzpicture}[x=.72cm,y=.65cm,label distance=3pt]
  \begin{scope}[local bounding box=condjoined]
    \draw[rail] (-2.35,.3)--(-2.35,3.75);
    \draw[rail] (2.35,.3)--(2.35,3.75);
    \draw[localstrip] (-2.54,1.5) rectangle (2.54,3.1);
    \draw[spine] (.5,.8)--(.5,3.6);
    \draw[rib] (-2.35,2.8)--(.5,2.8)
               (2.35,1.8)--(.5,1.8) (2.35,.8)--(.5,.8);
    \node[pnode,label=left:{$k{:}a$}] at (-2.35,2.8) {};
    \node[pnode,label=right:{$k+1{:}a$}] at (2.35,1.8) {};
    \node[pnode,label=right:{$j{:}a$}] at (2.35,.8) {};
    \node[above,font=\small] at (.5,3.6) {$W$ open};
    \node[below,font=\small] at (0,.05) {$E$};
  \end{scope}
  \begin{scope}[xshift=8cm,local bounding box=condsplit]
    \draw[rail] (-2.35,.3)--(-2.35,3.75);
    \draw[rail] (2.35,.3)--(2.35,3.75);
    \draw[localstrip] (-2.54,1.5) rectangle (2.54,3.1);
    \draw[spine] (-.7,2.8)--(-.7,3.6) (.7,.8)--(.7,1.8);
    \draw[rib] (-2.35,2.8)--(-.7,2.8)
               (2.35,1.8)--(.7,1.8) (2.35,.8)--(.7,.8);
    \node[pnode,label=left:{$k{:}a$}] at (-2.35,2.8) {};
    \node[pnode,label=right:{$k+1{:}a$}] at (2.35,1.8) {};
    \node[pnode,label=right:{$j{:}a$}] at (2.35,.8) {};
    \node[above,font=\small] at (-.7,3.6) {$W_{\mathrm{up}}$ open};
    \node[below,font=\small] at (.7,.65) {$W_{\mathrm{low}}$ closed};
    \node[below,font=\small] at (0,.05) {$E'$};
  \end{scope}
  \coordinate (condmid) at (0,2.1);
  \draw[arr,<->]
    ([xshift=4pt]condjoined.east |- condmid)
    -- node[midway,above,font=\small] {split / join}
    ([xshift=-4pt]condsplit.west |- condmid);
\end{tikzpicture}
\end{center}

In either diagram, the marking condition implies that $\iota(V)=\mathrm i$ for
each block $V\in\pi$ contained in $W_{\mathrm{low}}$. Among the blocks
contained in $W_{\mathrm{up}}$, only the block of $\pi$ containing $\min W$
can be marked $\mathrm e$, and this is possible only if $W$ is open. The block
containing the minimum is the same in both diagrams, and the other blocks are
unchanged. It follows that
\[
 E\in\mathcal R(\chi,\omega;\pi,\iota)
 \quad\Longleftrightarrow\quad
 E'\in\mathcal R(\chi,\omega;\pi,\iota).
\]
Since $q(E')=q(E)$ and $|E'|=|E|+1$, the corresponding terms cancel. Indeed,
\[
 (-1)^{|\pi|-|E|+q(E)-q_\iota}
 +(-1)^{|\pi|-|E'|+q(E')-q_\iota}=0.
\]
Thus the sum over the diagrams in which the two blocks are not separated is
zero. The same argument applies to
$(\widehat\chi,\widehat\omega;\widehat\pi,\widehat\iota)$. Together with the
bijection for the separated diagrams, this proves the desired equality.
\end{proof}

\begin{proof}[Proof of Proposition~\ref{cbeps:coefficient-identity}]
As in the proof of Proposition~\ref{prop:mobius-coefficient-identity}, we
reduce to the case in which all nodes are on the left, relabeling each block
together with its marking. By Lemmas~\ref{cbeps:change-last-coefficients}
and~\ref{cbeps:swap-coefficients}, neither coefficient changes in this procedure.
The assertion now follows from Lemma~\ref{cbeps:all-left-coefficients}.
\end{proof}

\subsection{Joint moments and mixed cumulants}

\begin{corollary}\label{cbeps:moment-characterization}
A family $\Gamma=((\mathcal A_{i,\ell},\mathcal A_{i,r}))_{i\in I}$
of pairs of faces in $(\mathcal A,\varphi,\psi)$ is conditionally
bi-$\varepsilon$-independent if and only if, for all $n\geq1$,
$\chi:[n]\to\{\ell,r\}$, $\omega:[n]\to I$, and
$z_k\in\mathcal A_{\omega(k),\chi(k)}$, we have
\[
 \psi(z_1\cdots z_n)
 =\sum_{\substack{\pi\in\BPeps{\chi}{\omega}{n}\\\pi\leq\omega}}
     \prod_{V\in\pi}\kappa_{\pi|_V}(z|_V),\qquad
 \varphi(z_1\cdots z_n)
 =\sum_{\substack{\pi\in\BPeps{\chi}{\omega}{n}\\\pi\leq\omega}}
     \Kappa_\pi(z),
\]
where $z=(z_1,\ldots,z_n)$.
\end{corollary}

\begin{proof}
By the M\"obius inversion formula and
Lemma~\ref{lem:partitioned-cumulant-factorization}, interchanging the two
finite sums in Corollary~\ref{cor:partitioned-cumulant-expansion} gives the
first identity. Hence this identity is equivalent to
bi-$\varepsilon$-independence with respect to $\psi$. On the other hand, by
Proposition~\ref{cbeps:coefficient-identity} and
\eqref{cbeps:partition-coefficient}, we have
\[
 \sum_{\substack{\pi\in\BPeps{\chi}{\omega}{n}\\\pi\leq\omega}}
    \sum_{\iota:\pi\to\{\mathrm i,\mathrm e\}}
       h(\chi,\omega;\pi,\iota)\Phi_{\pi,\iota}(z)
 =\sum_{\substack{\sigma\in\BPeps{\chi}{\omega}{n}\\\sigma\leq\omega}}
       \Kappa_\sigma(z).
\]
The assertion now follows from
Corollary~\ref{cbeps:diagram-moment-characterization}.
\end{proof}

We now use the preceding corollary to prove the following characterization in
terms of mixed cumulants.

\begin{theorem}
\label{cbeps:main-equivalence}
Let $\Gamma=((\mathcal A_{i,\ell},\mathcal A_{i,r}))_{i\in I}$
be a family of pairs of faces in a two-state noncommutative probability
space $(\mathcal A,\varphi,\psi)$. The following are equivalent.
\begin{enumerate}[(1)]
\item $\Gamma$ is conditionally bi-$\varepsilon$-independent.
\item For all $n\geq2$, $\chi:[n]\to\{\ell,r\}$, nonconstant maps
$\omega:[n]\to I$, and $z_k\in\mathcal A_{\omega(k),\chi(k)}$, we have
\[
 \kappa_{\chi,\omega}(z_1,\ldots,z_n)=0,
 \qquad
 \Kappa_{\chi,\omega}(z_1,\ldots,z_n)=0.
\]
\end{enumerate}
In this case the joint moments are given by the formulas in
Corollary~\ref{cbeps:moment-characterization}.
\end{theorem}

\begin{proof}
Suppose first that $\Gamma$ is conditionally bi-$\varepsilon$-independent. By
Definition~\ref{cbeps:spatial-definition}, it is bi-$\varepsilon$-independent
with respect to $\psi$. Hence, by
Theorem~\ref{thm:vanishing-mixed-bi-epsilon-cumulants}, all mixed cumulants
$\kappa_{\chi,\omega}$ vanish.

We show that the mixed $\Kappa$-cumulants vanish by induction on $n$. There is
no mixed cumulant of order one. Suppose that the assertion holds for all
smaller orders and that $\omega$ is nonconstant on $[n]$. Let
$z=(z_1,\ldots,z_n)$. By the moment--cumulant formula, we have
\[
 \varphi(z_1\cdots z_n)
 =\sum_{\pi\in\BPeps{\chi}{\omega}{n}}
   \Kappa_\pi(z),
\]
and by Corollary~\ref{cbeps:moment-characterization}, the same equality holds
if we restrict the sum to $\pi\leq\omega$. For each $\pi\ne1_n$ such that
$\pi\nleq\omega$, there is a mixed block $V$ with $|V|<n$. If
$V\in\IntE(\pi)$, then $\kappa_{\pi|_V}(z|_V)=0$ since the mixed
$\kappa$-cumulants vanish. If $V\in\ExtE(\pi)$, then $\Kappa_{\pi|_V}(z|_V)=0$
by the induction hypothesis. In either case, $\Kappa_\pi(z)=0$. Since the only
block of $1_n$ is outer, we obtain the following by subtracting the two
expansions.
\[
 0=\sum_{\substack{\pi\in\BPeps{\chi}{\omega}{n}\\\pi\nleq\omega}}
      \Kappa_\pi(z)
   =\Kappa_{\chi,\omega}(z).
\]

Conversely, suppose that (2) holds. In the moment--cumulant formulas for
$\psi$ and $\varphi$, each partition $\pi\nleq\omega$ has a mixed block. This
block contributes a mixed $\kappa$-cumulant to the formula for $\psi$, and a
mixed $\kappa$- or $\Kappa$-cumulant to the formula for $\varphi$ according to
whether it is inner or outer. Thus in both formulas we need only sum over the
partitions $\pi\leq\omega$. By Corollary~\ref{cbeps:moment-characterization},
(1) follows.
\end{proof}

\section{Alternating Moment Conditions}
\label{sec:bi-epsilon-vaccine}
In this section, we give alternating moment conditions for the two notions of
independence introduced above. To do so, we extend Charlesworth's vaccine
characterization of bi-freeness and its conditional
counterpart~\cite{MR3911633} to the bi-$\varepsilon$ setting. In both cases,
the same partition determines which products we center with respect to
$\psi$.

\subsection{The moment conditions}

\begin{definition}
Let \(n\geq 1,\chi:[n]\to\{\ell,r\}, \omega:[n]\to I \). Given
\(p,q\in[n]\), we write \(p\sim_{\chi,\omega,\varepsilon}q\) if
\(\omega(p)=\omega(q)\) and, for each \(t\) between these two points in the
order \(\prec_\chi\), we have $\omega(t)=\omega(p)$ or
$\varepsilon_{\omega(p),\omega(t)}=1$.

We denote by $\mathcal J_{\chi,\omega,\varepsilon}$ the partition associated
with \(\sim_{\chi,\omega,\varepsilon}\). Since each of its blocks is
$\omega$-monochromatic, we have
$\mathcal J_{\chi,\omega,\varepsilon}\leq\omega$.

Clearly, this relation is reflexive and symmetric. To see that it is
transitive, let $[p,q]_\chi$ denote the closed interval with endpoints $p$ and
$q$ in the $\chi$-order. If $p\sim_{\chi,\omega,\varepsilon}q$ and
$q\sim_{\chi,\omega,\varepsilon}r$, then
\[
 \omega(p)=\omega(q)=\omega(r),\qquad
 [p,r]_\chi\subseteq[p,q]_\chi\cup[q,r]_\chi,
\]
and hence $p\sim_{\chi,\omega,\varepsilon}r$.

Equivalently, if we consider the induced decoration
$\widetilde \omega=s_\chi^{-1}\cdot \omega=\omega\circ s_\chi$, then
$s_\chi^{-1}\cdot\mathcal J_{\chi,\omega,\varepsilon}$ is the largest
partition all of whose blocks are $\widetilde \omega$-monochromatic and
reducible. Indeed, by the criterion for monochromatic blocks in
Section~\ref{ceps:section}, each equivalence class is reducible and every
reducible monochromatic block is contained in an equivalence class. We may
move the points of a class past the compatible points between them to obtain
an interval, leaving the relative order of the other points unchanged. Upon
deleting this interval, the remaining classes are still reducible. Repeating
this procedure, we obtain
$\mathcal J_{\chi,\omega,\varepsilon}\in
\BPeps{\chi}{\omega}{n}$.
\end{definition}

The preceding partition can also be described in terms of the kernel
of a function subordinated to a directed graph, as defined by Arizmendi,
Mendoza, and Vazquez-Becerra~\cite[Definition~2.8]{ArizmendiMendozaVazquez2025}.
Let $G_\varepsilon$ be the directed graph on $I$ with an edge from $i$
to $j$ if and only if $i\ne j$ and $\varepsilon_{ij}=1$. Then, by
symmetry of $\varepsilon$ and the definition of the $\chi$-order, we have
\[
 s_\chi^{-1}\cdot\mathcal J_{\chi,\omega,\varepsilon}
 =\ker_{G_\varepsilon}[\omega\circ s_\chi].
\]

We use the notation $z_V$ of Subsection~\ref{ceps:partition-notation}, with
$z_{\varnothing}=1$. Notice that the face order determines the blocks of
$\mathcal J_{\chi,\omega,\varepsilon}$, but in taking the product over a block
we use the original order of its elements. If all the off-diagonal entries of
$\varepsilon$ are zero, we obtain precisely the maximal monochromatic
$\chi$-intervals in Charlesworth's criteria~\cite[Theorems~7 and~9]{MR3911633}.

\begin{definition}\label{def:bi-epsilon-vaccine}
Let $\Gamma=((\mathcal A_{i,\ell},\mathcal A_{i,r}))_{i\in I}$ be a family
of pairs of faces in a noncommutative probability space $(\mathcal A,\psi)$.
We say that $\Gamma$ satisfies the moment condition if, for all $n\geq1$,
$\chi:[n]\to\{\ell,r\}$, $\omega:[n]\to I$, and
$z_k\in\mathcal A_{\omega(k),\chi(k)}$, we have $\psi(z_1\cdots z_n)=0$
whenever $\psi(z_J)=0$ for each $J\in\mathcal J_{\chi,\omega,\varepsilon}$.
\end{definition}

\begin{theorem}\label{thm:bi-epsilon-alternating-centered}
Let $\Gamma=((\mathcal A_{i,\ell},\mathcal A_{i,r}))_{i\in I}$ be a family
of pairs of faces in a noncommutative probability space $(\mathcal A,\psi)$.
Then $\Gamma$ is bi-$\varepsilon$-independent if and only if it satisfies
the moment condition in Definition~\ref{def:bi-epsilon-vaccine}.
\end{theorem}

\begin{theorem}\label{thm:conditional-bi-epsilon-vaccine}
Let $\Gamma=((\mathcal A_{i,\ell},\mathcal A_{i,r}))_{i\in I}$ be a family
of pairs of faces in a two-state noncommutative probability space
$(\mathcal A,\varphi,\psi)$. Then $\Gamma$ is conditionally
bi-$\varepsilon$-independent if and only if it satisfies the following moment
condition. For all $n\geq1$, $\chi:[n]\to\{\ell,r\}$, $\omega:[n]\to I$, and
$z_k\in\mathcal A_{\omega(k),\chi(k)}$ such that $\psi(z_J)=0$ for each
$J\in\mathcal J_{\chi,\omega,\varepsilon}$, we have
\[
 \psi(z_1\cdots z_n)=0,
 \qquad
 \varphi(z_1\cdots z_n)
 =\prod_{J\in\mathcal J_{\chi,\omega,\varepsilon}}\varphi(z_J).
\]
\end{theorem}

For example, let $\chi=(\ell,r,\ell)$ and $\omega=(a,a,b)$, where $a,b$ are
distinct. Then the face order is $1\prec_\chi3\prec_\chi2$. If
$\varepsilon_{ab}=1$, the blocks are $\{1,2\}$ and $\{3\}$, so we require that
$\psi(z_1z_2)=\psi(z_3)=0$. On the other hand, if $\varepsilon_{ab}=0$, the
point $3$ separates the two points of index $a$, so we must center each
variable separately.

\begin{example}
Let $a,b,c,d$ be distinct indices. Let $n=16$ and suppose that
\[
\chi^{-1}(\ell)=\{1,3,5,7,9,11,13,15\},
\qquad
\chi^{-1}(r)=\{2,4,6,8,10,12,14,16\},
\]
with
\[
(\omega(1),\dots,\omega(16))
=
(a,c,d,b,a,b,c,d,d,c,b,a,c,d,a,b).
\]
Suppose further that the compatibility relations are given by
\[
\varepsilon_{ab}
=
\varepsilon_{bc}
=
\varepsilon_{cd}
=
\varepsilon_{da}
=
1,
\qquad
\varepsilon_{ac}
=
\varepsilon_{bd}
=
0.
\]
From the following diagrams we see that
\[
\mathcal J_{\chi,\omega,\varepsilon}
=
\bigl\{
\{1,5\},
\{3,9\},
\{7,13\},
\{11,16\},
\{12,15\},
\{4,6\},
\{8,14\},
\{2,10\}
\bigr\}.
\]

\begin{center}
\begin{tikzpicture}[x=.52cm,y=.31cm]
  \begin{scope}[local bounding box=Jbeforefold]
    \draw[rail] (0,-.45)--(0,15.45);
    \draw[rail] (5,-.45)--(5,15.45);
    \node[above,font=\small] at (0,15.45) {$\ell$};
    \node[above,font=\small] at (5,15.45) {$r$};

    \foreach \name/\lab/\yy in
      {L1/1_a/15,L3/3_d/13,L5/5_a/11,L7/7_c/9,
       L9/9_d/7,L11/11_b/5,L13/13_c/3,L15/15_a/1}{
      \node[pnode] (\name) at (0,\yy) {};
      \node[anchor=east,xshift=-3pt,font=\scriptsize] at (\name) {$\lab$};
    }

    \foreach \name/\lab/\yy in
      {R2/2_c/14,R4/4_b/12,R6/6_b/10,R8/8_d/8,
       R10/10_c/6,R12/12_a/4,R14/14_d/2,R16/16_b/0}{
      \node[pnode] (\name) at (5,\yy) {};
      \node[anchor=west,xshift=3pt,font=\scriptsize] at (\name) {$\lab$};
    }

    \draw[pedge] (.55,11)--(.55,15);   
    \draw[pedge] (1.00,7)--(1.00,13);  
    \draw[pedge] (1.45,3)--(1.45,9);   
    \draw[pedge] (2.10,0)--(2.10,5);   
    \draw[pedge] (2.90,1)--(2.90,4);   
    \draw[pedge] (3.55,10)--(3.55,12); 
    \draw[pedge] (4.00,2)--(4.00,8);   
    \draw[pedge] (4.45,6)--(4.45,14);  

    \draw[pedge,bridge] (L1)--(.55,15) (L5)--(.55,11);
    \draw[pedge,bridge] (L3)--(1.00,13) (L9)--(1.00,7);
    \draw[pedge,bridge] (L7)--(1.45,9) (L13)--(1.45,3);
    \draw[pedge,bridge] (L11)--(2.10,5) (R16)--(2.10,0);
    \draw[pedge,bridge] (L15)--(2.90,1) (R12)--(2.90,4);
    \draw[pedge,bridge] (R4)--(3.55,12) (R6)--(3.55,10);
    \draw[pedge,bridge] (R8)--(4.00,8) (R14)--(4.00,2);
    \draw[pedge,bridge] (R2)--(4.45,14) (R10)--(4.45,6);
  \end{scope}

  \begin{scope}[
    xshift=5.35cm,
    yshift=1.65cm,
    local bounding box=Jafterfold
  ]
    \foreach \x/\lab in
      {1/a,2/d,3/a,4/c,5/d,6/b,7/c,8/a,
       9/b,10/d,11/a,12/c,13/d,14/b,15/b,16/c}{
      \node[pnode] (q\x) at (\x,0) {};
      \node[anchor=north,yshift=-4pt,font=\scriptsize] at (q\x) {$\x_{\lab}$};
    }

    \draw[pedge]
      (q1)--(1,2.2)--(3,2.2)--(q3);

    \draw[pedge,bridge]
      (q2)--(2,4.0)--(5,4.0)--(q5);

    \draw[pedge,bridge]
      (q4)--(4,2.2)--(7,2.2)--(q7);

    \draw[pedge,bridge]
      (q6)--(6,4.0)--(9,4.0)--(q9);

    \draw[pedge,bridge]
      (q8)--(8,2.2)--(11,2.2)--(q11);

    \draw[pedge,bridge]
      (q10)--(10,4.0)--(13,4.0)--(q13);

    \draw[pedge,bridge]
      (q12)--(12,5.2)--(16,5.2)--(q16);

    \draw[pedge]
      (q14)--(14,2.2)--(15,2.2)--(q15);
  \end{scope}

  \coordinate (Jfoldheight) at (0,7.5);
  \draw[arr]
    ([xshift=5pt]Jbeforefold.east |- Jfoldheight)
    --
    node[midway,above,font=\small] {$s_\chi^{-1}$}
    ([xshift=-5pt]Jafterfold.west |- Jfoldheight);
\end{tikzpicture}
\end{center}

\end{example}

\subsection{Proof of the one-state condition}

To prove the moment condition, we will sum over the refinements of an isolated
block $J\in\mathcal J_{\chi,\omega,\varepsilon}$ in the moment--cumulant
formula. This will give us the factor $\psi(z_J)$. For each nonempty subset
$X\subseteq[n]$, let
\[
m(X):=\{X\}\cup\bigl\{\{k\}:k\in[n]\setminus X\bigr\}.
\]

\begin{lemma}\label{lem:join-with-canonical-components}
Let $\pi\in \BPeps{\chi}{\omega}{n}$ be such that $\pi\leq\omega$. Then the
join of $\pi$ and $\mathcal J_{\chi,\omega,\varepsilon}$ in the lattice of
bi-$\varepsilon$-noncrossing partitions coincides with their join in the
lattice of all partitions. That is,
\[
\pi\vee_{\BPeps{\chi}{\omega}{n}}\mathcal J_{\chi,\omega,\varepsilon}
=
\pi\vee_{P(n)}\mathcal J_{\chi,\omega,\varepsilon}.
\]
In particular, this join is $\omega$-monochromatic.
\end{lemma}

\begin{proof}
After relabeling the points by $s_\chi^{-1}$, we may work in the usual
linear order. Let
\[
\widetilde\pi=s_\chi^{-1}\cdot\pi,
\qquad
\widetilde{\mathcal J}
=s_\chi^{-1}\cdot\mathcal J_{\chi,\omega,\varepsilon}
=\{H_1,\ldots,H_q\},
\]
and let $\widetilde \omega=\omega\circ s_\chi$ be the induced decoration.
Let $\rho_0=\widetilde\pi$ and define recursively
\[
\rho_j=\rho_{j-1}\vee_{P(n)}m(H_j),
\qquad 1\leq j\leq q.
\]
In other words, we obtain $\rho_j$ from $\rho_{j-1}$ by joining all the blocks
that meet $H_j$ and leaving the other blocks unchanged. Since
$\widetilde{\mathcal J}=m(H_1)\vee_{P(n)}\cdots\vee_{P(n)}m(H_q)$, it follows
from the associativity of the join that
\[
\rho_q=\widetilde\pi\vee_{P(n)}\widetilde{\mathcal J}.
\]

We show by induction that each $\rho_j$ is $\varepsilon$-noncrossing and
$\widetilde\omega$-monochromatic. This is true for $\rho_0$. Suppose that the
assertion holds for $\rho_{j-1}$. Let $H=H_j$ and denote by $a$ the common
index of the points in $H$. Then each block of $\rho_{j-1}$ which meets $H$
has index $a$. Thus the union of these blocks, which we denote by $V$, is
monochromatic. Since the other blocks remain unchanged, we have
$\rho_j\leq\widetilde\omega$.

It remains to show that joining these blocks does not give rise to a crossing
between blocks with incompatible indices. Suppose, to the contrary, that an
unchanged block $U$ of index $b$ with $\varepsilon_{ab}=0$ crosses $V$ in
$\rho_j$. Then $U\cap H=\varnothing$, for otherwise $U$ would be part of $V$.
Furthermore, since $H$ is reducible and monochromatic, the criterion for
monochromatic blocks in Section~\ref{ceps:section} implies that
\[
U\cap[\min H,\max H]=\varnothing.
\]
Hence all the points of $H$ lie in the same gap of the linearly ordered set
$U$. Here we allow the two exterior gaps.

Since $U$ and $V$ cross, $V$ meets two distinct gaps of $U$, at least one of
which lies between two consecutive points of $U$. Denote by $G$ the gap
containing $H$. If $G$ is an interior gap, we can choose $k\in V$ outside $G$.
If $G$ is an exterior gap, we can choose $k\in V$ in an interior gap. In
either case, the gap containing $k$ is different from $G$ and at least one of
the two gaps is an interior gap.

Let $W$ be the block of $\rho_{j-1}$ containing $k$. Since $W$ is one of the
blocks whose union is $V$, it meets $H$ and hence contains a point in $G$.
Considering the two points of $U$ which bound the interior gap, we see that
$W$ crosses $U$. Since $W$ and $U$ have indices $a$ and $b$, respectively,
this contradicts Lemma~\ref{ceps:lem:crossing-and-nesting} applied to
$\rho_{j-1}$. Notice that we have used only the fact that $W$ meets $H$, so
the argument also applies if $W$ was obtained by joining blocks at an earlier
step.

Thus any two crossing blocks of $\rho_j$ have compatible indices. By
Lemma~\ref{ceps:lem:crossing-and-nesting}, we have
$\rho_j\in P^{\widetilde \omega,\varepsilon}(n)$, which completes the
induction. In particular, letting $\alpha=\rho_q$, we have
$\alpha\in P^{\widetilde \omega,\varepsilon}(n)$. Hence $s_\chi\cdot\alpha$ is
a bi-$\varepsilon$-noncrossing upper bound of $\pi$ and
$\mathcal J_{\chi,\omega,\varepsilon}$. Since it is their least upper bound in
$P(n)$, it is also their least upper bound in $\BPeps{\chi}{\omega}{n}$.
Moreover, by the above induction, $s_\chi\cdot\alpha\leq\omega$.
\end{proof}

For each nonempty subset $V\subseteq[n]$, we denote by
$r_\chi(V):=\min s_\chi^{-1}(V)$ the position of its first element in the
$\chi$-order.

\begin{lemma}\label{lem:isolated-component}
Let \(n\geq 1\), \(\chi:[n]\to\{\ell,r\}\), and \(\omega:[n]\to I\).

Let \(\pi\in \BPeps{\chi}{\omega}{n}\) be such that \(\pi\leq\omega\). Then
there exists \(J\in \mathcal J_{\chi,\omega,\varepsilon}\) such that \(J\) is
isolated in \(\pi\), i.e., \(q\in J\) whenever \(p\in J\) and \(p\sim_\pi q\).

Moreover, we can choose a map
\[
b:\{\pi\in \BPeps{\chi}{\omega}{n}:\pi\leq\omega\}
\longrightarrow
\mathcal J_{\chi,\omega,\varepsilon}
\]
with the following two properties.
\begin{enumerate}
\item \(b(\pi)\) is isolated in \(\pi\).

\item For every \(\sigma\in \BPeps{\chi}{\omega}{n}\) such that
\(\sigma\leq\omega\), we have \(b(\pi)=b(\sigma)\) whenever
\(\pi\vee m(b(\pi))=\sigma\vee m(b(\pi))\).
\end{enumerate}
\end{lemma}

\begin{proof}
Since $\BPeps{\chi}{\omega}{n}$ is a lattice, we may consider the join
\[
\eta=\pi\vee\mathcal J_{\chi,\omega,\varepsilon}.
\]
By Lemma~\ref{lem:join-with-canonical-components}, this is also the join in
$P(n)$ and \(\eta\leq\omega\). Since \(s_\chi^{-1}\cdot\eta\) is an
\(\varepsilon\)-noncrossing partition with decoration \(\omega\circ s_\chi\),
it has a reducible block. Applying \(s_\chi\), we obtain the corresponding
block $B$ of $\eta$. As $\eta\leq\omega$, the block $B$ is monochromatic. By
reducibility, it is contained in some block $J$ of
$\mathcal J_{\chi,\omega,\varepsilon}$. On the other hand,
$\mathcal J_{\chi,\omega,\varepsilon}\leq\eta$ and $J$ meets the $\eta$-block
$B$. Thus $J\subseteq B$. It follows that $B=J$ is a block of
$\mathcal J_{\chi,\omega,\varepsilon}$.

Since $J$ is a block of $\eta=\pi\vee\mathcal J_{\chi,\omega,\varepsilon}$,
every block of $\pi$ which meets $J$ is contained in $J$. Hence $J$ is
isolated in $\pi$.

We choose \(b(\pi)\) to be the isolated block in
$\mathcal J_{\chi,\omega,\varepsilon}$ for which $r_\chi(b(\pi))$ is minimal.

To verify the second property, suppose that
$\pi\vee m(b(\pi))=\sigma\vee m(b(\pi))$. Since \(b(\pi)\) is isolated in
\(\pi\), we obtain $\pi\vee m(b(\pi))$ by replacing all blocks of $\pi$
contained in $b(\pi)$ by the single block $b(\pi)$ and leaving the other
blocks unchanged. The resulting partition belongs to
$\BPeps{\chi}{\omega}{n}$, so this join coincides with the join in $P(n)$. In
particular, \(b(\pi)\) is a block of the common partition. Thus \(b(\pi)\) is
also isolated in \(\sigma\). Moreover, the two partitions agree outside
\(b(\pi)\). It follows that each \(K\in\mathcal J_{\chi,\omega,\varepsilon}\)
with \(K\neq b(\pi)\) is isolated in \(\pi\) if and only if it is isolated in
\(\sigma\). Consequently, the isolated block with the smallest value of
$r_\chi$ is the same for $\pi$ and $\sigma$, and hence $b(\pi)=b(\sigma)$.
\end{proof}

\begin{lemma}\label{lem:bi-epsilon-independence-implies-alternating}
Let \((\mathcal A,\psi)\) be a noncommutative probability space, and let
\[
\Gamma=\bigl((\mathcal A_{i,\ell},\mathcal A_{i,r})\bigr)_{i\in I}
\]
be a bi-\(\varepsilon\)-independent family of pairs of faces in \(\mathcal A\).
Then \(\Gamma\) satisfies the moment condition in
Definition~\ref{def:bi-epsilon-vaccine}.
\end{lemma}

\begin{proof}
Let \(n\geq 1\), \(\chi:[n]\to\{\ell,r\}\), and \(\omega:[n]\to I\). Choose
$z_k\in\mathcal A_{\omega(k),\chi(k)}$, $1\leq k\leq n$, such that
$\psi(z_J)=0$ for all \(J\in\mathcal J_{\chi,\omega,\varepsilon}\).

For simplicity, we write $\mathcal J=\mathcal J_{\chi,\omega,\varepsilon}$.

For each $J\in\mathcal J$, let
\[
\mathcal S_J
=
\left\{
\sigma\in \BPeps{\chi}{\omega}{n}:
\sigma\leq\omega,\ J\in\sigma,\ b(\sigma)=J
\right\}.
\]
Suppose that $\pi\in b^{-1}(J)$ and let $\overline\pi=\pi\vee m(J)$. Then the
restriction $\pi|_J$ belongs to $\BPeps{\chi|_J}{\omega|_J}{J}$. Since $J$ is
isolated in $\pi$, we obtain $\overline\pi$ by replacing all the blocks of
$\pi$ contained in $J$ by the single block $J$. By property~(2) of $b$, we
have $b(\overline\pi)=J$ and hence $\overline\pi\in\mathcal S_J$. Conversely,
let $\sigma\in\mathcal S_J$ and $\tau\in \BPeps{\chi|_J}{\omega|_J}{J}$. Then
the partition
\[
\pi_{\sigma,\tau}
=
\tau\cup(\sigma\setminus\{J\})
\]
is obtained by substituting the bi-$\varepsilon$-noncrossing partition $\tau$
for the block $J$ of $\sigma$. As in the proof of
Lemma~\ref{lem:partitioned-cumulant-factorization}, this partition belongs to
$\BPeps{\chi}{\omega}{n}$. Moreover, $\pi_{\sigma,\tau}\leq\omega$ and
$\pi_{\sigma,\tau}\vee m(J)=\sigma$. By property~(2) of $b$ and the fact that
$b(\sigma)=J$, we have $b(\pi_{\sigma,\tau})=J$. Thus we obtain the following
bijection.
\[
b^{-1}(J)
\longleftrightarrow
\mathcal S_J\times \BPeps{\chi|_J}{\omega|_J}{J},
\qquad
\pi\longmapsto(\overline\pi,\pi|_J).
\]

Let $z=(z_1,\ldots,z_n)$. Since the partitioned cumulants are multiplicative
and the mixed bi-$\varepsilon$ cumulants vanish, the moment--cumulant formula
and the above bijection give
\[
\begin{aligned}
 \psi(z_1\cdots z_n)
 &=\sum_{\substack{\pi\in \BPeps{\chi}{\omega}{n}\\
                   \pi\leq\omega}}
   \kappa_\pi(z_1,\dots,z_n)
 =\sum_{J\in\mathcal J}
   \sum_{\pi\in b^{-1}(J)}
   \kappa_\pi(z_1,\dots,z_n)\\
 &=\sum_{J\in\mathcal J}
   \sum_{\sigma\in\mathcal S_J}
   \left(\sum_{\tau\in \BPeps{\chi|_J}{\omega|_J}{J}}
       \kappa_\tau(z|_J)\right)
   \prod_{\substack{V\in\sigma\\V\neq J}}
   \kappa_{\sigma|_V}(z|_V)\\
 &=\sum_{J\in\mathcal J}
   \sum_{\sigma\in\mathcal S_J}
   \psi_{\sigma|_J}(z|_J)\,
   \prod_{\substack{V\in\sigma\\V\neq J}}
   \kappa_{\sigma|_V}(z|_V)
 =0.
\end{aligned}
\]
\end{proof}

\begin{lemma}\label{lem:alternating-implies-bi-epsilon-independence}
Let \((\mathcal A,\psi)\) be a noncommutative probability space, and let
\[
\Gamma=\bigl((\mathcal A_{i,\ell},\mathcal A_{i,r})\bigr)_{i\in I}
\]
be a family of pairs of faces in \(\mathcal A\). If \(\Gamma\) satisfies the
moment condition in Definition~\ref{def:bi-epsilon-vaccine}, then \(\Gamma\) is
bi-\(\varepsilon\)-independent.
\end{lemma}

\begin{proof}
Let $n\geq1$, $\chi:[n]\to\{\ell,r\}$, $\omega:[n]\to I$, and
$z_k\in\mathcal A_{\omega(k),\chi(k)}$. For each block
$J=\{j_1<\cdots<j_s\}\in\mathcal J_{\chi,\omega,\varepsilon}$, let $\lambda_J$
be a complex root of the polynomial
\begin{equation}\label{eq:alternating-block-shift-polynomial}
w\longmapsto\psi\bigl((z_{j_1}-w1)\cdots(z_{j_s}-w1)\bigr).
\end{equation}
Notice that this polynomial has degree $s$ and leading coefficient $(-1)^s$.
Its coefficients are linear combinations of moments of the pair indexed by
$\omega_J$. Thus, if the distributions of the individual pairs agree in two
models, we may choose the same roots for the corresponding polynomials.

Let $J(k)$ be the block containing $k$ and put $y_k=z_k-\lambda_{J(k)}1$. Then
$\psi(y_J)=0$ for every block $J$. For any linear functional $\eta$, we obtain
the following equality by expanding the product of the shifted variables.
\begin{equation}\label{eq:alternating-block-shift-expansion}
\eta(z_1\cdots z_n)
=\eta(y_1\cdots y_n)
-\sum_{S\subsetneq[n]}(-1)^{n-|S|}
 \left(\prod_{k\notin S}\lambda_{J(k)}\right)\eta(z_S).
\end{equation}
Taking $\eta=\psi$, we have $\psi(y_1\cdots y_n)=0$ by the moment condition.
Suppose now that two models satisfy the moment condition and that the
distributions of the individual pairs agree. Choosing the same roots in
both models and proceeding by induction on $n$ in
\eqref{eq:alternating-block-shift-expansion}, we see that all their joint
moments agree. The induction starts with $\psi(1)=1$.

For each index, let \(\nu_i\) denote the distribution of the pair
$(\mathcal A_{i,\ell},\mathcal A_{i,r})$, and let
\[
\nu=\mathop{\eprod\!\eprod}_{i\in I}\nu_i
\]
be the bi-\(\varepsilon\) product of these distributions. By
Lemma~\ref{lem:bi-epsilon-independence-implies-alternating}, the canonical
bi-\(\varepsilon\)-independent family with distribution \(\nu\) satisfies the
moment condition. Hence the joint distribution of \(\Gamma\) is $\nu$, which
implies that \(\Gamma\) is bi-\(\varepsilon\)-independent.
\end{proof}

\begin{proof}[Proof of Theorem~\ref{thm:bi-epsilon-alternating-centered}]
The assertion follows immediately from
Lemmas~\ref{lem:bi-epsilon-independence-implies-alternating}
and~\ref{lem:alternating-implies-bi-epsilon-independence}.
\end{proof}

\subsection{Centered tensors and the two-state proof}

We now show that if the product corresponding to each block of
$\mathcal J_{\chi,\omega,\varepsilon}$ is centered with respect to $\psi$, then
the product vector is a reduced tensor. Applying the vacuum functional gives
another proof that the moment condition holds in the one-state case. Applying
$\varphi_\xi$ to the same tensor gives the factorization of the conditional
moment.
\begin{proposition}\label{prop:epsilon-product-vaccine-vector}
Let
\[
\bigl((\mathcal X_i,\mathcal X_i^\circ,\xi_i)\bigr)_{i\in I}
\]
be a family of vector spaces with specified vectors, and let
\[
(\mathcal X,\mathcal X^\circ,\xi)
=
\eprod_{i\in I}(\mathcal X_i,\mathcal X_i^\circ,\xi_i)
\]
be their \(\varepsilon\)-product.

Let \(n\geq 1\), \(\chi:[n]\to\{\ell,r\}\), and \(\omega:[n]\to I\). For
\(1\leq k\leq n\), let $T_k\in\mathcal L(\mathcal X_{\omega(k)})$ be such
that, for each $J=\{j_1<\cdots<j_s\}\in\mathcal J_{\chi,\omega,\varepsilon}$,
\[
T_J:=T_{j_1}\cdots T_{j_s},
\qquad
\zeta_J:=T_J\xi_{\omega_J}\in\mathcal X_{\omega_J}^\circ.
\]

Let
\[
\Lambda_k(T_k)=
\begin{cases}
\lambda_{\omega(k)}(T_k), & \chi(k)=\ell,\\
\rho_{\omega(k)}(T_k), & \chi(k)=r.
\end{cases}
\]
Write $\mathcal J_{\chi,\omega,\varepsilon}= \{J_1,\dots,J_m\}$, where
$r_\chi(J_1)<\cdots<r_\chi(J_m)$, and let
$\mathbf i=(\omega_{J_1},\dots,\omega_{J_m})$. Then
$\mathbf i\in I_m^\varepsilon$ and
\[
\Lambda_1(T_1)\cdots\Lambda_n(T_n)\xi
=Q_{\mathbf i}(\zeta_{J_1}\otimes\cdots\otimes\zeta_{J_m}).
\]
\end{proposition}

\begin{proof}
We first show that $\mathbf i$ is $\varepsilon$-reduced. Let $V,W$ be two
distinct blocks such that $\omega_V=\omega_W=a$ and let $p\prec_\chi q$ be
their first points, respectively. Then there is a point
$p\prec_\chi t\prec_\chi q$ such that $\omega(t)=b\ne a$ and
$\varepsilon_{ab}=0$. The first point of the block containing $t$ must
follow $p$, since otherwise $p$ would separate that point from $t$. Thus
the index $b$ occurs between the two occurrences of $a$ in $\mathbf i$.

Let $E(\mathbf i)\subseteq[m]$ be the set of positions whose entries can be
moved to at least one end by $\varepsilon$-commutations. In particular,
$1,m\in E(\mathbf i)$. For $S\subseteq E(\mathbf i)$, deleting the entries in
these positions gives an $\varepsilon$-reduced sequence whenever any entries
remain. Indeed, we may move each of the chosen entries to an end and delete
it, since deleting one such entry does not prevent us from moving the others
to an end. Let $S^c=[m]\setminus S$ and write
\[
\alpha_k=\psi_{i_k}(\zeta_{J_k}),\qquad
\zeta_{J_k}^\circ=(1-p_{i_k})\zeta_{J_k}
=\zeta_{J_k}-\alpha_k\xi_{i_k}.
\]
For each nonempty $A\subseteq[m]$ such that $\mathbf i|_A$ is reduced, let
\[
\Theta(A)=Q_{\mathbf i|_A}
 \left(\bigotimes_{k\in A}^{\longrightarrow}\zeta_{J_k}^\circ\right),
\]
and let $\Theta(\varnothing)=\xi$. Here the tensor factors are taken in
increasing order of their positions.

We will prove by induction on $n$ the more general identity
\begin{equation}\label{eq:bi-epsilon-vaccine-strong-vector}
\Lambda_1(T_1)\cdots\Lambda_n(T_n)\xi
=\sum_{S\subseteq E(\mathbf i)}
 \left(\prod_{k\in S}\alpha_k\right)\Theta(S^c)
\end{equation}
under the assumption that $\alpha_k=0$ for all $k\notin E(\mathbf i)$. Under
the hypotheses of the proposition, all the $\alpha_k$ vanish and hence only
the term corresponding to $S=\varnothing$ remains. If $n=1$, the identity
reduces to $\Lambda_1(T_1)\xi=\zeta_{J_1}^\circ+\alpha_1\xi$.

Suppose that $n>1$. We first consider the case where $\chi(1)=\ell$. Then
$1\in J_1$. Let $a=\omega(1)=\omega_{J_1}$.

Suppose first that $J_1=\{1\}$. Upon deleting the node $1$, we obtain the
blocks $J_2,\ldots,J_m$. Each entry in a position belonging to
$E(\mathbf i)\setminus\{1\}$ can still be moved to an end of
$(i_2,\ldots,i_m)$. Any other position $k$ whose entry can now be moved to an
end lies outside $E(\mathbf i)$, so $\alpha_k=0$. Thus, in applying the
induction hypothesis, we need only sum over the subsets of
$E(\mathbf i)\setminus\{1\}$. Notice that every subsequent occurrence of $a$
is separated from the first by an index distinct from and incompatible with $a$.
Such an index lies between two occurrences of $a$, so it cannot be moved
to either end and hence is not deleted. Thus $\lambda_a(T_1)$ creates the vector
$\zeta_{J_1}=T_1\xi_a$. Writing this vector as
$\zeta_{J_1}^\circ+\alpha_1\xi_a$, we obtain
\[
\Lambda_1(T_1)\cdots\Lambda_n(T_n)\xi
=\sum_{S\subseteq E(\mathbf i)\setminus\{1\}}
 \left(\prod_{k\in S}\alpha_k\right)
 \bigl(\Theta(S^c)+\alpha_1\Theta((S\cup\{1\})^c)\bigr).
\]
The two terms in parentheses correspond to the subsets not containing $1$ and
the subsets containing $1$, respectively, in
\eqref{eq:bi-epsilon-vaccine-strong-vector}.

Suppose now that $\{1\}\subsetneq J_1$ and let $J_1'=J_1\setminus\{1\}$. Upon
deleting the node $1$, we obtain the blocks $J_1',J_2,\ldots,J_m$. In moving
$J_1'$ to the first position, we pass only blocks $H$ such that
$\omega_H\ne a$ and $\varepsilon_{a,\omega_H}=1$, since their first points lie
between two points of $J_1$ in the $\chi$-order. We use $Q$ to permute the
tensor factors accordingly and keep the original labels of the blocks. The
positions of the entries which can be moved to an end are then precisely those
in $E(\mathbf i)$.

We apply the induction hypothesis with $(1-p_a)T_{J_1'}\xi_a$ as the first
centered factor and $\beta_1=\psi_a(T_{J_1'}\xi_a)$ as the corresponding
scalar. The other factors and scalars remain unchanged. We pair the terms for
which the sets of deleted positions differ only in whether they contain $1$.
As in the preceding case, the incompatible indices separating later
occurrences of $a$ are not deleted. Hence $\lambda_a(T_1)$ acts on the first
factor if it is present and on $\xi_a$ otherwise. Adding the two
contributions, we obtain
\[
 T_1(1-p_a)T_{J_1'}\xi_a+\beta_1T_1\xi_a
 =T_1T_{J_1'}\xi_a=T_{J_1}\xi_a
 =\zeta_{J_1}^\circ+\alpha_1\xi_a.
\]
All the other tensor factors are the same in both terms. As before, the
centered and scalar parts correspond to the two classes of subsets in
\eqref{eq:bi-epsilon-vaccine-strong-vector}.

Finally, suppose that $\chi(1)=r$. Then $1$ is the last point in the
$\chi$-order. Let $J$ be the block containing this point. If a block $K$
follows $J$ in the order of first points, then $\omega_K\ne\omega_J$ and
$\varepsilon_{\omega_K,\omega_J}=1$. Hence we may move the factor
corresponding to $J$ to the right end. If $J\setminus\{1\}$ is nonempty, its
first point remains unchanged, so we can still do this after deleting the node
$1$. The arguments in the preceding two cases now apply with
$\rho_{\omega(1)}(T_1)$ in place of $\lambda_a(T_1)$. This completes the
induction.
\end{proof}

\begin{proof}[Proof of Theorem~\ref{thm:conditional-bi-epsilon-vaccine}]
Suppose first that $\Gamma$ is conditionally bi-$\varepsilon$-independent.
Consider a realization as in Definition~\ref{cbeps:spatial-definition}. Let
$T_k=l_{\omega(k)}(z_k)$ or $r_{\omega(k)}(z_k)$ according to the value of
$\chi(k)$. We use the notation of
Proposition~\ref{prop:epsilon-product-vaccine-vector}. Since the two
representations corresponding to $\omega_J$ both restrict to the local action
on $\mathcal X_{\omega_J}$, we have
\[
 \psi_{\omega_J}(T_J\xi_{\omega_J})=\psi(z_J),
 \qquad
 \varphi_{\omega_J}(T_J\xi_{\omega_J})=\varphi(z_J).
\]
By the centering assumption, $\zeta_J=T_J\xi_{\omega_J}$ belongs to
$\mathcal X_{\omega_J}^\circ$ for each block. Hence, by the proposition,
$\Lambda_1(T_1)\cdots\Lambda_n(T_n)\xi$ is the reduced tensor
$Q_{\mathbf i}(\zeta_{J_1}\otimes\cdots\otimes\zeta_{J_m})$. Applying
$\psi_\xi$ to this tensor, we obtain zero. On the other hand, applying
$\varphi_\xi$, we obtain $\prod_{k=1}^m\varphi_{\omega_{J_k}}(\zeta_{J_k})$.
This proves the two moment identities.

Conversely, suppose that the two moment identities hold under the given
centering assumption. The first identity is precisely the moment condition in
Definition~\ref{def:bi-epsilon-vaccine}. Thus the distributions of the
individual pairs with respect to $\psi$ uniquely determine the joint
$\psi$-moments, as shown in the proof of
Lemma~\ref{lem:alternating-implies-bi-epsilon-independence}. To compute the
moments with respect to $\varphi$, we use the same shifts
$y_k=z_k-\lambda_{J(k)}1$ obtained from
\eqref{eq:alternating-block-shift-polynomial}. By the second identity, we have
\[
\varphi(y_1\cdots y_n)=\prod_{J\in\mathcal J_{\chi,\omega,\varepsilon}}\varphi(y_J).
\]
Each factor on the right-hand side is a local $\varphi$-moment of a shifted
product corresponding to a monochromatic block. If two models have the same
individual pair-distributions, we may choose the same roots and apply
\eqref{eq:alternating-block-shift-expansion} with $\eta=\varphi$. It follows
by induction on $n$ that the joint $\varphi$-moments agree, the initial step
being $\varphi(1)=1$.

Consider the canonical two-state product in the proof of
Corollary~\ref{cbeps:diagram-moment-characterization}. It has the same
individual pair-distributions and, by the first part of the proof, satisfies
both moment identities. Consequently, the joint pair-distributions of the two
models agree. Hence $\Gamma$ is conditionally bi-$\varepsilon$-independent.
\end{proof}

\textbf{AI Disclosure}
AI tools were used to assist with language editing, proofreading, and
simplification of some of our arguments during the preparation of this
manuscript. The authors take full responsibility for the mathematical
content, correctness, and final version of the paper.\\

\section*{Acknowledgments}
This work was supported by the Zhejiang Provincial Natural Science
Foundation of China under Grant No.~LR24A010002 and the National Natural
Science Foundation of China under Grant No.~12171425.

\bibliographystyle{plain}
\bibliography{./ref}
\end{document}